%% file: main_arxiv.tex
\documentclass[11pt,twoside]{article} 

\usepackage{eqnarray,amsmath}
\usepackage[utf8]{inputenc} 
\usepackage[T1]{fontenc}    
\usepackage{booktabs}       
\usepackage{amsfonts}       
\usepackage{nicefrac}       
\usepackage{microtype}      

\usepackage{epsf}
\usepackage{epsfig}
\usepackage{fancyhdr}
\usepackage{graphics}
\usepackage{graphicx}
\usepackage{psfrag}
\usepackage{fullpage}
\usepackage{pdfpages}
\usepackage{subcaption}
\usepackage{natbib}
\usepackage{float}

\usepackage{url}
\usepackage{titletoc}
\usepackage[colorlinks,linkcolor=blue,citecolor=blue, pagebackref=true]{hyperref}
\renewcommand*{\backrefalt}[4]{%
    \ifcase #1 \footnotesize{(Not cited.)}%
    \or        \footnotesize{(Cited on page~#2.)}%
    \else      \footnotesize{(Cited on pages~#2.)}%
    \fi}

\usepackage{color}

\usepackage{amsthm}
\usepackage{amsmath}
\usepackage{amssymb,bbm}
\usepackage{caption}
\usepackage{algorithmic}
\usepackage{algorithm}
\usepackage{textcomp}
\usepackage{siunitx}
\usepackage{wrapfig}
\usepackage{algorithmic}
\usepackage{algorithm}
\usepackage{multirow}
\usepackage{tabularx}
\usepackage{multicol}

\usepackage{booktabs}       

\usepackage{makecell}
\usepackage{ragged2e}

\usepackage[textsize=tiny]{todonotes}

\usepackage{pifont}
\usepackage{tabu}
\usepackage{multirow}
\usepackage{xcolor,colortbl}
\usepackage{hhline}
\usepackage{colortbl}
\definecolor{ashgrey}{rgb}{0.7, 0.75, 0.71}

\input{math_commands}

\begin{document}

\begin{center}

{\bf{\LARGE{The Geometry of Identifiability and Recovery in Categorical Admixture Models}}}
  
\vspace*{.2in}
{\large{
\begin{tabular}{ccccc}
Viet Nguyen$^{\diamond}$ & Nhat Ho$^{\dagger}$  
\end{tabular}
}}

\vspace*{.2in}

\begin{tabular}{cc}
$^{\diamond}$ Hanoi University of Science and Technology\\
$^{\dagger}$The University of Texas at Austin

\end{tabular}

\vspace*{.2in}

\today

\vspace*{.2in}

\end{center}

\begin{abstract}
Categorical Admixture models, with Latent Dirichlet Allocation as a prominent example, characterize discrete observations through shared topic distributions and document-specific mixing proportions. As topic vectors approach one another, recovering the underlying latent parameters becomes increasingly difficult because the corresponding topics generate increasingly similar word distributions. Motivated by this challenge, we investigate how topic separation, document length, and the number of independent documents jointly govern latent parameter recovery in Categorical Admixture models. By differentiating the Dirichlet mean transform, we establish that \(2K\) observations per document are necessary and sufficient, in general, for joint identifiability of the topic vectors and Dirichlet parameters, where \(K\) denotes the number of topics. We then derive inverse inequalities relating discrepancies between document distributions to errors in recovering topic vectors and Dirichlet parameters, without requiring prior knowledge of the total concentration, the existence of anchor words, or full-rank assumptions on the topic matrices. For fixed document length, without imposing any cluster condition, the recovery rates are \(n^{-1/2}\diam(a^*)^{-3}\Delta^{-(2K-4)}\) for topic vectors and \(n^{-1/2}\diam(a^*)^{-3}\Delta^{-(2K-3)}\) for Dirichlet parameters, where \(\Delta\) and \(\diam(a^*)\) denote the minimum separation and the diameter of the true topics, respectively. Under a multi-cluster condition, these rates improve to \(n^{-1/2}\Delta^{-(2q-2)}\) and \(n^{-1/2}\Delta^{-(2q-1)}\), respectively, where \(q\) denotes the largest cluster size. We further establish matching minimax rates demonstrating the sharpness of these parameter recovery rates. 
Finally, numerical experiments illustrate our theoretical findings.
\end{abstract}

\section{Introduction}\label{sec:intro}
Categorical Admixture models provide a fundamental statistical framework for characterizing heterogeneous data through shared latent components and group-specific mixing proportions \citep{Pritchard2000,BleiNgJordan2003,Erosheva2004}. Categorical Admixture models and related topic modeling
approaches have been widely adopted across diverse areas
of Artificial Intelligence, including Natural Language
Processing
\citep{BleiNgJordan2003,BleiLafferty2006,Breuer2025ELDA,Li2026DSL},
Computer Vision
\citep{FeiFeiPerona2005,WangGrimson2007,Philbin2011},
Information Retrieval
\citep{WeiCroft2006,Li2026DSL},
Recommender Systems
\citep{WangBlei2011,Purushotham2012},
Network Analysis
\citep{McCallum2005,Liu2009TopicLink},
and Multimodal Learning
\citep{Abaskohi2025CEMTM,Guo2026TIGNTM}. A prominent example is latent Dirichlet allocation (LDA) \citep{BleiNgJordan2003}, in which each document is associated with a latent vector of topic proportions drawn from a Dirichlet distribution, and its words are generated from a shared collection of \(K\) categorical topic distributions. More generally, Categorical Admixture models characterize discrete observations through shared latent components represented by probability vectors on a shared simplex, with mixing proportions varying across documents.

Beyond modeling the observed data, a central statistical objective in admixture models is to recover the underlying topic vectors and the parameters governing their mixing proportions. This task becomes increasingly challenging as topic vectors approach one another, since distinct latent parameter configurations can induce nearly identical document distributions. The central challenge arises from the hierarchical structure of Categorical Admixture models, in which even an infinitely long document reveals only its latent word-probability vector, leaving the individual topic vectors unobserved. In Gaussian Admixture models, increasing document length improves topic recovery but does not improve Dirichlet parameter estimation \citep{NguyenHo2026Gaussian}. In Categorical Admixture models, however, the benefits of increasing document length diminish once documents are sufficiently long. Existing approaches to parameter recovery in Categorical
Admixture models include spectral and tensor methods based
on low-order moments \citep{AnandkumarEtAl2012,Anandkumar2014},
geometric methods identifying anchor words through word
co-occurrence patterns \citep{Arora2013}, posterior contraction
analysis of the population polytope \citep{Nguyen2015,TangEtAl2014},
and higher-order Dirichlet moment methods linking admixture
models to mixtures of product distributions \citep{DoEtAl2025}.
However, these approaches typically require known 
Dirichlet total concentration, linearly independent topics,
topic-specific anchor words, or geometric regularity
of the population polytope. 

In this work, we characterize the recovery rates of topic vectors and Dirichlet parameters without requiring anchor words, linear independence of the topic vectors, or prior knowledge of the total Dirichlet concentration. First, we establish that \(m\geq 2K\) is sufficient for joint identifiability of the topic vectors and Dirichlet parameters. Within this condition, distinct parameter configurations cannot induce the same document distribution, making it possible to recover the underlying latent parameters through estimation of the document distribution. After that, we establish deterministic inverse inequalities relating discrepancies between document distributions to errors in recovering both sets of latent parameters. Let $a^*=(a_1^*,\ldots,a_K^*)$ and $\widehat a=(\widehat a_1,\ldots,\widehat a_K)$ denote the true and fitted topics, respectively, and let $\alpha^*$ and $\widehat\alpha$ denote the corresponding Dirichlet parameter vectors. Write $p^{(m)}_{a^*,\alpha^*}$ and $p^{(m)}_{\widehat a,\widehat\alpha}$ for the corresponding probability mass functions of a document containing $m$ words. For $m\geq2K$, under arbitrary geometry on the pairwise distinct true topics, we establish the inverse inequality
\begin{equation}\label{eq:intro-inverse1}
 \Big\|p^{(m)}_{a^*,\alpha^*}-p^{(m)}_{\widehat a,\widehat\alpha}\Big\|_1
 \geq C\Big(
 \diam(a^*)^3\Delta^{2K-4}W_1(G_{a^*},G_{\widehat a})
 +\diam(a^*)^3\Delta^{2K-3}\|\widehat\alpha^{\tau^*}-\alpha^*\|_1
 \Big),
\end{equation}
where $\Delta:=\min_{i\neq j}\|a_i^*-a_j^*\|$ and $\diam(a^*):=\max_{i\neq j}\|a_i^*-a_j^*\|$ denote the minimum and maximum pairwise distances between the true topics, respectively, $G_{a^*}:=\frac{1}{K}\sum_{i=1}^K\delta_{a_i^*}$ and $G_{\widehat a}:=\frac{1}{K}\sum_{i=1}^K\delta_{\widehat a_i}$ are the corresponding uniformly weighted topic measures, $W_1$ denotes the $1$-Wasserstein distance, and $\tau^*$ is an optimal permutation matching the fitted and true topics. Meanwhile, under the \emph{Multi-Cluster Condition} introduced in Section~\ref{sec:separation}, we establish the inverse inequality
\begin{equation}\label{eq:intro-inverse}
 \Big\|p^{(m)}_{a^*,\alpha^*}-p^{(m)}_{\widehat a,\widehat\alpha}\Big\|_1
 \geq C\Big(
 \Delta^{2q-2}W_1(G_{a^*},G_{\widehat a})
 +\Delta^{2q-1}\|\widehat\alpha^{\tau^*}-\alpha^*\|_1
 \Big),
\end{equation}
where $q$ denotes the maximum cluster cardinality. In both inequalities, the constant $C>0$ is independent of the document length $m$, the vocabulary size $V$, and the minimum and maximum topic separation $\Delta$ and $\diam(a^*)$. 

A key implication of the inverse inequalities \eqref{eq:intro-inverse1} and \eqref{eq:intro-inverse} is that latent parameter recovery depends critically on the geometry of the true topics. In particular, when distinct clusters are separated by a fixed positive distance, the recovery error bounds for both topic vectors and Dirichlet parameters are reduced by a common multiplicative factor of \(\diam(a^*)^3\Delta^{2K-2q-2}\), where \(q\) denotes the largest cluster size. Furthermore, we establish matching minimax rates that demonstrate the optimality of the derived recovery rates. Unlike their counterparts in Gaussian Admixture models \citep{NguyenHo2026Gaussian}, the inverse inequalities \eqref{eq:intro-inverse1} and \eqref{eq:intro-inverse} admit no universal \(\sqrt{m}\) amplification factor. This distinction reflects an intrinsic statistical limitation of Categorical Admixture models, as distinct topic configurations can remain difficult to distinguish even with infinitely long documents. Together, these results characterize how topic geometry, document length, and the number of independent documents jointly govern latent parameter recovery.

\subsection{Related literature}

Classical identifiability theory for finite mixture models \citep{Teicher1963,YakowitzSpragins1968} has been extended to inverse inequalities relating distributional discrepancies to Wasserstein distances between mixing measures \citep{Nguyen2013,HoNguyen2016}. Under strong identifiability conditions, \citet{HeinrichKahn2018} further established optimal minimax rates for mixing measure recovery. Moment-based methods have also been developed for Gaussian mixture estimation \citep{wu2020optimal,doss2023optimal}. Categorical Admixture models introduce additional statistical challenges due to the dependence among observations within each document and the joint influence of topic geometry and the unknown Dirichlet total concentration on the document distribution.

Early approaches to topic recovery in Categorical Admixture
models relied on spectral decomposition of low-order moments
\citep{AnandkumarEtAl2012} and geometric methods exploiting
anchor words \citep{Arora2013}. Tensor-based methods further
developed the moment-based approach \citep{Anandkumar2014},
with recovery guarantees for LDA typically requiring linearly
independent topics and a known Dirichlet total concentration.
Subsequent work relaxed the anchor-word assumption through
sufficiently scattered conditions \citep{fu2019anchor} and
minimum-volume simplex estimation \citep{jang2019minimum},
while establishing minimax rates for topic recovery under
separability \citep{Bing2020Bernoulli,Bing2020JMLR}.
More recent advances include integrated likelihood estimation
under weaker geometric conditions \citep{chen2023learning},
SVD-based recovery under separability and spectral regularity
\citep{ke2024using}, and adaptive spectral thresholding
exploiting column-wise sparsity and stable simplex recovery
\citep{tran2026sparse}.
In contrast, we establish joint identifiability of the topics
and Dirichlet parameters, together with separation-dependent
inverse inequalities, without imposing anchor-word, sparsity,
or rank conditions on the topic vectors or assuming prior
knowledge of any Dirichlet parameter.

Bayesian analyses of latent parameter recovery have primarily
focused on posterior contraction of population polytopes
\citep{TangEtAl2014,Nguyen2015} and de Finetti mixing
measures in mixtures of product distributions
\citep{WeiNguyen2022}. For individual topic recovery,
\citet{Wang2018} established convergence and minimax
rates under a known distribution of topic proportions,
while \citet{DoEtAl2025} employed Dirichlet moment tensors
to relax linear independence requirements under a known
total Dirichlet concentration.
Unlike Gaussian admixtures \citep{NguyenHo2026Gaussian},
Categorical Admixture models lack a Gaussian convolution structure
and do not exhibit a universal amplification of topic
recovery as document length increases.
By exploiting the strict transversality of the Dirichlet
mean transform with respect to the total concentration
at the boundary of the truncated moment hull, we characterize
how the geometry of the topic configuration governs the
interplay among topic separation, document length, and
the number of independent documents in determining
the optimal rates of latent parameter recovery.

Our analysis builds on classical Dirichlet mean transforms
and their moment identities
\citep{CifarelliRegazzini1990,HjortOngaro2005}, together
with the recent correspondence between admixture models
and mixtures of product distributions \citep{DoEtAl2025},
to recover latent topic information from observable moments.
To establish identifiability of the total concentration,
we exploit the interlacing properties of rational functions
and the geometry of truncated moment spaces
\citep{KarlinStudden1966}.
Combining these tools with likelihood-based convergence
theory \citep{WongShen1995,vandeGeer2000}, we derive convergence
rates for document distributions and 
separation-dependent inverse inequalities. Together with matching
minimax rates, these results characterize the statistical
difficulty of jointly recovering the topic vectors and Dirichlet topic-proportion parameters.

\subsection{Contributions}

This paper addresses the challenges of latent parameter recovery in categorical admixture models by establishing inverse inequalities that exploit the shared topic structure and the hierarchical dependence among observations, without requiring anchor words, sparsity, linear independence of the topic vectors, or prior knowledge of the Dirichlet total concentration. These inequalities relate discrepancies between document distributions to estimation errors in the topic vectors and Dirichlet parameters while explicitly accounting for topic geometry. Together with matching minimax rates, our results characterize how the geometric configuration of the topics, document length, and the number of independent documents jointly determine the accuracy of latent parameter recovery. Our main contributions are summarized as follows.
\begin{itemize}
\item \textbf{Identifiability of Categorical Admixture models.} We establish that \(2K\) words per document are sufficient for the joint identifiability of the topic vectors and the full Dirichlet parameter vector up to permutation. We further establish the sharpness of this threshold. The key to identifying the unknown total concentration lies in differentiating the Dirichlet mean transform and establishing its strict transversality to the boundary of the moment space.
\item \textbf{Geometry-dependent inverse inequalities.} We establish deterministic inverse inequalities \eqref{eq:intro-inverse1} and \eqref{eq:intro-inverse} that relate discrepancies between document distributions to latent parameter recovery errors while explicitly accounting for the geometry of the true topics. Without a cluster condition, the geometric factors governing the recovery of topic vectors and Dirichlet parameters are $\diam(a^*)^3\Delta^{2K-4}$ and $\diam(a^*)^3\Delta^{2K-3}$, respectively. Under the multi-cluster condition, these factors reduce to $\Delta^{2q-2}$ and $\Delta^{2q-1}$, respectively.
\item \textbf{Minimax rates and the role of document length.} We establish matching minimax rates that characterize the joint dependence of topic and Dirichlet parameter recovery on $n$, $m$, $\Delta$, and $\diam(a^*)$. Without a cluster condition, the minimax rates exhibit a transition at $m\diam(a^*)^2\asymp1$ through the common factor $(\diam(a^*)^2+m^{-1})^K$. Consequently, both recovery rates improve at order $m^{-K}$ for short documents and remain unchanged in order for sufficiently long documents. Under the multi-cluster condition, the minimax rates are independent of the document length for every $m\geq2K$. These results together establish the sharpness of the geometric factors in \eqref{eq:intro-inverse1} and \eqref{eq:intro-inverse}.
\end{itemize}

\noindent\textbf{Notation.} For any $x\in\R^d$, we denote its Euclidean and $\ell_1$ norms by $\|x\|$ and $\|x\|_1$, respectively. For a positive integer $r$, let $[r]:=\{1,\ldots,r\}$, and $\mathfrak S_K$ is the permutation map on $[K]$. We denote the $(K-1)$-dimensional probability simplex by $\Si_K:=\big\{\pi\in[0,1]^K:\sum_{j=1}^K\pi_j=1\big\}$. For probability mass functions $p$ and $q$ on a common finite set, we define the $\ell_1$ distance as $\|p-q\|_1:=\sum_x|p(x)-q(x)|$, the squared Hellinger distance as $h^2(p,q):=\frac12\sum_x(\sqrt{p(x)}-\sqrt{q(x)})^2$, and the total variation distance as $\TV(p,q):=\frac12\|p-q\|_1$. For two Categorical Admixture models $(a,\alpha)$ and $(b,\beta)$, define
$
 d_m((a,\alpha),(b,\beta)):=\|p^{(m)}_{a,\alpha}-p^{(m)}_{b,\beta}\|_1.
$ For any multi-index $\nu\in\N^r$, where $r\geq1$, we adopt the conventions $|\nu|:=\sum_{\ell=1}^r\nu_\ell$, $\nu!:=\prod_{\ell=1}^r\nu_\ell!$, and $t^\nu:=\prod_{\ell=1}^rt_\ell^{\nu_\ell}$. For a polynomial $P(t)=\sum_{|\nu|\leq s}p_\nu t^\nu$, its coefficient norm is defined by $\|P\|_{\coef}:=\sum_{|\nu|\leq s}|p_\nu|$. We write $(x)_{r,\uparrow}:=x(x+1)\cdots(x+r-1)$ and $(x)_{r,\downarrow}:=x(x-1)\cdots(x-r+1)$ for the rising and falling factorials, respectively. Throughout the paper, $C(\cdot)$ denote positive
constants depending only on their indicated arguments $(\cdot)$. Throughout the paper, $A\lesssim B$ indicates that $A\leq CB$ for some constant $C>0$ independent of $n$, $m$, $V$, and $\Delta$, whereas $A\asymp B$ means that both $A\lesssim B$ and $B\lesssim A$ hold.

\section{Preliminaries}\label{sec:preliminaries}
This section introduces the Categorical Admixture model and the permutation-invariant loss for topic recovery based on the \(1\)-Wasserstein distance between uniformly weighted topic measures. We then present the observable moment tensors and the Dirichlet mean transform, establish model identifiability, and highlight its distinction from Gaussian Admixture models. We further formalize topic separation and the multi-cluster condition. Finally, we derive a convergence rate for maximum likelihood estimation of the document distribution, which, combined with the inverse inequalities, yields convergence rates for latent parameter recovery.

\subsection{Categorical Admixture models}\label{sec:model}
\noindent\textbf{Model parameters.} Let $K\geq 2$ denote the number of topics and $V\geq 2$ the vocabulary size. A Categorical Admixture model is parameterized by the pair $(a,\alpha)$, where $a=(a_1,\ldots,a_K)\in\mathbb S_V^K$ denotes the collection of topic vectors and $\alpha=(\alpha_1,\ldots,\alpha_K)\in(0,\infty)^K$ denotes the Dirichlet topic-proportion parameter. Here, $\Si_V$ is the $(V-1)$-dimensional probability simplex, and $A:=[a_1,\ldots,a_K]\in\R^{V\times K}$ is the topic matrix.  The topic vectors and Dirichlet parameters are shared across all documents, whereas each document is associated with an independently drawn vector of latent mixing proportions. Specifically, a document is generated by first drawing a latent topic proportion vector
\begin{equation}\label{eq:dirichlet-draw}
 \Pi\sim\Dir(\alpha),
\end{equation}
and subsequently generating $m$ conditionally independent words according to
\begin{equation}\label{eq:model}
 X_1,\ldots,X_m\mid\Pi\overset{\text{i.i.d.}}{\sim}\sum_{j=1}^K\Pi_j\Cat(a_j).
\end{equation}
Equivalently, we have $\PP(X_r=v\mid\Pi)=(A\Pi)_v$ for every $r\in[m]$ and $v\in[V]$. By introducing a latent topic assignment $Z_r\in[K]$ for each word, the generative process can be expressed as
\[
 \PP_{\alpha}(Z_r=j\mid\Pi)=\Pi_j,\qquad X_r\mid(Z_r=j,\Pi)\sim\Cat(a_j).
\]
For ease of exposition, we denote
\[
 \phi(\alpha):=\sum_{j=1}^K\alpha_j,\qquad w_j(\alpha):=\frac{\alpha_j}{\phi(\alpha)},\qquad \wmin(\alpha):=\min_{j\in[K]}w_j(\alpha)>0,\qquad \lambda(\alpha)=\frac1{1+\phi(\alpha)}.
\]
Here, $\phi(\alpha)$ denotes the total Dirichlet concentration, and $w_j(\alpha)=\E_\alpha[\Pi_j]$ denotes the expected mixing proportion associated with topic $j$. For latent mixing proportion $\Pi\sim\Dir(\alpha)$, the covariance matrix is given by
$$
\Cov_\alpha(\Pi)=\lambda(\alpha)\Big[\diag(w(\alpha))-w(\alpha)w(\alpha)^\top\Big].$$
Furthermore, we also define the weighted mean and weighted 
covariance of the topic vectors as
$$
 \mu_{a,\alpha}:=\sum_{j=1}^Kw_j(\alpha)a_j,\qquad
 \mathcal V_{a,\alpha}:=\sum_{j=1}^Kw_j(\alpha)(a_j-\mu_{a,\alpha})(a_j-\mu_{a,\alpha})^\top,
$$
with the corresponding topic variance given by 
$$
V_{a,\alpha}:=\tr(\mathcal V_{a,\alpha})=\sum_{1\le j<k\le K}w_j(\alpha)w_k(\alpha)\|a_j-a_k\|^2.
$$
The Dirichlet covariance identity and the representation 
of the weighted topic variance are derived in 
Appendix~\ref{app:dirichlet-moments}.
 We also write $Q:=A\Pi$ as the latent word-probability vector of a document. Furthermore, we write $Y_r:=e_{X_r}\in\{0,1\}^V$ for the one-hot representation of the $r$-th word $X_r$.

\textbf{Observed data.} We observe $n$ independent documents $X^{(1)},\ldots,X^{(n)}$ where
$$
 X^{(i)}=(X_{i1},\ldots,X_{im})\in[V]^m
$$
generated from a shared true parameter $(a^*,\alpha^*)$, where $a^*=(a_1^*,\ldots,a_K^*)$ denotes the true topic vectors. The $i$-th document has an independent latent composition
$
 \Pi_i\overset{\text{i.i.d.}}{\sim}\Dir(\alpha^*)
$
and the words $X_{i1},\ldots,X_{im}$ are generated according to
\[
 X_{i1},\ldots,X_{im}\mid\Pi_i\overset{\text{i.i.d.}}{\sim}\sum_{j=1}^K(\Pi_i)_j\Cat(a_j^*),
\]
sharing the same latent mixing proportions $\Pi_i$. Let $P^{(m)}_{a,\alpha}$ denote the distribution of a single document and $\PP_{a,\alpha}$ the probability under the corresponding model $(a,\alpha)$. The joint distribution of the observed data is therefore given by $\big(P^{(m)}_{a,\alpha}\big)^{\otimes n}$. While documents are mutually independent, words within each document exhibit dependence through their shared latent mixing proportions. Throughout this paper, we treat the number of topics $K$ and the vocabulary size $V$ as fixed. 

\textbf{Document probability mass function.} Conditional on a latent composition $\Pi$, the probability of a document $x_{1:m}=(x_1,\ldots,x_m)\in[V]^m$ is
\[
 p^{(m)}_{a,\alpha}(x_{1:m}\mid\Pi)=\prod_{r=1}^m\left(\sum_{j=1}^K\Pi_ja_{j,x_r}\right).
\]
Integrating out the latent composition yields the document probability mass function
\begin{equation}\label{eq:document-pmf}
 p^{(m)}_{a,\alpha}(x_{1:m})=\int_{\Si_K}\prod_{r=1}^m\left(\sum_{j=1}^K\pi_ja_{j,x_r}\right)\Dir_\alpha(\dd\pi).
\end{equation}
For $m=1$, the marginal probability mass function reduces to $p^{(1)}_{a,\alpha}(v)=\sum_{j=1}^Kw_j(\alpha)a_{j,v}$. For $m\geq2$, the document probability mass function in \eqref{eq:document-pmf} generally does not factorize into the product of its one-word marginals due to the shared latent mixing proportions within each document. 

\textbf{Parameter space and model assumptions.} Suppose that the true topics $a^*=(a_1^*,\ldots,a_K^*)$ satisfy $a_i^*\ne a_j^*$ for all distinct $i,j\in[K]$. For any Categorical Admixture model $(a,\alpha)$, we assume that $a_j \in \mathbb S_V$ for all $j \in [K]$ and $\alpha \in \Aset:=[\amin,\amax]^K$, where $0<\amin<\amax<\infty$. The total concentration $\phi(\alpha)$ is unknown, and no anchor word, rank, or separability condition is imposed on the topics. On $\Aset$, the mean weights satisfy $\wmin(\alpha)\ge\amin/(K\amax)$ and $\lambda(\alpha)\in[\lmin,\lmax]:=[(1+K\amax)^{-1},(1+K\amin)^{-1}]$. The compactness assumption on the parameter space is crucial to facilitate the analysis of statistical convergence rates.

\subsection{Moment Tensors and the Dirichlet Mean Transform}\label{sec:moments}
Before presenting our main theoretical results, we introduce moment tensors and the Dirichlet mean transform, which serve as essential tools throughout the paper.

\textbf{Moment tensors.} For $1\leq r\leq m$, we define the $r$-th observable moment tensor under the Categorical Admixture model $(a,\alpha)$ as $T_r(a,\alpha)
:=\E_{a,\alpha}\big[Y_1\otimes\cdots\otimes Y_r\big] \in (\mathbb{R}^V)^{\otimes r}$ . Since \(Y_1|Q,\ldots,Y_m|Q\), where $Q=A\Pi$, are independent and \(\E_{a,\alpha}[Y_i\mid Q]=Q,\forall\, i\in[m]\), we deduce that 
\[
T_r(a,\alpha)
=\E_{a,\alpha}\left[
\E_{a,\alpha}\big[Y_1\otimes\cdots\otimes Y_r\mid Q\big]
\right]\
=\E_{a,\alpha}\left[
\E_{a,\alpha}[Y_1\mid Q]\otimes\cdots\otimes\E_{a,\alpha}[Y_r\mid Q]
\right]\
=\E_{a,
\alpha}\big[Q^{\otimes r}\big],
\]
We further define the moment discrepancy between two parameter configurations $(a,\alpha)$ and $(b,\beta)$ as 
\begin{equation}\label{eq:e2K}
 e_{2K}((a,\alpha),(b,\beta))
 :=\sum_{r=1}^{2K}
 \big\|T_r(a,\alpha)-T_r(b,\beta)\big\|_F,
\end{equation}
where $\|\cdot\|_F$ denotes the Frobenius norm. By construction, each entry of $T_r(a,\alpha)$ corresponds to the joint probability of the first $r$ words as follows
\[
\Big[T_r(a,\alpha)\Big]_{v_1,\ldots,v_r}
=\PP_{a,\alpha}(X_1=v_1,\ldots,X_r=v_r)
=p^{(r)}_{a,\alpha}(v_1,\ldots,v_r),
\]
for every $(v_1,\ldots,v_r)\in[V]^r$. Consequently, we have 
\[
\begin{aligned}
\|T_r(a,\alpha)-T_r(b,\beta)\|_F\leq \|p^{(r)}_{a,\alpha}-p^{(r)}_{b,\beta}\|_1\leq \|p^{(m)}_{a,\alpha}-p^{(m)}_{b,\beta}\|_1=d_m((a,\alpha),(b,\beta)).
\end{aligned}
\]
As a result, if $m \ge 2K$, we obtain that 
$
e_{2K}((a,\alpha),(b,\beta))
\leq 2Kd_m((a,\alpha),(b,\beta)).
$

\textbf{Dirichlet mean transform.} Let $Z$ be a bounded real-valued random variable with distribution $\mathbb P_Z$, and let $\kappa>0$ be an arbitrary positive scalar. We define the mean transform $s_r(\kappa, Z)$ such that  $s_0(\kappa;Z):=1$ and
\begin{equation}\label{eq:cand-recursion}
\begin{aligned}
 s_r(\kappa;Z)
 =\frac{r}{\kappa}
 \frac{(\kappa)_{r,\uparrow}}{r!}
 \E_{\mathbb P_Z}[Z^r]-\sum_{\ell=1}^{r-1}
 s_\ell(\kappa;Z)
 \frac{(\kappa)_{r-\ell, \uparrow}}{(r-\ell)!}
 \E_{\mathbb P_Z}[Z^{r-\ell}],\forall \, r \ge 1.
\end{aligned}
\end{equation}
Furthermore, for any polynomial $P(x)=\sum_{r=0}^D p_rx^r$, we define $\ip{P}{s(\kappa;Z)}:=\sum_{r=0}^D p_rs_r(\kappa;Z)$.

Under the Categorical Admixture model $(a,\alpha)$, consider $Z=u^\top Q$, where $u\in\R^V$ is an arbitrary direction. Evaluating the mean transform at the corresponding total concentration $\phi(\alpha)$ yields
\begin{equation}\label{eq:cand-scalar-id}
 s_r(\phi(\alpha);u^\top Q)
 =\sum_{j=1}^K w_j(\alpha)(u^\top a_j)^r
 =\int (u^\top x)^r\dd G_{a,\alpha}(x),
\end{equation}
where $G_{a,\alpha} := \sum_{j=1}^K w_j(\alpha)\delta_{a_j}$ denotes the weighted topic measure. The moment identity in \eqref{eq:cand-scalar-id} is obtained by applying the recursion in \eqref{eq:cand-recursion} to the Markov--Krein identity in \citet{CifarelliRegazzini1990}, where the detailed proof is provided in Appendix~\ref{app:transform}. The Dirichlet mean transform establishes a connection between the observable moments of the Categorical Admixture model and the polynomial moments of its weighted topic measure. Our inverse inequalities \eqref{eq:intro-inverse1} and \eqref{eq:intro-inverse} exploit this identity by integrating suitably constructed polynomials against the signed measure $G_{a^*,\alpha^*}-G_{\widehat a,\widehat \alpha}$. To account for the unknown total Dirichlet concentration, we examine how the mean transform depends on the concentration parameter. This analysis provides the foundation for establishing joint identifiability and deriving inverse inequalities for the topic vectors and the full Dirichlet parameter vector.

\subsection{Identifiability of the Categorical Admixture model}\label{sec:identifiability}

Unlike Gaussian admixture models, which are identifiable from documents containing $m\geq2$ observations \citep{NguyenHo2026Gaussian}, Categorical Admixture models are generally not identifiable from documents of length two. The reason is, the covariance for the one- and two-word observations are expressed as 
\begin{equation}\label{eq:two-word}
 \Cov_{a,\alpha}(Y_1)=\diag(\mu_{a,\alpha})-\mu_{a,\alpha}\mu_{a,\alpha}^\top,\qquad
 \Cov_{a,\alpha}(Y_1,Y_2)=\lambda(\alpha)\mathcal V_{a,\alpha}.
\end{equation}
The one-word distribution depends only through the weighted mean $\mu_{a,\alpha}$, while the two-word distribution determines only the weighted mean and the scaled topic covariance $\lambda(\alpha)\mathcal V_{a,\alpha}$, without identifying the total concentration $\phi(\alpha)$ and the weighted topic covariance $\mathcal{V}_{a,\alpha}$ separately. Consequently, establishing the identifiability of Categorical Admixture models in the absence of additional structural assumptions requires higher-order moments and, hence, documents containing more than two words ($m>2$).
\begin{theorem}[Identifiability of the Categorical Admixture model]\label{thm:identification}
Let $K\geq2$. 
\begin{itemize}
\item For every $m\geq2K$, if $(\widehat a,\widehat\alpha)$ satisfies $p^{(m)}_{a^*,\alpha^*}=p^{(m)}_{\widehat a,\widehat\alpha}$, then there exists $\tau\in\mathfrak S_K$ such that
\[
 \widehat a_{\tau(j)}=a_j^*,
 \widehat\alpha_{\tau(j)}=\alpha_j^*, \forall\,  j\in[K].
\]
\item There exist two Categorical Admixture models \((a,\alpha)\) and \((b,\beta)\) with \(V=2\), where $a_i \ne a_j, b_i \ne b_j ,\forall\, 1 \le i\ne j\le K$ such that \(p^{(m)}_{a,\alpha}=p^{(m)}_{b,\beta}\) for every \(1\leq m\leq 2K-1\).
\end{itemize}
\end{theorem}
The identification threshold $m=2K$ arises from the unknown total concentration. When the total concentration is known, \(2K-1\) words per document suffice to identify \(K\) distinct topic vectors and their associated weights \citep[Proposition 3]{DoEtAl2025}, since the Dirichlet mean transform \eqref{eq:cand-recursion} recovers the weighted topic moments up to order \(2K-1\). An unknown total concentration introduces an additional parameter, requiring one further moment order for its identification. Its proof is provided in Appendix~\ref{app:identifiability}.

\subsection{Recovery Loss}\label{sec:loss}
Since topics are interchangeable, simultaneously permuting the topic vectors and their associated Dirichlet parameters leaves the document distribution unchanged. We therefore investigate topic recovery loss using a permutation-invariant distance between the true and fitted topics.

\textbf{Uniform topic support measures.} For any topic vectors $a=(a_1,\ldots,a_K)$, define its uniform support measure by $G_a:=\frac1K\sum_{j=1}^K\delta_{a_j}$.
We use the $1$-Wasserstein distance between $G_{a^*}$ and $G_{\widehat a}$ as the primary loss for recovering topics:
\begin{equation}\label{eq:W1}
 W_1(G_{a^*},G_{\widehat a}):=\inf_{\gamma\in\Pi(G_{a^*},G_{\widehat a})}\int_{\R^V\times\R^V}\|x-y\|\dd\gamma(x,y),
\end{equation}
where $\Pi(G_{a^*},G_{\widehat a})$ denotes the set of couplings with marginals $G_{a^*}$ and $G_{\widehat a}$. Since both measures assign equal mass to exactly $K$ topic slots, the $1$-Wasserstein distance admits the following representation
\begin{equation}\label{eq:W1-perm}
 W_1(G_{a^*},G_{\widehat a})=\frac1K\min_{\tau\in\mathfrak S_K}\sum_{j=1}^K\|\widehat a_{\tau(j)}-a_j^*\|.
\end{equation}
We adopt the uniform topic measure $G_a$ rather than the weighted measure
$
G_{a,\alpha}:=\sum_{j=1}^Kw_j(\alpha)\delta_{a_j},
$
so that the Wasserstein loss assigns equal importance to the recovery of each topic, regardless of its population weight. 

\textbf{Label alignment.} Given a fitted parameters $(\widehat a,\widehat\alpha)$ and an optimal topic assignment $\tau^*\in\mathfrak S_K$, we define the aligned Dirichlet parameter vector as $\widehat\alpha^{\tau^*}:=(\widehat\alpha_{\tau^*(1)},\ldots,\widehat\alpha_{\tau^*(K)})$. To preserve the correspondence between topic vectors and their associated Dirichlet parameters, we apply the same permutation to both parameter vectors rather than matching them independently. Accordingly, the estimation error of the Dirichlet parameter vector is measured by $\|\widehat\alpha^{\tau^*}-\alpha^*\|_1$ under the optimal topic assignment $\tau^*$. 

\subsection{Topic Separation and Clustering}\label{sec:separation}
The inverse inequalities \eqref{eq:intro-inverse1},\eqref{eq:intro-inverse} are governed by the geometric configuration of the true topics. In particular, the minimum pairwise separation alone does not determine the latent parameter recovery rates, as these rates also depend on the diameter of the topic configuration and the number of topics within each cluster. Accordingly, we consider two geometric regimes, one without any cluster condition and the other characterized by well-separated clusters of topics. For the topic vectors $a=(a_1,\ldots,a_K)$, we define
\begin{equation}\label{eq:Delta}
 \Delta(a):=\min_{i\ne j\in[K]}\|a_i-a_j\|>0,
 \qquad
 \diam(a):=\max_{i,j\in[K]}\|a_i-a_j\|,
\end{equation}
as the minimum pairwise separation and the diameter of the topic configuration $a$, respectively. For ease of exposition, we denote $\Delta := \Delta(a^*)$. The multi-cluster geometric condition is defined as follows
\begin{definition}[Multi-cluster Regime]\label{def:multicluster}
Suppose that $[K]$ admits a partition $[K]=I_1\cup\cdots\cup I_L$, with $L\ge2$, into nonempty, pairwise disjoint subsets. We assume that
\begin{align*}
 &\|a_i^*-a_j^*\|\le C_0\Delta,\forall \, i\ne j\in I_\ell,\ 1\le\ell\le L;\\
 &\|a_i^*-a_j^*\|\ge D_0>0,\forall \,i\in I_{\ell_1},\ j\in I_{\ell_2},\ 1\le\ell_1\ne\ell_2\le L,
\end{align*}
where $C_0,D_0$ are constants independent of $\Delta$.
\end{definition}
For each $\ell\in[L]$, let $s_\ell:=|I_\ell|$ and $q:=\max_{\ell\in[L]}s_\ell$ denote the number of topics in cluster $\ell$ and the largest cluster size, respectively.  In the established inverse inequality \eqref{eq:intro-inverse}, within-cluster distances govern the dependence of the inverse inequalities on the potentially vanishing separation $\Delta$, whereas between-cluster distances are always at least $D_0$ and therefore contribute only through the multiplicative constants.

\subsection{Document Distribution Estimation and Parameter Estimation Rate}\label{sec:density}
To establish document distribution estimation rates, we consider the maximum likelihood estimator (MLE) over the joint parameter space $\mathbb S_V^K\times\Aset$. Given the $n$ independent documents $X^{(1)},\ldots,X^{(n)}$, we define the MLE $(\widehat a,\widehat\alpha)$ by
\begin{equation}\label{eq:mle}
 (\widehat a,\widehat\alpha)\in\mathop{\arg\max}_{(a,\alpha)\in \mathbb S_V^K \times \mathcal{A}}\sum_{i=1}^n\log p_{a,\alpha}^{(m)}\big(X^{(i)}\big).
\end{equation}
By the compactness of $\Si_V^K \times \mathcal{A}$ and the continuity of the document probability mass function $p^{(m)}_{a,\alpha}$, the maximum in \eqref{eq:mle} is attained. We subsequently express the estimation error in terms of the document-level $L^1$ distance.
\begin{proposition}[Finite-sample document distribution estimation]\label{prop:density}
There exists a constant $C(K,\mathcal{A})>0$ such that for every $n,m\ge1$ and $\eta\in(0,1)$, the MLE \eqref{eq:mle} satisfies
\begin{equation}\label{eq:density-rate}
 \PP_{a^*,\alpha^*}\Big\{d_m\big((a^*,\alpha^*),(\widehat a,\widehat\alpha)\big)>\varepsilon_{n,m,V}(\eta)\Big\}\le\eta,
\end{equation}
where $\displaystyle\varepsilon_{n,m,V}(\eta):=C(K,\mathcal{A})\sqrt{\frac{K(V-1)\log(2+nmV)+K\log(2+n)+\log(2/\eta)}n}$.
\end{proposition}
Proposition~\ref{prop:density}, proved in Appendix~\ref{app:density}, establishes a document distribution estimation rate of order $n^{-1/2}$ up to logarithmic factors. As a result, when $m \ge 2K$, Without a cluster condition, the inverse inequality \eqref{eq:intro-inverse1} implies that 
\begin{align}\label{eq:arbitrary-rate}
 W_1(G_{a^*},G_{\widehat a})
 =\mathcal O_{\mathbb P}
 \left(\frac{n^{-1/2}\log(nmV)}
 {\diam(a^*)^3\Delta^{2K-4}}\right), \qquad 
 \|\widehat\alpha^{\tau^*}-\alpha^*\|_1
 =\mathcal O_{\mathbb P}
 \left(\frac{n^{-1/2}\log(nmV)}
 {\diam(a^*)^3\Delta^{2K-3}}\right).
\end{align}
Meanwhile, under the \emph{Multi-Cluster Regime}, by the inverse inequality \eqref{eq:intro-inverse}, the corresponding rates are represented as 
\begin{align}\label{eq:multicluster-rate}
 W_1(G_{a^*},G_{\widehat a})
 =\mathcal O_{\mathbb P}
 \left(\frac{n^{-1/2}\log(nmV)}{\Delta^{2q-2}}\right), \qquad 
 \|\widehat\alpha^{\tau^*}-\alpha^*\|_1
 =\mathcal O_{\mathbb P}
 \left(\frac{n^{-1/2}\log(nmV)}{\Delta^{2q-1}}\right)
\end{align}
\section{Inverse Stability of Topic Vectors and Dirichlet Topic-Proportion}\label{sec:spatial}

In this section, we establish deterministic inverse inequalities relating the document-level $L^1$ distance to the discrepancies between the true and fitted topic vectors and their corresponding Dirichlet parameters. Throughout this section, we suppose $K\geq2$, $m\geq2K$, and $\alpha^*,\widehat\alpha\in\Aset=[\amin,\amax]^K$, where $0<\amin<\amax<\infty$. As a result, we have
\begin{equation}\label{eq:wmin}
 \min\left\{\min_{j\in[K]}w_j(\alpha^*),
 \min_{j\in[K]}w_j(\widehat\alpha)\right\}
 \geq\wmin:=\frac{\amin}{K\amax}.
\end{equation}
Our objective is to establish inverse inequalities that hold over arbitrary fitted Categorical Admixture model $(\widehat a, \widehat \alpha) \in \Si_V^K \times \mathcal{A}$. Specifically, under the \emph{Multi-Cluster Regime} with at least two clusters and $q=\max_{\ell\in[L]}|I_\ell|$, we aim to establish
\begin{equation}\label{eq:global-multicluster}
 d_m\left((a^*,\alpha^*),(\widehat a,\widehat \alpha)\right)\geq C(K,\Aset,D_0)\Big(
 \Delta^{2q-2}W_1(G_{\widehat a},G_{a^*})
 +\Delta^{2q-1}\|\widehat\alpha^{\tau^*}-\alpha^*\|_1
\Big).
\end{equation}
In contrast, under \emph{Arbitrary Regime}, the corresponding inverse inequality takes the form
\begin{equation}\label{eq:global-arbitrary}
 d_m\left((a^*,\alpha^*),(\widehat a,\widehat \alpha)\right)\geq C(K,\Aset)\diam(a^*)^3\Big(
 \Delta^{2K-4}W_1(G_{\widehat a},G_{a^*})
 +\Delta^{2K-3}\|\widehat\alpha^{\tau^*}-\alpha^*\|_1\Big),
\end{equation}
where, in both inequalities, $\tau^*$ is a suitable optimal assignment realizing $W_1(G_{\widehat a},G_{a^*})$. To establish \eqref{eq:global-multicluster} and \eqref{eq:global-arbitrary}, it suffices to derive separate inverse inequalities for the topic vectors and the Dirichlet parameters. Both developments rely on the polynomial moment duality established in Lemma~\ref{prop:duality-varying}, which yields
\begin{equation}\label{eq:duality-main}
 \left|\int P\dd\big(G_{a^*,\alpha^*}
 -G_{\widehat a,\widehat\alpha}\big)\right|
 \leq C(K,\Aset)\|P\|_{\coef}\left\{
 e_{2K}\big((a^*,\alpha^*),(\widehat a,\widehat\alpha)\big)
 +|\phi(\widehat\alpha)-\phi(\alpha^*)|
 \right\}
\end{equation}
for every polynomial $P$ of degree at most $2K$ on the joint span of the true and fitted topic vectors. We first establish an inverse inequality for the Dirichlet total concentration in Theorem~\ref{prop:total}, which controls the additional term \(|\phi(\widehat\alpha)-\phi(\alpha^*)|\) in \eqref{eq:duality-main}. We then derive the inverse inequalities for the topic vectors through polynomial interpolation arguments, established in Theorem~\ref{thm:spatial-arbitrary} and Theorem~\ref{thm:spatial-multicluster}. Next, leveraging the inverse inequality for the total concentration, we derive the desired inverse inequalities for the full Dirichlet parameter vector in Theorem~\ref{thm:dirichlet-arbitrary} and Theorem~\ref{thm:dirichlet-multicluster}. Since $e_{2K}((a^*,\alpha^*),(\widehat a,\widehat\alpha)) \le 2Kd_m((a^*,\alpha^*),(\widehat a,\widehat\alpha)) $, we establish both \eqref{eq:global-multicluster} and \eqref{eq:global-arbitrary} with $d_m\left((a,\alpha),(b,\beta)\right)$ replaced by the moment discrepancy $e_{2K}((a^*,\alpha^*),(\widehat a,\widehat\alpha))$, from which the stated document-level inverse inequalities \eqref{eq:intro-inverse1} and \eqref{eq:intro-inverse} follow.

\subsection{Inverse Inequality for the Dirichlet Total Concentration}
\label{sec:total}

We first establish the inverse inequality for the Dirichlet total concentration $\phi(\alpha)=\sum_{j=1}^K\alpha_j$. In contrast to Gaussian admixture models \cite{NguyenHo2026Gaussian}, the total concentration cannot be recovered directly from the ratio of covariance traces, since the covariance of a single word in \eqref{eq:two-word} depends only on the weighted mean rather than the weighted topic covariance. Instead, our argument builds upon the uniqueness of total concentration established in Proposition~\ref{prop:total}. 

\begin{theorem}[Inverse inequality for the total concentration]
\label{prop:total}
There exists a constant $C(K,\Aset)>0$ such that 
\begin{equation}\label{eq:total-stability}
 \diam(a^*)^{2K}|\phi(\widehat \alpha)-\phi(\alpha^*)|
 \leq C(K,\Aset)e_{2K}\big((a^*,\alpha^*),(\widehat a,\widehat\alpha)\big).
\end{equation}
\end{theorem}
The proof of Theorem~\ref{prop:total} is provided in \ref{app:proof-total}. An important consequence of \eqref{eq:total-stability} is that the inverse inequality for the total concentration is governed by the diameter of the true topics rather than its minimum pairwise separation. As a result, under the \emph{Multi-Cluster Regime} with at least two clusters separated by a fixed distance $D_0>0$, we have $\diam(a^*)\geq D_0$. Consequently, the inverse inequality \eqref{eq:total-stability} reduces to
$$
 |\phi(\widehat\alpha)-\phi(\alpha^*)|
 \leq C(K,\Aset,D_0)\,
 e_{2K}\big((a^*,\alpha^*),(\widehat a,\widehat\alpha)\big).
$$
This property distinguishes the recovery of the total concentration within different topic geometries.

\subsection{Inverse Inequality for the Topics}

First, we establish the inverse inequality for topic recovery without imposing any clustering conditions on the true topics.

\begin{theorem}[Inverse Inequality for the Topics under Arbitrary Regime]\label{thm:spatial-arbitrary}
For any $(\widehat a,\widehat \alpha)\in\Si_V^K\times \mathcal{A}$, we have
\begin{equation}\label{eq:spatial-arbitrary}
 e_{2K}\big((a^*,\alpha^*),(\widehat a,\widehat\alpha)\big)
 \geq C(K,\Aset)\diam(a^*)^3\Delta^{2K-4}W_1(G_{a^*},G_{\widehat a}).
\end{equation}
\end{theorem}
The proof is provided in Appendix~\ref{app:proof-arbitrary}. The inequality holds over all fitted topics without requiring any assumptions. The factor $\diam(a^*)$ arises from the dependence of the inverse inequality for the Dirichlet total concentration on the diameter of the true topics. 

Turning to the \emph{Multi-Cluster Regime}, the separation exponent can be refined in terms of the maximum cluster cardinality $q:=\max_{\ell\in[L]}|I_\ell|$, where $[K]=I_1\cup\cdots\cup I_L$ denotes the corresponding partition of the true topics.

\begin{theorem}[Inverse Inequality for the Topics under Multi-Cluster Regime]\label{thm:spatial-multicluster}
Suppose the true topics satisfy a multi-cluster condition~\ref{def:multicluster} with fixed parameters $C_0,D_0>0$. Then, for every $\widehat a\in\Si_V^K$, $\widehat\alpha\in\Aset$, we have
\begin{equation}\label{eq:spatial-multicluster}
 e_{2K}\big((a^*,\alpha^*),(\widehat a,\widehat\alpha)\big)
 \geq C(K,\Aset,D_0)\Delta^{2q-2}W_1(G_{a^*},G_{\widehat a}),
\end{equation}
\end{theorem}

The proof is provided in Appendix~\ref{app:proof-multicluster}. The positive between-cluster separation $D_0$ eliminates the diameter-dependent penalty associated with the unknown total concentration and reduces the separation factor from $\diam(a^*)^3\Delta^{2K-4}$ to $\Delta^{2q-2}$. The sharpness of the resulting separation factors is established in Section~\ref{sec:minimax}.

\noindent\textbf{Dependence on document length.} In contrast to Gaussian Admixture models \citep{NguyenHo2026Gaussian}, where within-document repeated observations contribute to faster topic recovery, no such improvement holds for Categorical Admixture models. The following example establishes this distinction by constructing two topic configurations whose document-level $L^1$ distance remains bounded by a constant multiple of their Wasserstein distance, independently of the document length.

\begin{example}
Let $V=K=2$, $0<c_1<c_2<1$, and $\alpha=\beta=(1,1)$. Consider two topic configurations $a=(a_1,a_2)$ and $b=(b_1,b_2)$ given by
$a_1=(c_1,1-c_1)$, $b_1=(c_1+h,1-c_1-h)$, and $a_2=b_2=(c_2,1-c_2)$,
where $0<h<c_2-c_1$. Then, we have $W_1(G_a,G_b)=h/\sqrt2$. Furthermore, by the data-processing inequality for Total Variation distance, we obtain that 
\begin{align*}
    d_m\big((a,\alpha),(b,\beta)\big) &\leq 2\TV\big(\mathrm{Uniform}[c_1,c_2],\mathrm{Uniform}[c_1+h,c_2]\big)\\
    &= \int_0^1\left|  
 \frac{\ind\{c_1\leq z\leq c_2\}}{c_2-c_1}
 -\frac{\ind\{c_1+h\leq z\leq c_2\}}{c_2-c_1-h}
 \right|\dd z
 \leq\frac{2h}{c_2-c_1},\forall \, m \ge 1.
\end{align*}
Consequently, there exist no constants $c>0$ and $s\in\R$, independent of $m$, such that
$
 d_m\big((a,\alpha),(b,\beta)\big)
 \geq c[1\wedge \sqrt m\,\Delta^sW_1(G_a,G_b)]
$.
\end{example}

\subsection{Inverse Inequalities for the Dirichlet Parameters}
\label{sec:global-dirichlet}

We next establish inverse inequalities for the Dirichlet topic-proportion parameters.

\begin{theorem}[Inverse Inequality for Dirichlet parameter under Arbitrary Regime]
\label{thm:dirichlet-arbitrary}
For every $\widehat a\in\Si_V^K$ and $\widehat\alpha\in\Aset$, we have
\begin{equation}\label{eq:dirichlet-arbitrary}
 e_{2K}\big((a^*,\alpha^*),(\widehat a,\widehat\alpha)\big)
 \geq C(K,\Aset)\diam(a^*)^3\Delta^{2K-3}
 \|\widehat\alpha^{\tau^*}-\alpha^*\|_1,
\end{equation}
\end{theorem}
The proof of Theorem~\ref{thm:dirichlet-arbitrary} is deferred in Appendix~\ref{app:proof-dirichlet-arbitrary}. Similar to topic recovery,
under the \emph{Multi-Cluster Regime}, the separation exponent can be refined in terms of the maximum cluster cardinality $q$, while the dependence on the diameter of the true topics is eliminated.

\begin{theorem}[Inverse Inequality for Dirichlet parameter under Multi-Cluster Regime]
\label{thm:dirichlet-multicluster}
Suppose the true topics satisfy the multi-cluster condition~\ref{def:multicluster} with fixed parameters $C_0,D_0>0$. Then, for every $\widehat a\in\Si_V^K$ and $\widehat\alpha\in\Aset$, we have
\begin{equation}\label{eq:dirichlet-multicluster}
 e_{2K}\big((a^*,\alpha^*),(\widehat a,\widehat\alpha)\big)
 \geq C(K,\Aset,D_0)\Delta^{2q-1}
 \|\widehat\alpha^{\tau^*}-\alpha^*\|_1.
\end{equation}
\end{theorem}
The proof is provided in Appendix~\ref{app:proof-dirichlet-multicluster}. Compared with the inverse inequalities for the topic vectors in Theorem~\ref{thm:spatial-arbitrary} and Theorem~\ref{thm:spatial-multicluster}, the bounds for the Dirichlet parameters involve an additional factor of $\Delta$. Together with the inverse inequalities for the topic vectors, these results establish the joint latent parameter recovery in Categorical Admixture models.

\section{Minimax Rates under Different Topic Geometry}\label{sec:minimax}

The inverse inequalities \eqref{eq:intro-inverse1} and \eqref{eq:intro-inverse}, together with Proposition~\ref{prop:density}, yield the recovery rates for topic vectors and Dirichlet parameters in \eqref{eq:arbitrary-rate} and \eqref{eq:multicluster-rate} under \emph{Arbitrary Regime} and \emph{Multi-Cluster Regime}, respectively. To establish their sharpness, we derive minimax rates that characterize the joint dependence of these rates on \(n\), \(m\), \(\Delta(a)\), and \(\diam(a)\). Without multi-cluster condition, the minimax rates are proportional to \(n^{-1/2}(\diam(a)^2+m^{-1})^K\) divided by the corresponding separation factors \(\diam(a)^3\Delta(a)^{2K-4}\) and \(\diam(a)^3\Delta(a)^{2K-3}\) in Theorems~\ref{thm:spatial-arbitrary} and \ref{thm:dirichlet-arbitrary}. With multi-cluster condition, we establish the sharpness of the separation factors \(\Delta(a)^{2q-2}\) and \(\Delta(a)^{2q-1}\) in Theorems~\ref{thm:spatial-multicluster} and \ref{thm:dirichlet-multicluster} at every document length \(m\geq2K\) under suitable conditions on the Dirichlet parameters.

For a parameter class $\Theta\subseteq\Si_V^K\times\Aset$, a target 
functional $T(a,\alpha)$, and a nonnegative loss function $\mathcal L$, 
we define the minimax risk
\begin{equation}\label{eq:minimax-risk}
 \Risk_{n,m}(\Theta,\mathcal L)
 :=\inf_{\widehat T}\sup_{(a,\alpha)\in\Theta}
 \E_{a,\alpha}\left[
 \mathcal L\big(\widehat T,T(a,\alpha)\big)
 \right],
\end{equation}
where the infimum is taken over all measurable estimators based on 
$n$ independent documents, each containing $m$ words. We consider 
the recovery losses $W_1:=W_1(G_{\widehat a},G_a)$ and 
$\|\widehat\alpha-\alpha\|_{\mathfrak S}
:=\|\widehat\alpha^{\tau^*}-\alpha\|_1$. 
Our minimax lower-bound constructions exploit local perturbations of topic vectors satisfying geometric conditions and, when 
appropriate, the data-processing inequality to transfer lower bounds 
from the latent word-probability distributions to the document 
distributions. The resulting minimax rates characterize the worst-case recovery errors for topic vectors and Dirichlet parameters.

\subsection{Arbitrary Regime}\label{sec:minimax-arbitrary}

Without a cluster condition, we consider topic configurations whose minimum separation is bounded below by \(\delta\) and whose diameter is of order \(D\). For \(0<\delta\leq D \le \overline{D}\), where \(\overline{D}>0\) is a sufficiently small constant, we define the parameter class
\begin{equation}\label{eq:arbitrary-class}
\Theta_{\mathrm{arb}}(\delta,D):=\big\{(a,\alpha)\in\Si_V^K\times\Aset:\ \Delta(a)\geq\delta,\ D\leq\diam(a)\leq2KD\big\}.
\end{equation}
The restriction \(D\leq\diam(a)\leq2KD\) ensures that the diameter remains comparable to \(D\) over the parameter class. The minimax rates for \emph{Arbitrary Regime} are expressed as follows
\begin{theorem}[Minimax rates under Arbitrary Regime]\label{thm:minimax-arbitrary}
Let $K\geq3$. For every 
$n\geq1$, $m\geq2K$, and $0<\delta\leq D \le \overline{D}$, the 
following statements hold.
\begin{enumerate}[(i)]
\item \emph{Upper bounds.} For any Dirichlet compact parameter space $\mathcal A = [\amin, \amax]^K$, we have
\begin{equation}\label{eq:arb-upper}
\begin{aligned}
 \Risk_{n,m}\big(\Theta_{\mathrm{arb}}(\delta,D),W_1\big)
 &\leq C\min\left\{1,
 \frac{(D^2+m^{-1})^K}{\sqrt n\,D^3\delta^{2K-4}}\right\},\\
 \Risk_{n,m}\big(\Theta_{\mathrm{arb}}(\delta,D),\|\cdot\|_{\mathfrak S}\big)
 &\leq C\min\left\{1,
 \frac{(D^2+m^{-1})^K}{\sqrt n\,D^3\delta^{2K-3}}\right\}.
\end{aligned}
\end{equation}

\item \emph{Lower bounds.} If $mD^2 \le C_1$ or $\amax>4K-6$, then we have 
\begin{equation}\label{eq:arb-lower}
\begin{aligned}
 \Risk_{n,m}\big(\Theta_{\mathrm{arb}}(\delta,D),W_1\big)
 &\geq c\min\left\{\delta,
 \frac{(D^2+m^{-1})^K}{\sqrt n\,D^3\delta^{2K-4}}\right\},\\
 \Risk_{n,m}\big(\Theta_{\mathrm{arb}}(\delta,D),\|\cdot\|_{\mathfrak S}\big)
 &\geq c\min\left\{1,
 \frac{(D^2+m^{-1})^K}{\sqrt n\,D^3\delta^{2K-3}}\right\}.
\end{aligned}
\end{equation}
\end{enumerate}
where $C$, $c$, and $C_1$ depend only on $K$ and $\mathcal A$ and are independent of $m$, $n$, $\delta$, and $D$.
\end{theorem}
The proof of Theorem~\ref{thm:minimax-arbitrary} is provided in 
Appendix~\ref{app:proof-minimax-arbitrary}. Consequently, under the condition 
$\amax>4K-6$, Theorem~\ref{thm:minimax-arbitrary} yields
\begin{equation}\label{eq:arb-rate}
 \Risk_{n,m}\big(\Theta_{\mathrm{arb}}(\delta,D),W_1\big)
 \asymp\frac{(D^2+m^{-1})^K}{\sqrt n\,D^3\delta^{2K-4}},
 \qquad
 \Risk_{n,m}\big(\Theta_{\mathrm{arb}}(\delta,D),\|\cdot\|_{\mathfrak S}\big)
 \asymp\frac{(D^2+m^{-1})^K}{\sqrt n\,D^3\delta^{2K-3}},
\end{equation}
for every $n\geq1$ and $m\geq2K$ satisfying $\sqrt{n}D^3\delta^{2K-3} \gtrsim (D^2+m^{-1})^K$.
Without the condition $\amax>4K-6$, the equivalences in 
\eqref{eq:arb-rate} remain valid for every compact parameter space $\mathcal A$ whenever $mD^2\leq C_1$. The separation factors 
in the denominators of \eqref{eq:arb-rate} correspond to the 
stability factors $\diam(a^*)^3\Delta^{2K-4}$ and 
$\diam(a^*)^3\Delta^{2K-3}$ established in 
Theorems~\ref{thm:spatial-arbitrary} and 
\ref{thm:dirichlet-arbitrary}, respectively.

\paragraph{Dependence on document length.}
The minimax rates in \eqref{eq:arb-rate} exhibit a transition at 
$m\asymp D^{-2}$. When $mD^2\lesssim1$, 
we have $(D^2+m^{-1})^K\asymp m^{-K}$, yielding the minimax rates
\[
 \frac{m^{-K}}{\sqrt n\,D^3\delta^{2K-4}}
 \qquad\text{and}\qquad
 \frac{m^{-K}}{\sqrt n\,D^3\delta^{2K-3}}
\]
for topic vectors and Dirichlet parameters, respectively. In this regime, the matching minimax bounds in \eqref{eq:arb-rate} characterize the optimal improvement in both topic and Dirichlet parameter recovery with respect to document length, with the corresponding risks decreasing at order \(m^{-K}\). 
When $mD^2\gtrsim1$, under the condition $\amax>4K-6$, 
the corresponding minimax rates become
\[
 \frac{D}{\sqrt n}\left(\frac{D}{\delta}\right)^{2K-4}
 \qquad\text{and}\qquad
 \frac{1}{\sqrt n}\left(\frac{D}{\delta}\right)^{2K-3}.
\]
Thus, the minimax rates remain unchanged in order as document length increases, while keeping their dependence on the relative separation \(\delta/D\), even when \(mD^2\to\infty\). The condition $\amax>4K-6$ allows us to choose
$\alpha_K>4K-6$ such that
\[
 \PP_\alpha(\Pi_K\leq u)
 \asymp u^{\alpha_K}=o(u^{4K-6}),
 \text{ where } u\to 0.
\]
This is the probability that the total proportion of the first \(K-1\) closely spaced topics is at least \(1-u\). The resulting decay rate allows us to establish the minimax rates over all document lengths \(m\geq2K\).

\paragraph{Fixed document length.}
For every fixed \(m\geq2K\), the factor \((D^2+m^{-1})^K\) is bounded by $m^{-K}$ and $(D^2+m^{-1})^K$. Consequently, two minimax rates in \eqref{eq:arb-rate} are of order \(n^{-1/2}D^{-3}\delta^{-(2K-4)}\) and \(n^{-1/2}D^{-3}\delta^{-(2K-3)}\) for topic vectors and Dirichlet parameters, respectively, up to constants depending on \(m\). These results establish the sharpness of the latent recovery rate in Theorems~\ref{thm:spatial-arbitrary} and Theorem~\ref{thm:dirichlet-arbitrary}. 

\subsection{Multi-cluster Regime}\label{sec:minimax-multicluster}

Under the multi-cluster condition, we consider topic configurations with minimum separation of at least $\delta$ and maximum cluster cardinality of at most $q$. For $2\leq q\leq K-1$ and $\delta>0$, let $\Theta_{\mathrm{mc}}(\delta)$ denote the set of parameters $(a,\alpha)\in\Si_V^K\times\Aset$ satisfying Multi-Cluster Definition~\ref{def:multicluster} with fixed constants $C_0,D_0>0$, $\Delta(a)\geq\delta$, and $\max_{\ell\in[L]}|I_\ell|\leq q$. Throughout this subsection, we assume \((K-q)\amax>4q-2\)$, C_0\geq4q$, and $(K-q)D_0\leq1/2$ to ensure that the binary topic configurations constructed in the minimax lower-bound proofs belong to $\Theta_{\mathrm{mc}}(\delta)$ for sufficiently small $\delta>0$.

\begin{theorem}[Minimax rates under separated clusters]
\label{thm:minimax-multicluster}
Let $2\leq q\leq K-1$. For every $n\geq1$,
$m\geq2K$, and sufficiently small $\delta>0$, 
the following statements hold.
\begin{enumerate}[(i)]
\item \emph{Upper bounds.} We have
\begin{equation}\label{eq:mc-upper}
\begin{aligned}
 \Risk_{n,m}\big(\Theta_{\mathrm{mc}}(\delta),W_1\big)
 &\leq C\min\left\{1,
 \frac{1}{\sqrt n\,\delta^{2q-2}}\right\},\\
 \Risk_{n,m}\big(\Theta_{\mathrm{mc}}(\delta),
 \|\cdot\|_{\mathfrak S}\big)
 &\leq C\min\left\{1,
 \frac{1}{\sqrt n\,\delta^{2q-1}}\right\}.
\end{aligned}
\end{equation}

\item \emph{Lower bounds.} We have
\begin{equation}\label{eq:mc-lower}
\begin{aligned}
 \Risk_{n,m}\big(\Theta_{\mathrm{mc}}(\delta),W_1\big)
 &\geq c\min\left\{\delta,
 \frac{1}{\sqrt n\,\delta^{2q-2}}\right\},\\
 \Risk_{n,m}\big(\Theta_{\mathrm{mc}}(\delta),
 \|\cdot\|_{\mathfrak S}\big)
 &\geq c\min\left\{1,
 \frac{1}{\sqrt n\,\delta^{2q-1}}\right\}.
\end{aligned}
\end{equation}
\end{enumerate}
Here, $C,c>0$ depend only on $K$, $\Aset$, $C_0$, and
$D_0$, independently of $n$, $m$, and $\delta$.
\end{theorem}

The proof of Theorem~\ref{thm:minimax-multicluster} is provided in Appendix~\ref{app:proof-minimax-multicluster}. Under the condition $(K-q)\amax>4q-2$, Theorem~\ref{thm:minimax-multicluster} yields
\begin{equation}\label{eq:mc-rate}
 \Risk_{n,m}\big(\Theta_{\mathrm{mc}}(\delta),W_1\big)
 \asymp\frac{1}{\sqrt n\,\delta^{2q-2}},
 \qquad
 \Risk_{n,m}\big(\Theta_{\mathrm{mc}}(\delta),\|\cdot\|_{\mathfrak S}\big)
 \asymp\frac{1}{\sqrt n\,\delta^{2q-1}},
\end{equation}
for every $n\geq1$ and $m\geq2K$ satisfying
$\sqrt n\,\delta^{2q-1}\gtrsim1$.
These rates establish the sharpness of the separation exponents
$2q-2$ and $2q-1$ in Theorems~\ref{thm:spatial-multicluster}
and~\ref{thm:dirichlet-multicluster}, respectively.

\paragraph{Dependence on document length.}
Unlike the arbitrary regime in Theorem~\ref{thm:minimax-arbitrary},
the minimax rates in \eqref{eq:mc-rate} are independent of
the document length $m$. In particular, increasing the document
length does not improve the order of the minimax risks for
either topic vectors or Dirichlet parameters. The fixed separation \(D_0\) between clusters ensures that \(\diam(a^*)\geq D_0\), independently of the minimum topic separation \(\Delta\).

The condition $(K-q)\amax>4q-2$ ensures that the Dirichlet
parameters associated with the $K-q$ topics outside the
largest cluster can be chosen such that
$\sum_{j=q+1}^K\alpha_j>4q-2$. When $q=K-1$, the condition reduces to $\amax>4K-6$,
as in Theorem~\ref{thm:minimax-arbitrary}(ii). The condition $(K-q)\amax>4q-2$ allows us to choose the Dirichlet parameters such that $\sum_{j=q+1}^K\alpha_j>4q-2$. Under this choice, we have 
\[
 \PP_\alpha\left(\sum_{j=q+1}^K\Pi_j\leq u\right)
 \asymp u^{\sum_{j=q+1}^K\alpha_j}
 =o(u^{4q-2}), \text{ where } u \to 0.
\]
Thus, documents assigning nearly all their topic proportions to the largest cluster occur with sufficiently small probability. This condition allows us to control the Hellinger distance between the perturbed latent word-probability distributions, thereby establishing the minimax lower bounds.
 
\section{Empirical Analysis}\label{sec:empirical}

In this section, we numerically investigate the dependence of the estimation errors for topic vectors and Dirichlet parameters on the number of documents \(n\), the document length \(m\), the minimum topic separation \(\Delta\), and the diameter \(\diam(a^*)\). We compare the observed convergence rates with the theoretical results derived from the inverse inequalities in Section~\ref{sec:spatial} and the minimax rates in Section~\ref{sec:minimax}.

\paragraph{Data generation and setup.}
We generate $n$ independent documents of length $m$ from the Categorical Admixture model with a vocabulary of size $V=2$, so that each topic takes the form $a_j^*=(p_j,1-p_j)$ and $\|a_i^*-a_j^*\|=\sqrt2\,|p_i-p_j|$. We consider two geometric regimes, in which the topics are centered at $1/2$.

In the \emph{Arbitrary Regime}, we take $K=3$ topics with
\begin{equation}\label{eq:emp-config}
 p_2=p_1+\frac{\Delta}{\sqrt2},\qquad p_3=p_1+\frac{D}{\sqrt2},\qquad D\asymp\Delta^{s},\quad s\in(0,1].
\end{equation}
By construction, $\Delta(a^*)=\Delta$ and $\diam(a^*)=D$, so that both the diameter and the minimum separation approach zero, at different rates when $s<1$.

\begin{figure}[!t]
\centering
\begin{subfigure}[t]{0.35\textwidth}\centering
\includegraphics[width=\linewidth]{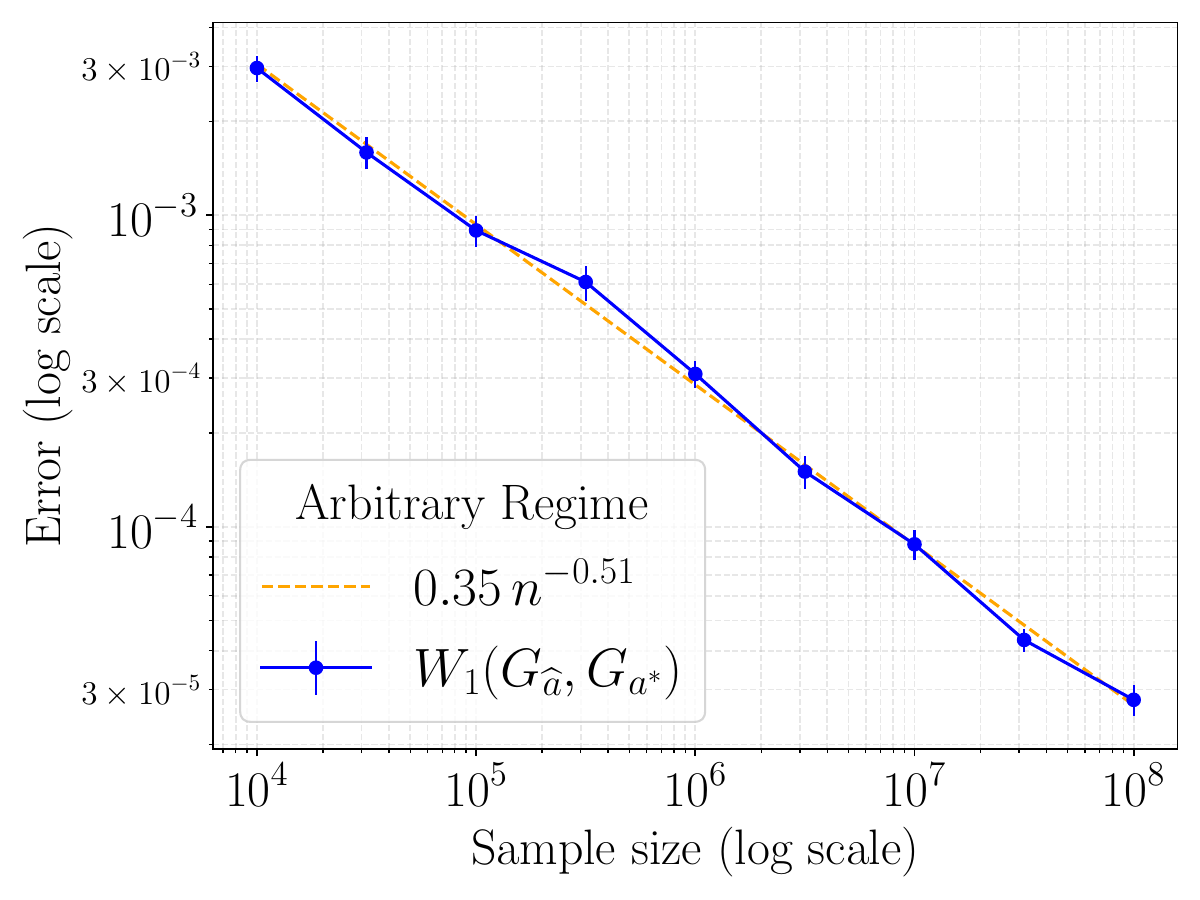}
\caption{Topic error versus $n$}\label{fig:emp-n-a}
\end{subfigure}
\begin{subfigure}[t]{0.35\textwidth}\centering
\includegraphics[width=\linewidth]{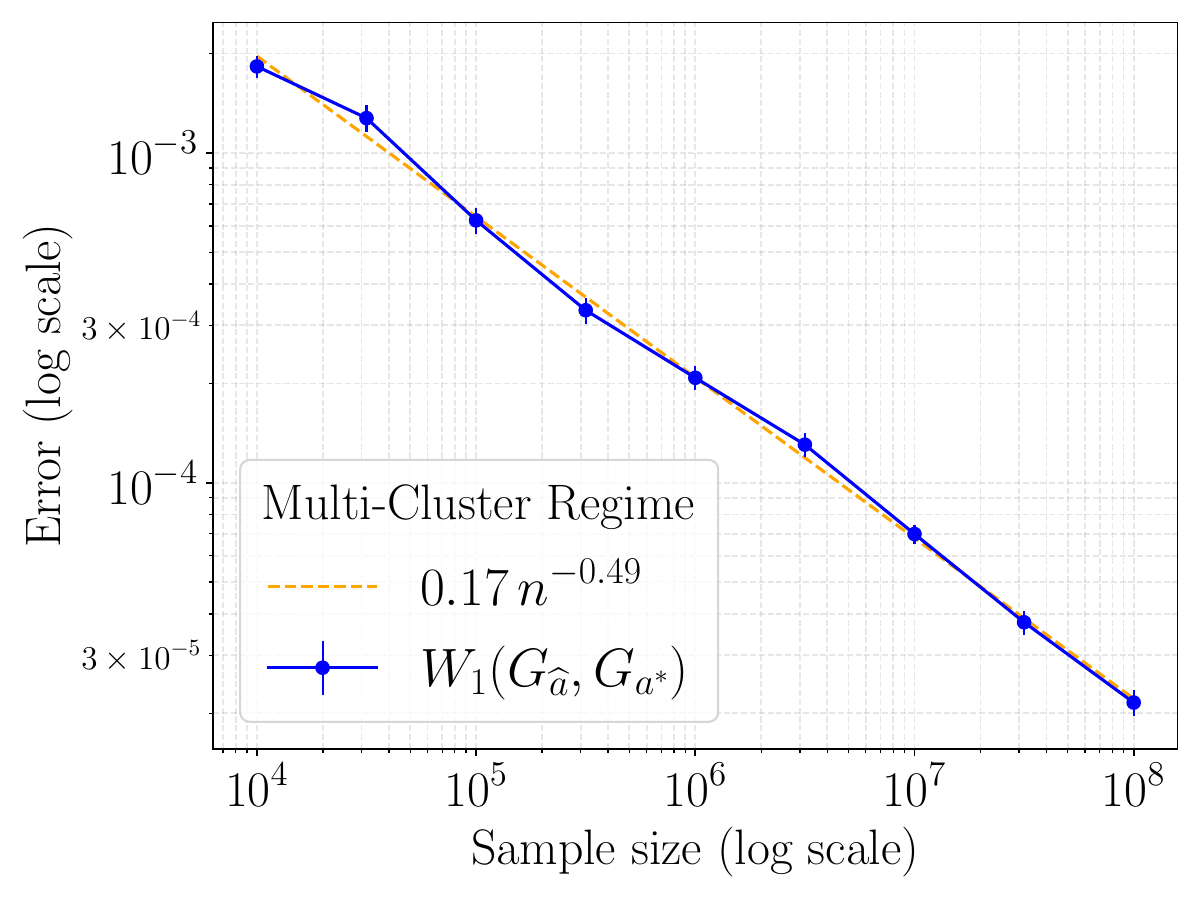}
\caption{Topic error versus $n$}\label{fig:emp-n-b}
\end{subfigure}
\begin{subfigure}[t]{0.35\textwidth}\centering
\includegraphics[width=\linewidth]{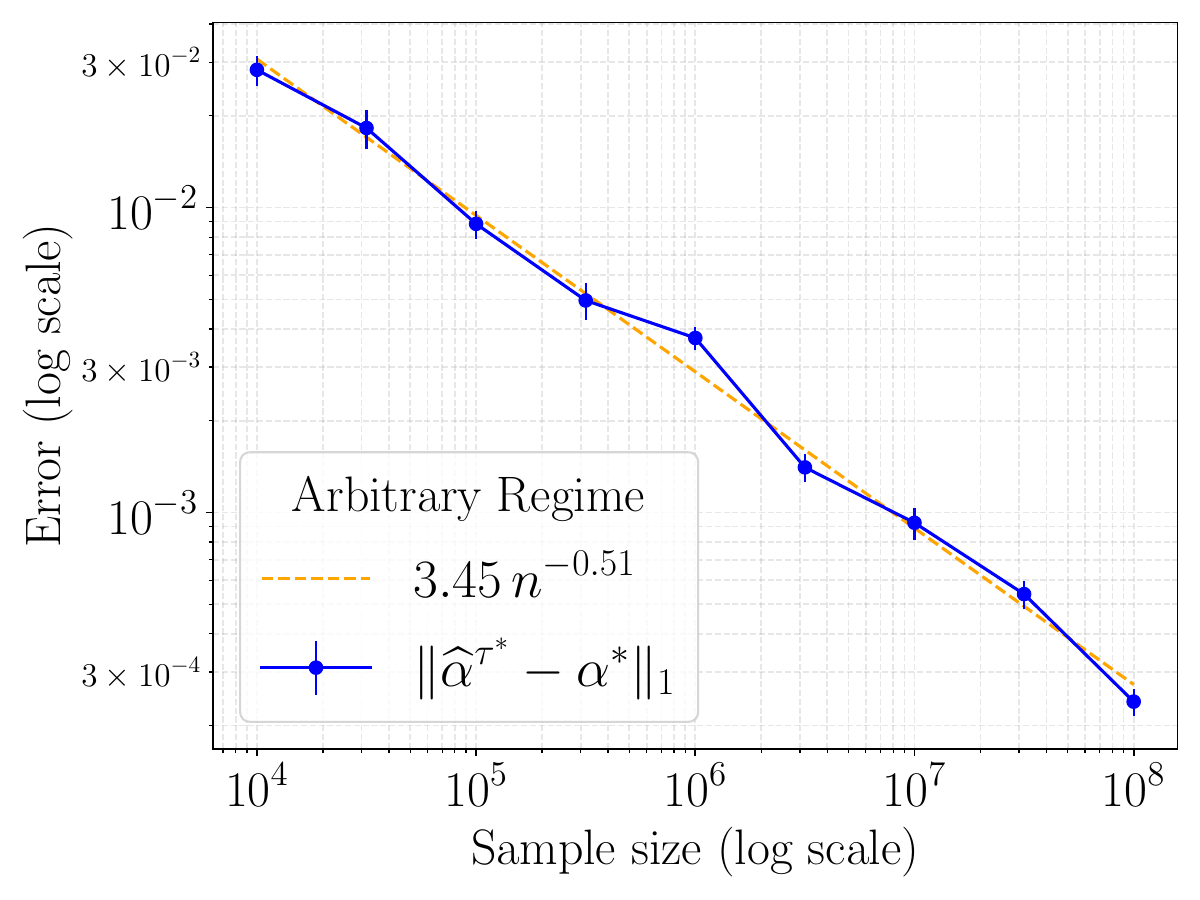}
\caption{Dirichlet parameter error versus $n$}\label{fig:emp-n-c}
\end{subfigure}
\begin{subfigure}[t]{0.35\textwidth}\centering
\includegraphics[width=\linewidth]{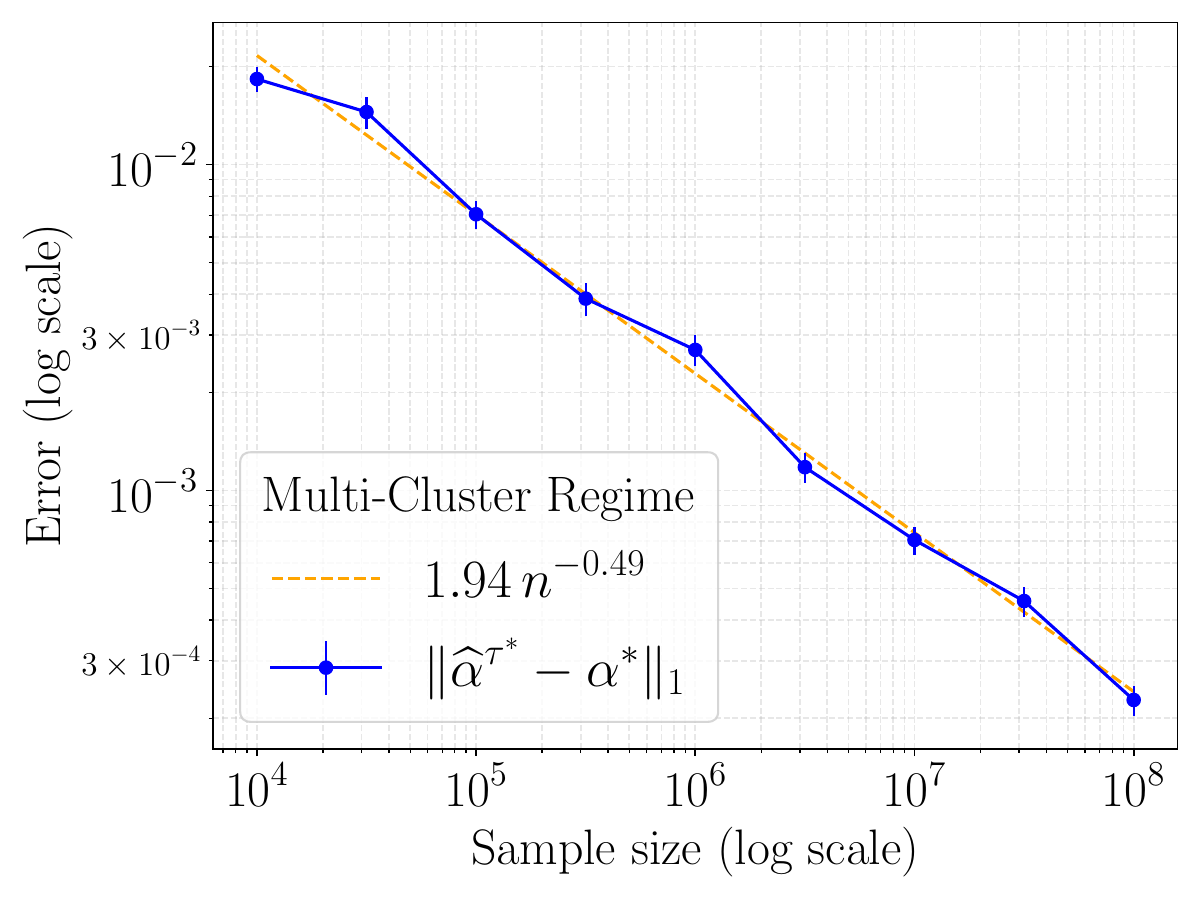}
\caption{Dirichlet parameter error versus $n$}\label{fig:emp-n-d}
\end{subfigure}
\caption{Log-log plots of the errors versus the number of documents $n$, for documents of length $m=256$. The top and bottom rows show the topic error and the Dirichlet parameter error, respectively.}
\label{fig:emp-n}
\end{figure}

\begin{figure}[!t]
\centering
\begin{subfigure}[t]{0.35\textwidth}\centering
\includegraphics[width=\linewidth]{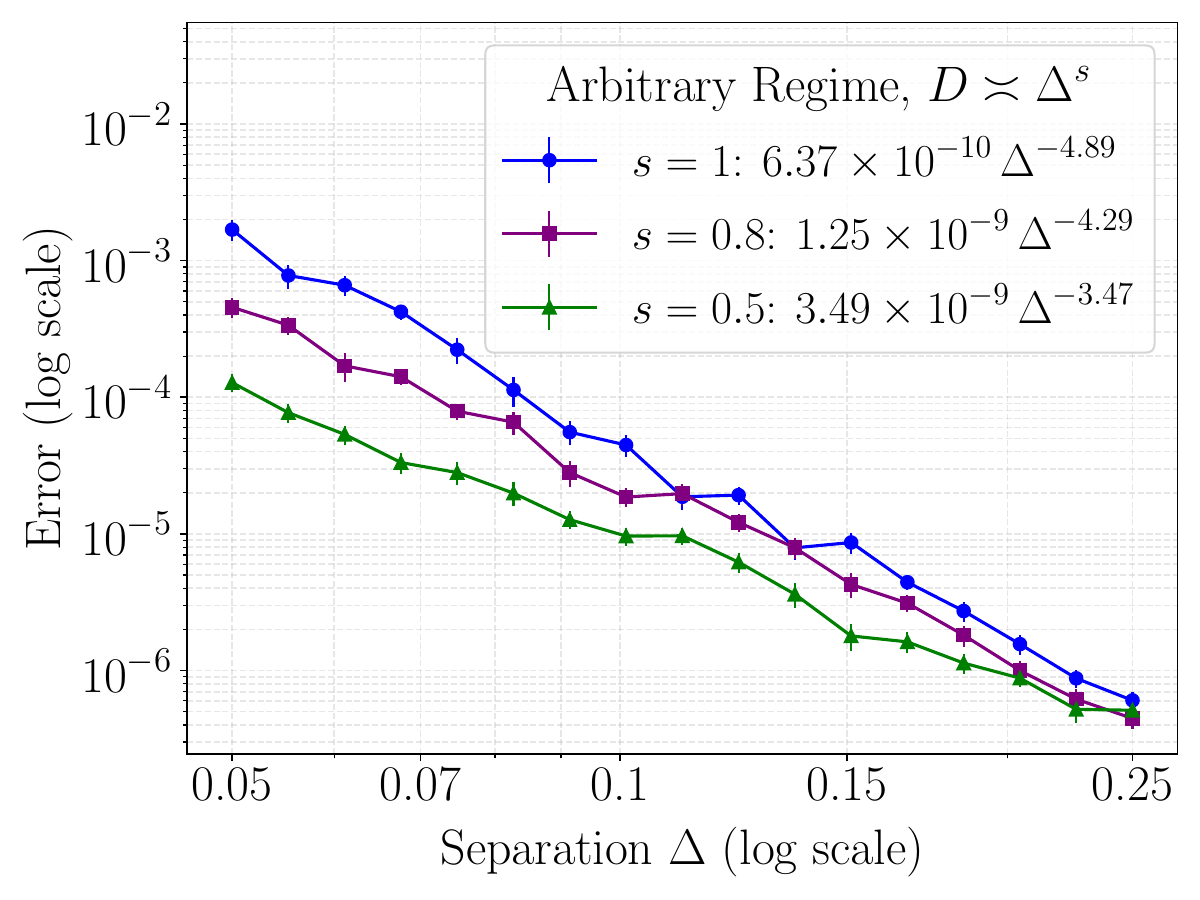}
\caption{Topic error versus $\Delta$}\label{fig:emp-delta-a}
\end{subfigure}
\begin{subfigure}[t]{0.35\textwidth}\centering
\includegraphics[width=\linewidth]{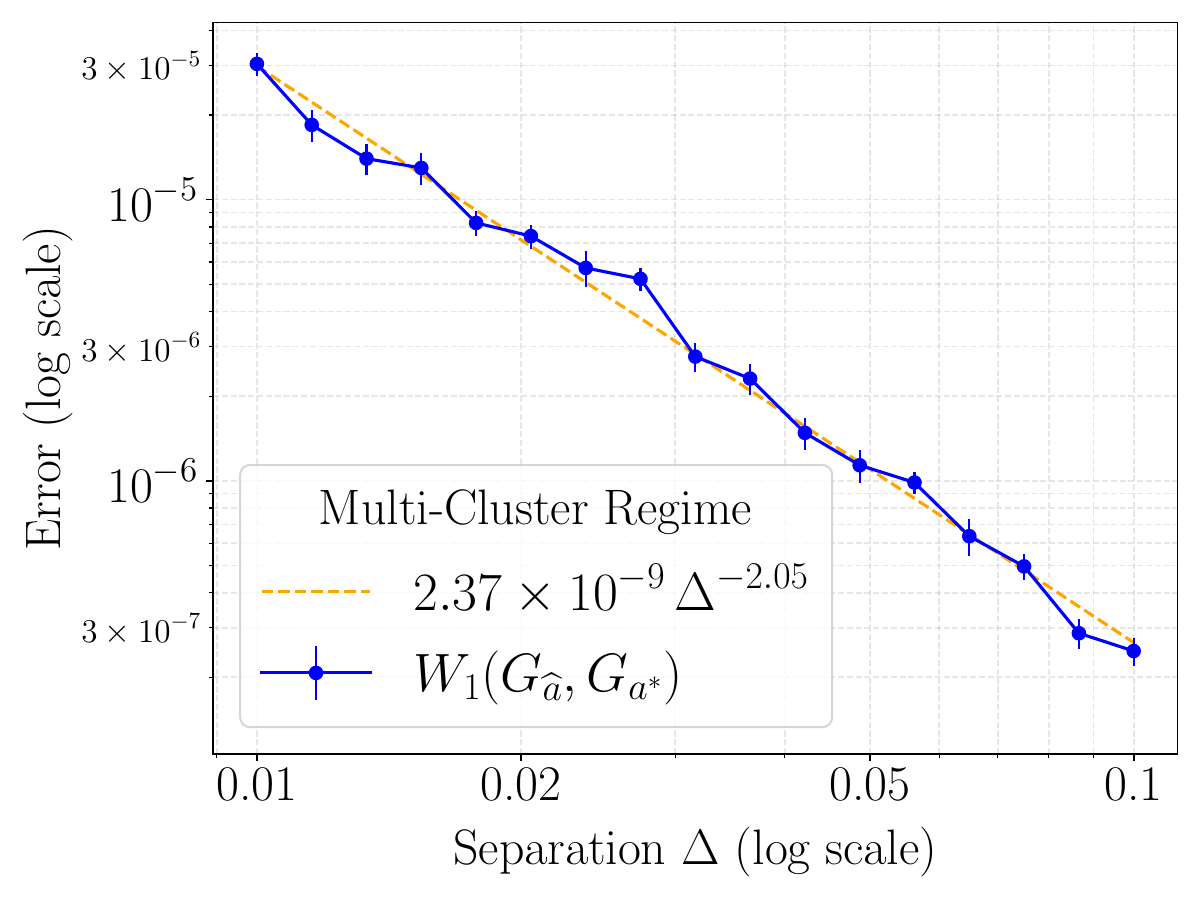}
\caption{Topic error versus $\Delta$}\label{fig:emp-delta-b}
\end{subfigure}
\begin{subfigure}[t]{0.35\textwidth}\centering
\includegraphics[width=\linewidth]{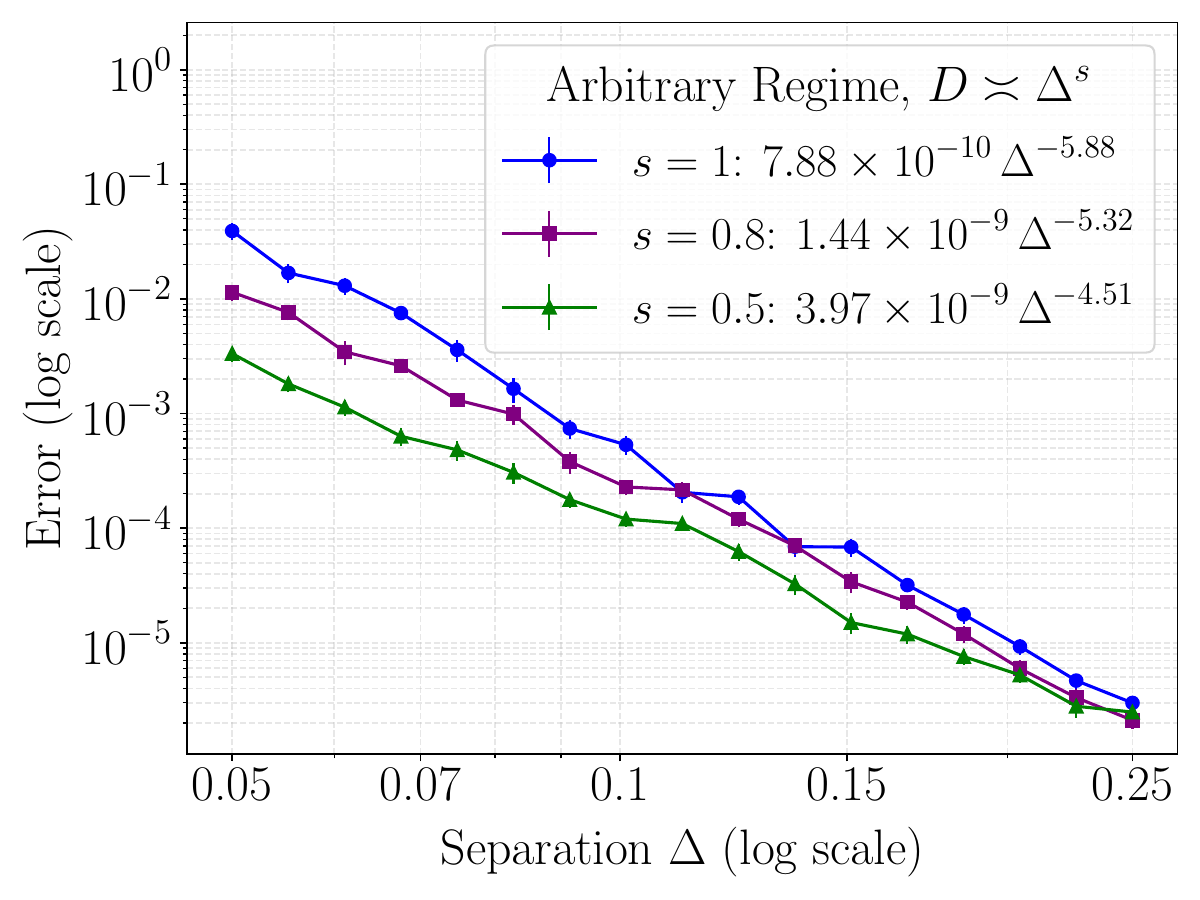}
\caption{Dirichlet parameter error versus $\Delta$}\label{fig:emp-delta-c}
\end{subfigure}
\begin{subfigure}[t]{0.35\textwidth}\centering
\includegraphics[width=\linewidth]{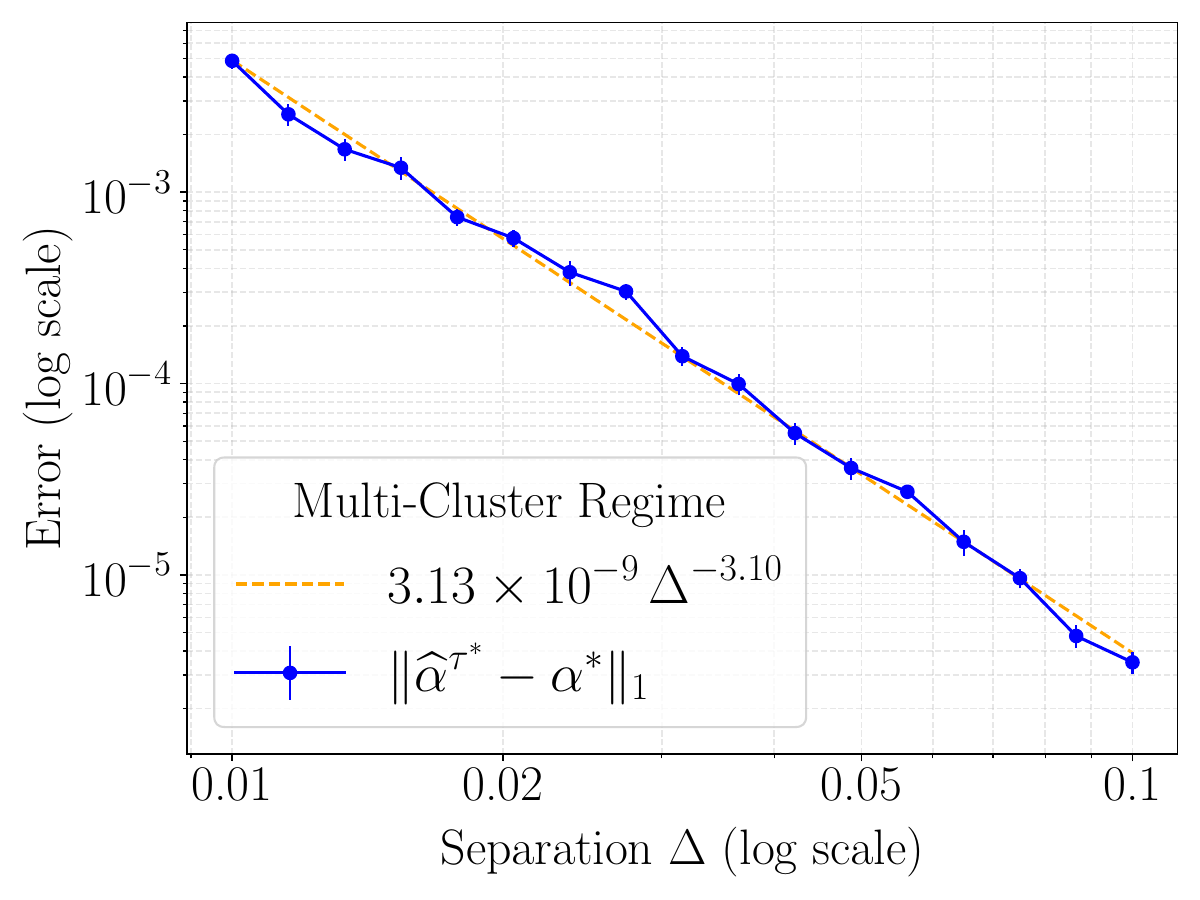}
\caption{Dirichlet parameter error versus $\Delta$}\label{fig:emp-delta-d}
\end{subfigure}
\caption{Log-log plots of the errors versus the separation $\Delta$, for $n=10^{15}$. The top and bottom rows show the topic error and the Dirichlet parameter error, respectively.}
\label{fig:emp-delta}
\end{figure}

\begin{figure}[!t]
\centering
\begin{subfigure}[t]{0.35\textwidth}\centering
\includegraphics[width=\linewidth]{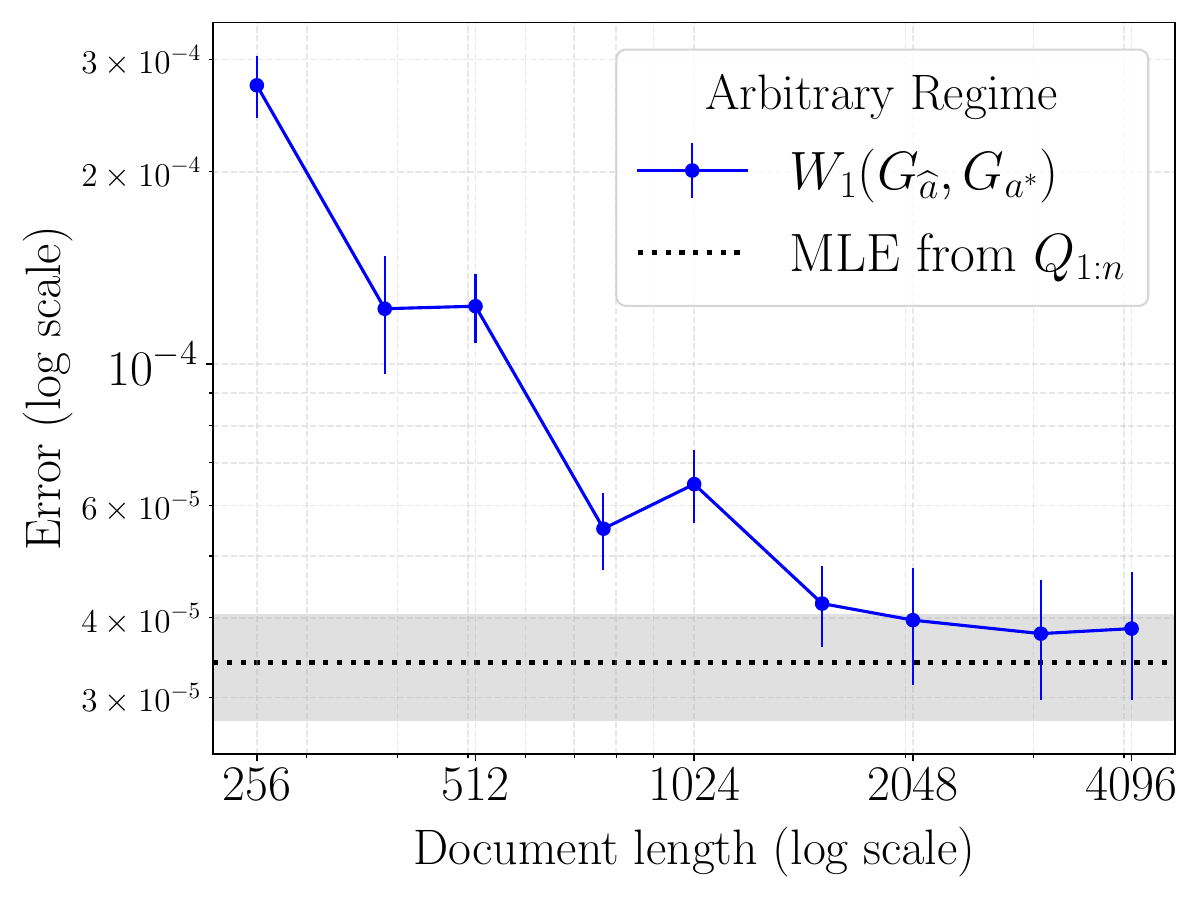}
\caption{Topic error versus $m$}\label{fig:emp-m-a}
\end{subfigure}
\begin{subfigure}[t]{0.35\textwidth}\centering
\includegraphics[width=\linewidth]{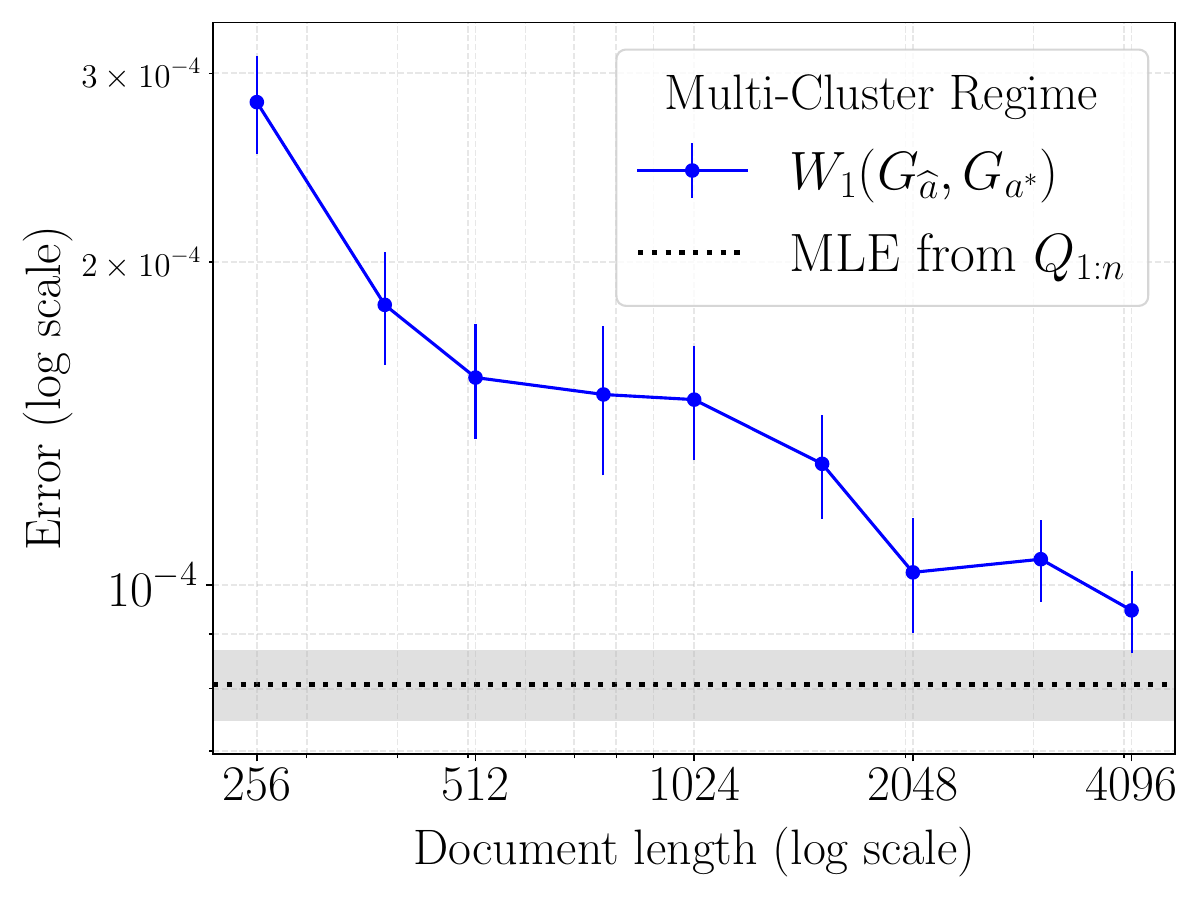}
\caption{Topic error versus $m$}\label{fig:emp-m-b}
\end{subfigure}
\begin{subfigure}[t]{0.35\textwidth}\centering
\includegraphics[width=\linewidth]{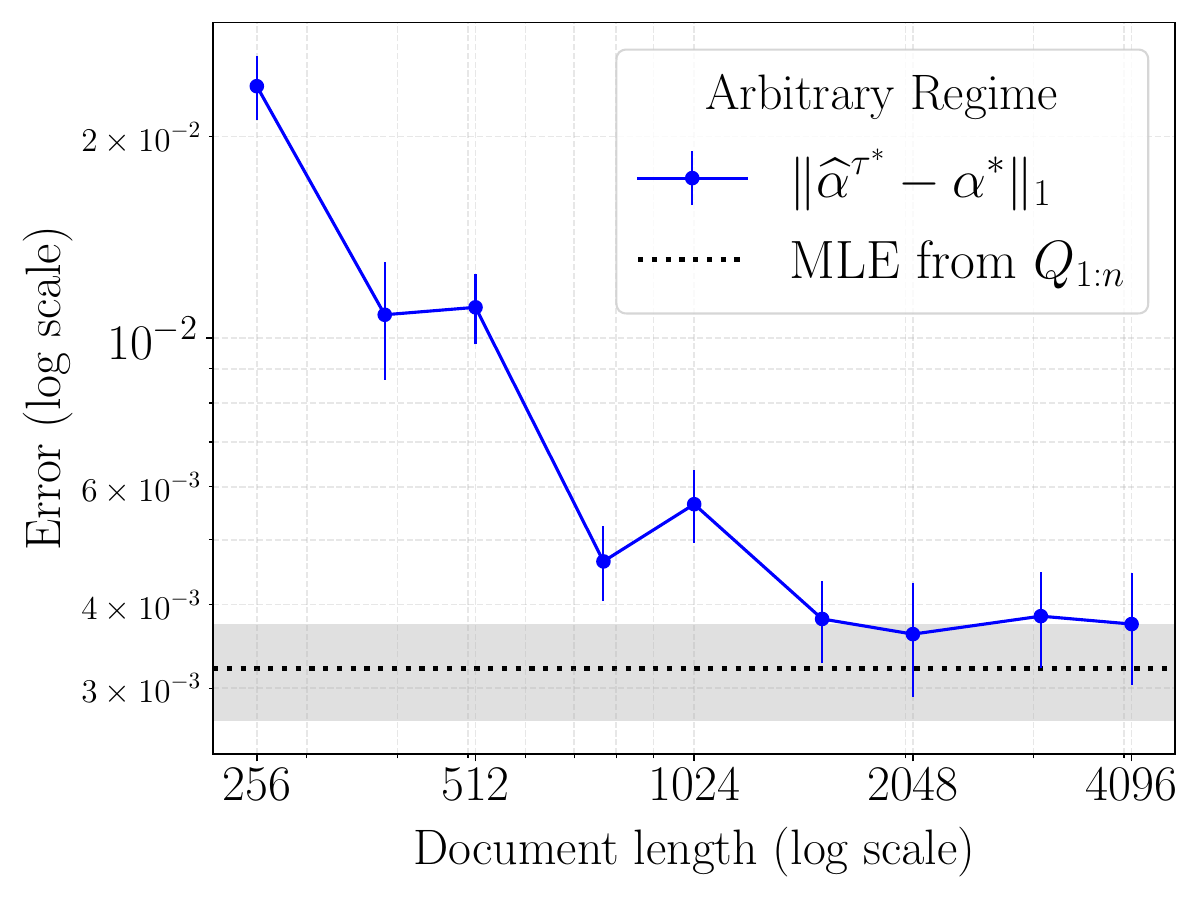}
\caption{Dirichlet parameter error versus $m$}\label{fig:emp-m-c}
\end{subfigure}
\begin{subfigure}[t]{0.35\textwidth}\centering
\includegraphics[width=\linewidth]{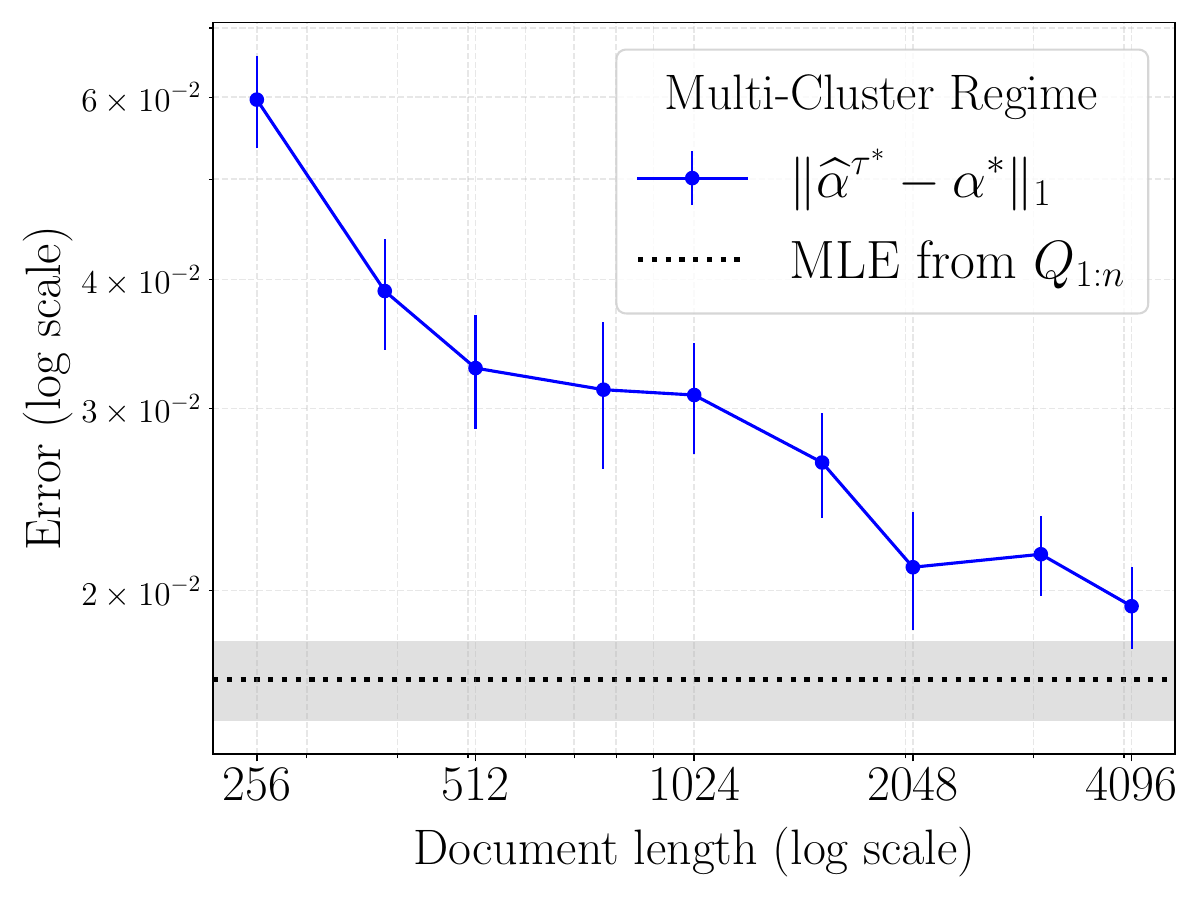}
\caption{Dirichlet parameter error versus $m$}\label{fig:emp-m-d}
\end{subfigure}
\caption{Log-log plots of the errors versus the document length $m$, for $n=10^{11}$. The top and bottom rows show the topic error and the Dirichlet parameter error, respectively. The dotted lines indicate the asymptotic errors of the maximum likelihood estimator based on the latent word probabilities $Q_1,\ldots,Q_n$, which are the limits of the errors as $m\to\infty$.}
\label{fig:emp-m}
\end{figure}

In the \emph{Multi-Cluster Regime}, we take $K=4$ topics with
\begin{equation}\label{eq:emp-config-mc}
 p_2=p_1+\frac{\Delta}{\sqrt2},\qquad p_3=p_1+\frac{1.1}{\sqrt2},\qquad p_4=p_3+\frac{\Delta}{\sqrt2},
\end{equation}
so that the topics form two clusters $\{1,2\}$ and $\{3,4\}$ of cardinality $q=2$ with within-cluster separation $\Delta$, separated by a distance $1.1-\Delta\ge0.9$, in accordance with Definition~\ref{def:multicluster}. In Figures~\ref{fig:emp-n} and~\ref{fig:emp-delta}, we use the sparse Dirichlet parameters $\alpha^*=(0.2,0.25,0.65)$ in the \emph{Arbitrary Regime} and $\alpha^*=(0.2,0.2,0.2,0.2)$ in the \emph{Multi-Cluster Regime}. In Figure~\ref{fig:emp-m}, we use $\alpha^*=(2,2.5,6.5)$ and $\alpha^* = (2,2,2,2)$ in the \emph{Arbitrary} and \emph{Multi-Cluster Regimes}, respectively. The parameter space $\Aset$ can be chosen with $\amax\ge6.5$, so that the Dirichlet parameter conditions for the minimax lower bounds in Theorems~\ref{thm:minimax-arbitrary} and~\ref{thm:minimax-multicluster} are satisfied.  Table~\ref{tab:emp-settings} summarizes the experimental settings. Detailed experimental settings are provided in Appendix~\ref{app:emp-data}.

\begin{table}[t]
\centering
\caption{Experimental settings. The topics are given by \eqref{eq:emp-config} in the \emph{Arbitrary Regime} and by \eqref{eq:emp-config-mc} in the \emph{Multi-Cluster Regime}. The grids in $n$ and $\Delta$ are logarithmically spaced with $9$ and $17$ values, respectively, and the document lengths in Figure~\ref{fig:emp-m} are $m\in\{256,384,512,768,1024, 1536, 2048, 3072, 4096\}$.}
\label{tab:emp-settings}
\begin{tabular}{llllr}
\toprule
Figure & Regime & Varied & Fixed quantities & Documents $n$\\
\midrule
\ref{fig:emp-n}(a,c) & Arbitrary & $n\in[10^4,10^8]$
& \makecell[l]{
    $\alpha^*=(0.2,0.25,0.65)$\\
    $m=256,\ \Delta=0.3,\ D=1.2$
}
& $10^4$--$10^8$  \\
\addlinespace

\ref{fig:emp-n}(b,d) & Multi-Cluster & $n\in[10^4,10^8]$
& \makecell[l]{
    $\alpha^*=(0.2,0.2,0.2,0.2)$\\
    $m=256,\ \Delta=0.2$
}
& $10^4$--$10^8$  \\
\addlinespace

\ref{fig:emp-delta}(a,c) & Arbitrary & $\Delta\in[0.05,0.25]$
& \makecell[l]{
    $\alpha^*=(0.2,0.25,0.65),\ m=7$\\
    $D=1.35(\Delta/0.25)^s$\\
    $s\in\{1,0.8,0.5\}$
}
& $10^{15}$  \\
\addlinespace

\ref{fig:emp-delta}(b,d) & Multi-Cluster & $\Delta\in[0.01,0.1]$
& \makecell[l]{
    $\alpha^*=(0.2,0.2,0.2,0.2)$\\
    $m=16$
}
& $10^{15}$  \\
\addlinespace

\ref{fig:emp-m}(a,c) & Arbitrary & $m\in[256,4096]$
& \makecell[l]{
    $\alpha^*=(2,2.5,6.5)$\\
    $\Delta=0.12, D=0.48$
}
& $10^{11}$  \\
\addlinespace

\ref{fig:emp-m}(b,d) & Multi-Cluster & $m\in[256,4096]$
& \makecell[l]{
    $\alpha^*=(2,2,2,2)$\\
    $\Delta=0.07$
}
& $10^{11}$  \\
\bottomrule
\end{tabular}%

\end{table}

\paragraph{Estimation procedure.}
We initialize the topic vectors and Dirichlet parameters near their true values and jointly estimate them by maximizing the likelihood. For each experimental setting, we select a sufficiently large number of documents \(n\) so that the expected Wasserstein distance between the estimated and true topic measures is small relative to the minimum topic separation \(\Delta\). We report the mean recovery errors $W_1(G_{\widehat a},G_{a^*})$ and $\|\widehat\alpha^{\tau^*}-\alpha^*\|_1$ over $20$ runs. Error bars represent one standard error of the mean. In Figures~\ref{fig:emp-n} and~\ref{fig:emp-delta}, we estimate the empirical convergence rates of the MLE from the slopes of the fitted lines on a log-log scale using least-squares regression. Further implementation details are provided in Appendix~\ref{app:emp-mle}.

\paragraph{Number of documents.} Figure~\ref{fig:emp-n} shows the errors as functions of $n\in[10^4,10^8]$ at the document length $m=256$. As $n$ increases, the topic and Dirichlet parameter errors decrease at rates of approximately $O(n^{-0.51})$ and $O(n^{-0.49})$ in the \emph{Arbitrary} and \emph{Multi-Cluster Regimes}, respectively, matching the parametric rate $n^{-1/2}$ in \eqref{eq:arbitrary-rate} and \eqref{eq:multicluster-rate}.

\paragraph{Topic separation and diameter.} Figure~\ref{fig:emp-delta} shows the errors as functions of $\Delta$ for $n=10^{15}$. In the \emph{Arbitrary Regime}, the diameter is coupled to the separation through $D=1.35(\Delta/0.25)^{s}$, so that $D=5.4\Delta$ for $s=1$. With $K=3$ and $\diam(a^*)\asymp\Delta^{s}$, the separation factors $\diam(a^*)^3\Delta^{2K-4}$ and $\diam(a^*)^3\Delta^{2K-3}$ in \eqref{eq:arbitrary-rate} predict that the errors grow as $\Delta^{-(3s+2)}$ and $\Delta^{-(3s+3)}$. Since these exponents emerge as $mD^2$ decreases, as reflected by the factor $(D^2+m^{-1})^K$ in \eqref{eq:arb-rate}, we use short documents with $m=7$. The empirical topic recovery rates are approximately
$O(\Delta^{-4.89})$, $O(\Delta^{-4.29})$, and $O(\Delta^{-3.47})$,
while the corresponding Dirichlet parameter recovery rates are
$O(\Delta^{-5.88})$, $O(\Delta^{-5.32})$, and $O(\Delta^{-4.51})$,
respectively. All estimated rates are near their theoretical predictions, differing by at most \(0.12\). As $s$ decreases from $1$ to
$0.5$, the separation exponents decrease by approximately $1.4$ for both topic
recovery and Dirichlet parameter recovery, close to
the theoretical reduction of $3(1-0.5)=1.5$ implied by
$\diam(a^*)^3\asymp\Delta^{3s}$. These results illustrate that,
at a fixed minimum separation, a smaller topic diameter increases
the difficulty of recovering both topic vectors and Dirichlet
parameters. In the \emph{Multi-Cluster Regime}, the topic error and the Dirichlet parameter error grow approximately as $O(\Delta^{-2.05})$ and $O(\Delta^{-3.10})$, respectively, close to the exponents $2q-2=2$ and $2q-1=3$ in the estimation rates \eqref{eq:multicluster-rate}.

\paragraph{Document length.} Figure~\ref{fig:emp-m} illustrates the dependence of the latent parameter recovery errors on $m\in[256,4096]$ for $n=10^{11}$ and fixed topic configurations. The dotted lines represent the limiting errors as \(m\to\infty\), obtained by maximizing the likelihood based on the directly observed word probabilities \(Q_i=\sum_j\Pi_{ij}p_j\) for each document. As $m$ increases from $256$ to $4096$, the topic recovery errors decrease from $8.01$ to $1.13$ times their limiting values in the \emph{Arbitrary Regime} and from $3.49$ to $1.17$ in the \emph{Multi-Cluster Regime}. The corresponding ratios for Dirichlet parameter recovery decrease from $7.40$ to $1.16$ and from $3.64$ to $1.18$, respectively. For \(m\geq 2048\), the recovery errors remain between \(11\%\) and \(32\%\) above their respective limiting values, with no further consistent decrease as \(m\) increases. These results are consistent with the theoretical estimation and minimax rates, as increasing \(m\) no longer improves the order of the recovery rates once documents are sufficiently long. This contrasts with Gaussian admixture models \citep{NguyenHo2026Gaussian}, for which the topic recovery error exhibits the document-length dependence rate \(O(m^{-1/2})\).

\section{Discussion}\label{sec:discussion}

Our results characterize how the geometry of the topic vectors, the document length, and the number of documents jointly govern latent parameter recovery in Categorical Admixture models without any prior knowledge of both topic vectors and Dirichlet topic-proportion parameters. We summarize the main implications of our theoretical findings below.

\subsection{The Roles of Document Length and the Number of Documents}\label{sec:disc-length}

The document length $m$ and the number of documents $n$ play distinct roles in latent parameter recovery in Categorical Admixture models. In particular, $m\geq2K$ is sufficient and necessary for the joint identifiability of distinct topic vectors and Dirichlet parameters up to permutation. For fixed topic vectors, increasing $n$ improves both topic and Dirichlet parameter recovery at the rate $O(n^{-1/2})$, whereas increasing $m$ does not improve the recovery rates, especially when documents are sufficiently long. This contrasts with Gaussian Admixture models \citep{NguyenHo2026Gaussian}, for which increasing $m$ further improves the topic recovery rate at the order of $O(m^{-1/2})$. 

\subsection{Topic Geometry and Latent Parameter Recovery}\label{sec:disc-geometry}

The recovery rates of latent parameters are governed by the geometry of the true topics. Without a cluster condition, the geometric factors in the inverse inequalities for topic vectors and Dirichlet parameters are $\diam(a^*)^3\Delta^{2K-4}$ and $\diam(a^*)^3\Delta^{2K-3}$, respectively. Under the multi-cluster condition, the fixed separation between clusters eliminates the dependence on the topic diameter, and the corresponding factors reduce to $\Delta^{2q-2}$ and $\Delta^{2q-1}$, where $q$ denotes the largest cluster cardinality. Theorems~\ref{thm:minimax-arbitrary} and~\ref{thm:minimax-multicluster} establish the sharpness of these geometric factors. Consequently, even at the same minimum separation $\Delta$, a smaller topic diameter or a larger cluster cardinality can lead to slower recovery of both topic vectors and Dirichlet parameters.

\clearpage
\appendix
\begin{center}
{\large\bfseries Appendices for\\[2pt] ``The Geometry of Identifiability and Recovery in Categorical Admixture Models''}
\end{center}
\vspace{1em}
\noindent\textbf{Table of Contents}\par\vspace{2pt}
\noindent\rule{\textwidth}{0.6pt}
\startcontents[appendices]
\printcontents[appendices]{l}{1}{\setcounter{tocdepth}{2}}
\noindent\rule{\textwidth}{0.6pt}
\clearpage

\section{Auxiliary Results}\label{app:auxiliary}
\subsection{Covariance Identities for Topic Proportions and Topic Vectors}
\label{app:dirichlet-moments}

We derive the mean and covariance identities for the Dirichlet 
distribution and the weighted topic variance introduced in 
Section~\ref{sec:model}. Let $\Pi\sim\Dir(\alpha)$, where 
$\alpha\in(0,\infty)^K$. For any multi-index $\nu\in\N^K$, 
integration with respect to the Dirichlet density yields
\begin{align}
 \E_\alpha\left[\prod_{j=1}^K\Pi_j^{\nu_j}\right]
 &=\frac{\Gamma(\phi(\alpha))}
 {\prod_{j=1}^K\Gamma(\alpha_j)}
 \int_{\Si_K}
 \prod_{j=1}^K\pi_j^{\alpha_j+\nu_j-1}\dd\pi \nonumber\\
 &=\frac{\Gamma(\phi(\alpha))}
 {\Gamma(\phi(\alpha)+|\nu|)}
 \prod_{j=1}^K
 \frac{\Gamma(\alpha_j+\nu_j)}{\Gamma(\alpha_j)}
 =\frac{\prod_{j=1}^K(\alpha_j)_{\nu_j,\uparrow}}
 {(\phi(\alpha))_{|\nu|,\uparrow}}.
 \label{eq:dirichlet-moment-formula}
\end{align}
As a result, by \eqref{eq:dirichlet-moment-formula}, we have
\[
 \E_\alpha[\Pi_j]
 =\frac{\alpha_j}{\phi(\alpha)}
 =w_j(\alpha),
 \qquad
 \E_\alpha[\Pi_j\Pi_k]
 =\frac{\alpha_j(\alpha_k+\ind\{j=k\})}
 {\phi(\alpha)(\phi(\alpha)+1)},
 \qquad \forall \, j,k\in[K].
\]
Consequently, we deduce that 
\begin{align*}
 \Cov_\alpha(\Pi_j,\Pi_k)
 &=\E_\alpha[\Pi_j\Pi_k]
 -\E_\alpha[\Pi_j]\E_\alpha[\Pi_k]\\
 &=\frac{\alpha_j(\alpha_k+\ind\{j=k\})}
 {\phi(\alpha)(\phi(\alpha)+1)}
 -\frac{\alpha_j\alpha_k}{\phi(\alpha)^2}\\
 &=\lambda(\alpha)
 \Big[w_j(\alpha)\ind\{j=k\}
 -w_j(\alpha)w_k(\alpha)\Big].
\end{align*}
Expressing these covariance terms in matrix form yields
\[
 \Cov_\alpha(\Pi)
 =\lambda(\alpha)
 \left[\diag(w(\alpha))-w(\alpha)w(\alpha)^\top\right].
\]
We next derive the representation of the weighted topic 
variance. Since $\sum_{j=1}^K w_j(\alpha)=1$ and 
$\mu_{a,\alpha}=\sum_{j=1}^K w_j(\alpha)a_j$, we obtain that 
\begin{align*}
 \mathcal V_{a,\alpha}
 =\sum_{j=1}^K w_j(\alpha)
 (a_j-\mu_{a,\alpha})(a_j-\mu_{a,\alpha})^\top=\sum_{j=1}^K w_j(\alpha)a_ja_j^\top
 -\mu_{a,\alpha}\mu_{a,\alpha}^\top.
\end{align*}
Taking the trace of both sides yields
\begin{align*}
 V_{a,\alpha}
 &=\sum_{j=1}^K w_j(\alpha)\|a_j\|^2
 -\left\|\sum_{j=1}^K w_j(\alpha)a_j\right\|^2\\
 &=\frac12\sum_{j,k=1}^K
 w_j(\alpha)w_k(\alpha)
 \left(\|a_j\|^2+\|a_k\|^2-2a_j^\top a_k\right)\\
 &=\sum_{1\leq j<k\leq K}
 w_j(\alpha)w_k(\alpha)\|a_j-a_k\|^2.
\end{align*}
This establishes the representation of the weighted topic 
variance in terms of the pairwise distances between topic vectors.
\subsection{Dirichlet Mean Transform}\label{app:transform}

In this subsection, we derive \eqref{eq:cand-scalar-id} from the Markov--Krein identity in \citet{CifarelliRegazzini1990} and examine how the Dirichlet mean transform varies with the total concentration.

\begin{lemma}[Moment identities via the Dirichlet mean transform]\label{lem:dirichlet-transform}
Let $Z=\sum_{j=1}^q\Pi_jz_j$ be a scalar Dirichlet mean, where $z_1,\ldots,z_q\in\R$, $\Pi\sim\Dir(\alpha)$, and $\alpha\in(0,\infty)^q$. The mean transform defined in \eqref{eq:cand-recursion}, evaluated at the total concentration $\phi(\alpha)$, satisfy
\begin{equation}\label{eq:cand-scalar-nodes}
s_r(\phi(\alpha);Z)=\sum_{j=1}^q w_j(\alpha)z_j^r,\forall\, r\geq0.
\end{equation}
As a result, under the Categorical Admixture model $(a,\alpha)$ with $Q=A\Pi$, we have
$$
s_r(\phi(\alpha);u^\top Q)
=\sum_{j=1}^K w_j(\alpha)(u^\top a_j)^r
=\int(u^\top x)^r\dd G_{a,\alpha}(x),
$$
for every unit vector $u\in\R^V$ and $r\geq0$.
\end{lemma}

\begin{proof}
We first establish a logarithmic generating function for the mean transform defined in \eqref{eq:cand-recursion}. For any bounded real-valued random variable $Z$ with distribution $\mathbb P_Z$ and $\kappa >0$, we define $F_{\kappa}(t;Z):=\E_{\mathbb P_Z}[(1-tZ)^{-\kappa}]$. For $|t|\cdot \|Z\|\infty<1$, the binomial expansion yields
$$
F_{\kappa}(t;Z)
=\sum_{r=0}^{\infty}
\frac{(\kappa)_{r,\uparrow}}{r!}
\E_{\mathbb P_Z}[Z^r]t^r.
$$
By the recursion of the mean transform \eqref{eq:cand-recursion}, we obtain that 
$$
\frac{r(\kappa)_{r,\uparrow}}{r!}
\E_{\mathbb P_Z}[Z^r]
=\kappa\sum_{\ell=1}^r
s_\ell(\kappa;Z)
\frac{(\kappa)_{r-\ell,\uparrow}}{(r-\ell)!}
\E_{\mathbb P_Z}[Z^{r-\ell}].
$$
The left-hand side is the coefficient of $t^{r-1}$ in $F_{\kappa}'(t;Z)$, whereas the right-hand side is the coefficient in the power series product $\kappa F_{\kappa}(t;Z)\sum_{\ell=1}^{\infty}s_\ell(\kappa;Z)t^{\ell-1}$. Therefore, for sufficiently small $|t|$, we have
$$
\frac{F_{\kappa}'(t;Z)}
{F_{\kappa}(t;Z)}
=\kappa\sum_{r=1}^{\infty}
s_r(\kappa;Z)t^{r-1}.
$$
Integrating both sides from $0$ to $t$ and using $F_{\kappa}(0;Z)=1$, we obtain that 
\begin{align}
\log F_{\kappa}(t;Z)
=\int_0^t\frac{F_{\kappa}'(v;Z)}
{F_{\kappa}(v;Z)}\dd v=\kappa\sum_{r=1}^{\infty}
\frac{s_r(\kappa;Z)}{r}t^r.
\label{eq:cand-loggen}
\end{align}
We now consider the scalar Dirichlet mean $Z=\sum_{j=1}^q\Pi_jz_j$. For $|t|\cdot \max_{j\in[q]}|z_j|<1$, the Markov--Krein identity in \citet{CifarelliRegazzini1990} gives
\begin{equation}\label{eq:dirichlet-transform}
F_{\phi(\alpha)}(t;Z)
=\E_{\PP_Z}\left[(1-tZ)^{-\phi(\alpha)}\right]
=\prod_{j=1}^q(1-tz_j)^{-\alpha_j}.
\end{equation}
Taking logarithms and applying the expansion $-\log(1-x)=\sum_{r=1}^{\infty}x^r/r$ for $|x|<1$, we obtain
\begin{align*}
\log F_{\phi(\alpha)}(t;Z)
=-\sum_{j=1}^q\alpha_j\log(1-tz_j)=\phi(\alpha)\sum_{r=1}^{\infty}
\frac{t^r}{r}\sum_{j=1}^q w_j(\alpha)z_j^r.
\end{align*}
Comparing the coefficients of $t^r$ in the above expansion and \eqref{eq:cand-loggen}, evaluated at $\kappa=\phi(\alpha)$, yields \[s_r(\phi(\alpha);Z)=\sum_{j=1}^q w_j(\alpha)z_j^r,\forall \, r\geq1.\] The identity also holds for $r=0$, since $s_0(\phi(\alpha);Z)=1$ and $\sum_{j=1}^q w_j(\alpha)=1$. This establishes \eqref{eq:cand-scalar-nodes}.

Finally, under the Categorical Admixture model $(a,\alpha)$, for any $u\in\R^V$, the scalar projection $u^\top Q=\sum_{j=1}^K\Pi_j(u^\top a_j)$ is a scalar Dirichlet mean. Applying \eqref{eq:cand-scalar-nodes} with $q=K$ and $z_j=u^\top a_j$ gives
$$
s_r(\phi(\alpha);u^\top Q)
=\sum_{j=1}^K w_j(\alpha)(u^\top a_j)^r
=\int(u^\top x)^r\dd G_{a,\alpha}(x).
$$
This completes the proof.
\end{proof}

\subsection{Derivatives of the Dirichlet Mean Transforms}\label{app:conc-derivative}

Suppose $q \ge 2$. Let $Z=\sum_{j=1}^q\Pi_jz_j$ be a scalar Dirichlet mean associated with distinct points $z_1<\cdots<z_q$ and mixing proportions $\Pi\sim\Dir(\alpha)$, where $\alpha\in(0,\infty)^q$. 

\begin{lemma}[Derivatives of the Dirichlet Mean Transforms]\label{lem:concentration-derivative}
Let $\Pi \sim \Dir(\alpha)$. Almost surely, the zeros $y_1(\Pi),\ldots,y_{q-1}(\Pi)$ of the rational function $x\mapsto\sum_{j=1}^q\Pi_j/(x-z_j)$ strictly interlace the points $z_1,\ldots,z_q$, namely $z_\ell<y_\ell(\Pi)<z_{\ell+1}$ for every $\ell\in[q-1]$. For every $r\geq1$, differentiation of the mean transform $s_r(\kappa;Z)$ with respect to $\kappa$ at a fixed probability law $\mathbb P_Z$ yields
\begin{equation}\label{eq:conc-derivative}
 \phi(\alpha)\left.
 \frac{\partial s_r(\kappa;Z)}
 {\partial\kappa}
 \right|_{\kappa=\phi(\alpha)}
 =\sum_{j=1}^q(1-w_j(\alpha))z_j^r
 -\E_\alpha\left[\sum_{\ell=1}^{q-1}y_\ell(\Pi)^r\right].
\end{equation}
By linearity, the preceding identity extends to every polynomial $P$, yielding
\begin{equation}\label{eq:conc-derivative-poly}
 \phi(\alpha)\left.
 \frac{\partial}{\partial\kappa}
 \ip{P}{s(\kappa;Z)}
 \right|_{\kappa=\phi(\alpha)}
 =\sum_{j=1}^q(1-w_j(\alpha))P(z_j)
 -\E_\alpha\left[\sum_{\ell=1}^{q-1}P(y_\ell(\Pi))\right].
\end{equation}
\end{lemma}

\begin{proof}
Since $\Pi_j>0$, for every $j\in[q]$ almost surely, the rational function $\sum_{j=1}^q\Pi_j/(x-z_j)$ is strictly decreasing on each interval $(z_\ell,z_{\ell+1})$, with limits $+\infty$ and $-\infty$ at the left and right endpoints, respectively. It therefore has exactly one zero $y_\ell(\Pi)$ in each such interval. Its numerator is a monic polynomial of degree $q-1$, since $\sum_{j=1}^q\Pi_j=1$. Consequently, we have 
\begin{equation}\label{eq:rational-id}
 \sum_{j=1}^q\frac{\Pi_j}{x-z_j}
 =\frac{\prod_{\ell=1}^{q-1}(x-y_\ell(\Pi))}
 {\prod_{j=1}^q(x-z_j)}.
\end{equation}
Recall that $F_{\kappa}(t;Z)=\E_{\PP_Z}[(1-tZ)^{-\kappa}]$. For $|t|\cdot \max_{j\in[q]}|z_j|<1$, let $c_j:=1-tz_j>0$ and consider the bijection $\Phi$ as 
\[
 \Phi(\pi)_j=\frac{\pi_j/c_j}{\sum_{k=1}^q\pi_k/c_k},
 \qquad
 \Phi^{-1}(\pi)_j=\frac{c_j\pi_j}{\sum_{k=1}^qc_k\pi_k}, 
\]
on the relative interior of the probability simplex $\mathbb S_q$. Differentiating $\Phi^{-1}$ yields
\[
 \frac{\partial\Phi^{-1}(\pi)_i}{\partial\pi_j}
 =\frac{c_i\ind\{i=j\}}{\sum_{k=1}^qc_k\pi_k}
 -\frac{c_i\pi_i(c_j-c_q)}
 {(\sum_{k=1}^qc_k\pi_k)^2},\forall \, 1 \le j \le q-1.
\]
Let $D\Phi^{-1}(\pi):=(\partial\Phi^{-1}(\pi)_i/\partial\pi_j)_{i,j=1}^{q-1}$ denote the Jacobian matrix of $\Phi^{-1}$ with respect to the simplex coordinates $\pi_1,\ldots,\pi_{q-1}$. Factoring out $c_i/(\sum_{k=1}^qc_k\pi_k)$ from the $i$-th row and applying the identity $\det(I-uv^\top)=1-v^\top u$, we obtain that 
\begin{align*}
 \det D\Phi^{-1}(\pi)
 =\frac{\prod_{j=1}^{q-1}c_j}{(\sum_{k=1}^qc_k\pi_k)^{q-1}}
 \left(1-\frac{\sum_{j=1}^{q-1}(c_j-c_q)\pi_j}
{\sum_{k=1}^qc_k\pi_k}\right)=\frac{\prod_{j=1}^qc_j}{(\sum_{k=1}^qc_k\pi_k)^q},
\end{align*}
where the last equality follows from $\sum_{j=1}^q\pi_j=1$. By the Dirichlet mean transform identity in \eqref{eq:dirichlet-transform}, the density of $\Phi(\Pi)$ is given by
\begin{align*}
 \Dir_\alpha(\Phi^{-1}(\pi))
 \left|\det D\Phi^{-1}(\pi)\right|
 =\prod_{j=1}^qc_j^{\alpha_j}
 \left(\sum_{k=1}^qc_k\pi_k\right)^{-\phi(\alpha)}
 \Dir_\alpha(\pi)=\frac{(1-t\sum_{k=1}^q\pi_kz_k)^{-\phi(\alpha)}}
 {F_{\phi(\alpha)}(t;Z)}\Dir_\alpha(\pi).
\end{align*}
Combining with the identity $\sum_{j=1}^qc_j\Phi(\Pi)_j=(\sum_{j=1}^q\Pi_j/c_j)^{-1}$, we deduce that 
\begin{align}
 \left.
 \frac{\partial}{\partial\kappa}
 \log F_{\kappa}(t;Z)
 \right|_{\kappa=\phi(\alpha)}
 &=\frac{\E_\alpha[-(1-tZ)^{-\phi(\alpha)}\log(1-tZ)]}
 {F_{\phi(\alpha)}(t;Z)}\nonumber\\
 &=
-\frac{
\mathbb E_\alpha
\left[
\left(\sum_{j=1}^qc_j\Pi_j\right)^{-\phi(\alpha)}
\log\left(\sum_{j=1}^qc_j\Pi_j\right)
\right]
}{
F_{\phi(\alpha)}(t;Z)
}\nonumber\\
&= 
-\int_{\mathbb S_q}
\log\left(\sum_{j=1}^qc_j\pi_j\right)\times
\underbrace{
\frac{
(\sum_{j=1}^qc_j\pi_j)^{-\phi(\alpha)}
}{
F_{\phi(\alpha)}(t;Z)
}
\operatorname{Dir}_\alpha(\pi)
}_{\text{Density of }\Phi(\Pi)}
\dd\pi
\nonumber\\
 &=-\E_\alpha\left[\log\left(\sum_{j=1}^qc_j\Phi(\Pi)_j\right)\right]\nonumber\\
 &=\E_\alpha\left[\log\left(\sum_{j=1}^q\frac{\Pi_j}{1-tz_j}\right)\right].
 \label{eq:tilt}
\end{align}
Substituting $x=1/t$ into \eqref{eq:rational-id} and applying the Maclaurin expansion gives
\begin{align*}
 \log\left(\sum_{j=1}^q\frac{\Pi_j}{1-tz_j}\right)
 &=\sum_{\ell=1}^{q-1}\log(1-ty_\ell(\Pi))
 -\sum_{j=1}^q\log(1-tz_j)\\
 &=\sum_{r=1}^{\infty}\frac{t^r}{r}
 \left(\sum_{j=1}^qz_j^r-\sum_{\ell=1}^{q-1}y_\ell(\Pi)^r\right).
\end{align*}
Taking expectations and substituting into \eqref{eq:tilt}, we obtain
\[
 \left.
 \frac{\partial}{\partial\kappa}
 \log F_{\kappa}(t;Z)
 \right|_{\kappa=\phi(\alpha)}
 =\sum_{r=1}^{\infty}\frac{t^r}{r}
 \left(\sum_{j=1}^qz_j^r
 -\E_\alpha\left[\sum_{\ell=1}^{q-1}y_\ell(\Pi)^r\right]\right).
\]
On the other hand, differentiating \eqref{eq:cand-loggen} with respect to $\kappa$ gives
\[
 \left.
 \frac{\partial}{\partial\kappa}
 \log F_{\kappa}(t;Z)
 \right|_{\kappa=\phi(\alpha)}
 =\sum_{r=1}^{\infty}\frac{t^r}{r}
 \left(s_r(\phi(\alpha);Z)
 +\phi(\alpha)\left.
 \frac{\partial s_r(\kappa;Z)}
 {\partial\kappa}
 \right|_{\kappa=\phi(\alpha)}\right).
\]
Comparing the coefficients of $t^r$ and applying \eqref{eq:cand-scalar-nodes} establishes \eqref{eq:conc-derivative}. 
\end{proof}

\subsection{Polynomial Moment Duality}\label{app:polynomial-duality}

The following lemma relates polynomial moment discrepancies between population-weighted topic measures to moment discrepancies between the corresponding Dirichlet mean vectors.

\begin{lemma}[Polynomial moment duality]\label{prop:duality-varying}
Let $a,b\in(\mathbb{R}^V)^K$ and
$\alpha,\beta\in\mathcal A$ satisfy $\|a_j\|,\|b_j\|\leq R,\forall \, j \in [K]$. 
Let $Q=A\Pi$ and $Q'=B\Pi'$, where
$\Pi\sim\operatorname{Dir}(\alpha)$ and
$\Pi'\sim\operatorname{Dir}(\beta)$.
For every integer $r\geq1$, we define $T_r(a,\alpha):=\mathbb E_\alpha[Q^{\otimes r}]$ and $T_r(b,\beta):=\mathbb E_\beta[(Q')^{\otimes r}]$. We also denote $
S:=\operatorname{span}
\left(\{a_j\}_{j=1}^K\cup\{b_j\}_{j=1}^K\right).$
For every polynomial $P:S\to\mathbb R$ of degree
at most $D$, we have
\begin{equation}
\left|\int P\dd(G_{a,\alpha}-G_{b,\beta})\right|
\leq C(K,D,R,\mathcal{A})\|P\|_{\mathrm{coef}}
\left\{
\sum_{r=1}^D
\|T_r(a,\alpha)-T_r(b,\beta)\|_F
+
|\phi(\alpha)-\phi(\beta)|
\right\},
\end{equation}
As a result, for Categorical Admixture models $(a,\alpha)$ and $(b,\beta)$ with $m\geq D$, we have
\begin{equation}\label{eq:polynomial-duality}
 \left|\int P\dd(G_{a,\alpha}-G_{b,\beta})\right|
 \leq C(K,D,\mathcal{A})\|P\|_{\coef}
 \left\{d_m((a,\alpha),(b,\beta))+|\phi(\alpha)-\phi(\beta)|\right\},
\end{equation}
where $C(K,D,\mathcal{A})$ is independent of the vocabulary size $V$ and the document length $m$.
\end{lemma}

\begin{proof}
Let $Q=A\Pi$ and $Q'=B\Pi'$, where $\Pi\sim\Dir(\alpha)$ and $\Pi'\sim\Dir(\beta)$. For every unit vector $u\in S$ and $d \ge 0$, Lemma~\ref{lem:dirichlet-transform} gives us 
\[
 \int(u^\top x)^d\dd(G_{a,\alpha}-G_{b,\beta})(x)
 =s_d(\phi(\alpha);u^\top Q)-s_d(\phi(\beta);u^\top Q').
\]
Moreover, by the definition of the moment tensor, we have 
\[
 \left|\E_{\alpha}[(u^\top Q)^k]
 -\E_{\beta}[(u^\top Q')^k]\right|
 =\left|\langle T_k(a,\alpha)-T_k(b,\beta),u^{\otimes k}\rangle\right|
 \leq\|T_k(a,\alpha)-T_k(b,\beta)\|_F, \forall \, k \le d.
\]
Since $\|Q\|,\|Q'\|\leq R$ and $\phi(\alpha),\phi(\beta)\in[K\amin,K\amax]$, the uniform Lipschitz continuity of the Dirichlet mean transform yields
\begin{align}
\label{eq:directional-polynomial-comparison}
 &\left|\int(u^\top x)^d\dd(G_{a,\alpha}-G_{b,\beta})(x)\right|\nonumber\\
 &=\left|s_d(\phi(\alpha);u^\top Q)-s_d(\phi(\beta);u^\top Q')\right|\nonumber\\
 &\leq\left|s_d(\phi(\beta);u^\top Q)-s_d(\phi(\beta);u^\top Q')\right|
 +\left|s_d(\phi(\alpha);u^\top Q)-s_d(\phi(\beta);u^\top Q)\right|\nonumber\\
 &\leq C(d,K,R,\mathcal{A})\left\{
 \sum_{k=1}^d\left|
 \E_{\alpha}[(u^\top Q)^k]
 -\E_{\beta}[(u^\top Q')^k]
 \right|+|\phi(\alpha)-\phi(\beta)|
 \right\}\nonumber\\
 &\leq C(d,K,R,\Aset)\left\{
 \sum_{k=1}^d\|T_k(a,\alpha)-T_k(b,\beta)\|_F
 +|\phi(\alpha)-\phi(\beta)|
 \right\}.
\end{align}
For every collection of unit vectors $v_1,\ldots,v_r\in S$, the polarization identity gives
\[
 \prod_{\ell=1}^r\langle v_\ell,x\rangle
 =\frac{1}{2^rr!}
 \sum_{\varepsilon\in\{-1,1\}^r}
 \left(\prod_{\ell=1}^r\varepsilon_\ell\right)
 \left\langle\sum_{\ell=1}^r\varepsilon_\ell v_\ell,x\right\rangle^r.
\]
Since $\|\sum_{\ell=1}^r\varepsilon_\ell v_\ell\|\leq r$, integrating both sides with respect to $G_{a,\alpha}-G_{b,\beta}$ and applying \eqref{eq:directional-polynomial-comparison} yields
\begin{align*}
     \left|\int\prod_{\ell=1}^r\langle v_\ell,x\rangle
 \dd(G_{a,\alpha}-G_{b,\beta})(x)\right|
 &\leq \dfrac{1}{2^rr!}\sum_{\varepsilon \in \{-1,1\}^r}\left|\int\left\langle \sum_{\ell=1}^r \varepsilon_\ell v_\ell,x\right\rangle^r
 \dd(G_{a,\alpha}-G_{b,\beta})(x)\right|\\
 &\le C(r,K,R,\Aset)\frac{r^r}{r!}
 \left\{
 \sum_{k=1}^r\|T_k(a,\alpha)-T_k(b,\beta)\|_F
 +|\phi(\alpha)-\phi(\beta)|
 \right\}.
\end{align*}
Now, let $d_S = \dim(S) \le 2K$ and \(e_1,\ldots,e_{d_S}\) be an orthonormal basis of \(S\). By rewriting polynomial $P$ as $
P(x)=
\sum_{|\nu|\leq D}
p_\nu
\prod_{j=1}^{d_S}\langle e_j,x\rangle^{\nu_j}$, we deduce that 
\begin{align*}
&\left|\int P(x)
\dd(G_{a,\alpha}-G_{b,\beta})(x)\right|\\
&\leq
\sum_{1\leq|\nu|\leq D}
|p_\nu|
\left|\int
\prod_{j=1}^{d_S}\langle e_j,x\rangle^{\nu_j}
\dd(G_{a,\alpha}-G_{b,\beta})(x)\right| \\
 &\le  C(D,K,R,\Aset)\left(\sum_{1\leq|\nu|\leq D}
|p_\nu|\right)
 \left\{
 \sum_{k=1}^{D}\|T_k(a,\alpha)-T_k(b,\beta)\|_F
 +|\phi(\alpha)-\phi(\beta)|
 \right\} \\
 &= C(D,K,R,\Aset) \|P\|_\coef  \left\{
 \sum_{k=1}^{D}\|T_k(a,\alpha)-T_k(b,\beta)\|_F
 +|\phi(\alpha)-\phi(\beta)|
 \right\}.
\end{align*}
Finally, for Categorical Admixture models with $m\geq D$, Section~\ref{sec:moments} gives $\|T_r(a,\alpha)-T_r(b,\beta)\|_F\leq d_m((a,\alpha),(b,\beta))$ for every $r\le D$. Consequently, we have 
\[
 \sum_{r=1}^D\|T_r(a,\alpha)-T_r(b,\beta)\|_F
 \leq Dd_m((a,\alpha),(b,\beta)),
\]
which completes the proof. 
\end{proof}

\section{Useful Lemmas}\label{app:lemmas}
In this section, we present several useful lemmas used throughout the paper.

\subsection{Within-Document Moment Estimation and Distributional Bounds}
\label{app:within-document}

\begin{lemma}[Variance of centered moment tensors]
\label{lem:within-variance}
Consider a Categorical Admixture model $(a,\alpha)$.
Let $c\in\Si_V$ and suppose that $\|Q-c\|\leq b$ almost
surely, where $Q = A\Pi$, with $\Pi \sim \Dir(\alpha)$. For every $r\in[m]$, define the empirical centered moment
tensor of order $r$ by
\[
 U_r(c):=\frac{1}{(m)_{r,\downarrow}}
 \sum_{\substack{(j_1,\ldots,j_r)\in[m]^r\\
 j_\ell\neq j_k,\ \forall\,1\leq\ell<k\leq r}}
 \bigotimes_{\ell=1}^r(Y_{j_\ell}-c),
\]
where $(m)_{r,\downarrow}=m!/(m-r)!$ is the number of
ordered $r$-tuples of distinct word positions.
Then, we have 
$\E_{\alpha}[U_r(c)\mid Q]=(Q-c)^{\otimes r}$ and
\begin{equation}\label{eq:within-variance}
 \E_{a,\alpha}\left\|
 U_r(c)-\E_{a,\alpha}[(Q-c)^{\otimes r}]
 \right\|_F^2
 \leq C(r)\sum_{\ell=0}^rm^{-\ell}b^{2r-2\ell}
 \leq C(r)(b^2+m^{-1})^r.
\end{equation}
\end{lemma}

\begin{proof}
For every ordered tuple $\mathbf s=(s_1,\ldots,s_r) \in [m]^r$
of distinct positions, write
$H_{\mathbf s}:=\bigotimes_{j=1}^r(Y_{s_j}-c)$.
By conditional independence of the words given $Q$,
we have
$\E_{\alpha}[H_{\mathbf s}\mid Q]=(Q-c)^{\otimes r}$.
Consequently,
$\E_{a,\alpha}[U_r(c)\mid Q]=(Q-c)^{\otimes r}$.
For two tuples $\mathbf s$ and $\mathbf t$, we have
\[
 \langle H_{\mathbf s},H_{\mathbf t}\rangle_F
 =\prod_{j=1}^r\langle Y_{s_j}-c,Y_{t_j}-c\rangle.
\]
If $\{s_1,\ldots,s_r\}\cap \{t_1,\ldots,t_r\}=\varnothing$,
conditional independence of the words given $Q$ yields
\begin{align*}
 \E_{\alpha}[\langle H_{\mathsf s},H_{\mathsf t}\rangle_F\mid Q]
 =\left\langle
 \E_{\alpha}[H_{\mathsf s}\mid Q],
 \E_{\alpha}[H_{\mathsf t}\mid Q]
 \right\rangle_F=\|(Q-c)^{\otimes r}\|_F^2.
\end{align*}
Hence, the conditional covariance between
$H_{\mathsf s}$ and $H_{\mathsf t}$ is zero.
Suppose instead that the tuples share $\ell\geq1$ positions,
and let $I:=\{s_1,\ldots,s_r\}\cap \{t_1,\ldots,t_r\}$,
where $|I|=\ell$. Conditional on $Q$ and $(Y_i)_{i\in I}$,
the words indexed by $\{s_1,\ldots,s_r\}\setminus I$
and $\{t_1,\ldots,t_r\}\setminus I$ are independent.
Consequently, we obtain 
\begin{align*}
 \E_{\alpha}[
 \langle H_{\mathsf s},H_{\mathsf t}\rangle_F
 \mid Q,(Y_i)_{i\in I}]=
 \left\langle
 \E_{\alpha}[H_{\mathsf s}\mid Q,(Y_i)_{i\in I}],
 \E_{\alpha}[H_{\mathsf t}\mid Q,(Y_i)_{i\in I}]
 \right\rangle_F.
\end{align*}
By conditional independence and
$\E_{\alpha}[Y_j-c\mid Q]=Q-c$, we obtain that 
\begin{align*}
 \left\|\E_{\alpha}
 [H_{\mathsf s}\mid Q,(Y_i)_{i\in I}]\right\|_F
 &=
 \|Q-c\|^{r-\ell}\prod_{i\in I}\|Y_i-c\|,\\
 \left\|\E_{\alpha}
 [H_{\mathsf t}\mid Q,(Y_i)_{i\in I}]\right\|_F
 &=
 \|Q-c\|^{r-\ell}\prod_{i\in I}\|Y_i-c\|.
\end{align*}
Therefore, by the Cauchy--Schwarz inequality,
$\|Q-c\|\leq b$, and $\|Y_i-c\|\leq\sqrt2$,
we obtain that 
\begin{align*}
 \left|\E_{\alpha}
 [\langle H_{\mathsf s},H_{\mathsf t}\rangle_F\mid Q]\right|
 \leq
 \|Q-c\|^{2(r-\ell)}
 \E_{\alpha}\left[
 \prod_{i\in I}\|Y_i-c\|^2\mid Q\right]\leq 2^\ell b^{2(r-\ell)}.
\end{align*} 
Furthermore, since $\|Q-c\|\leq\sqrt2$, we also have
$
 \|(Q-c)^{\otimes r}\|_F^2
 =\|Q-c\|^{2r}
 \leq2^\ell b^{2(r-\ell)}.$
Since $\E_{\alpha}[H_{\mathbf s}\mid Q]
=\E_{\alpha}[H_{\mathbf t}\mid Q]=(Q-c)^{\otimes r}$,
by bilinearity of the Frobenius inner product, we obtain
\begin{align}
 &\Big|\E_{\alpha}\left[
 \left\langle
 H_{\mathbf s}-(Q-c)^{\otimes r},
 H_{\mathbf t}-(Q-c)^{\otimes r}
 \right\rangle_F\mid Q\right]\Big|\nonumber\\
 &=
 \Big|\E_{\alpha}[\langle H_{\mathbf s},H_{\mathbf t}\rangle_F\mid Q]
 -\left\langle\E_{\alpha}[H_{\mathbf s}\mid Q],
 (Q-c)^{\otimes r}\right\rangle_F
 -\left\langle(Q-c)^{\otimes r},
 \E_{\alpha}[H_{\mathbf t}\mid Q]\right\rangle_F
 +\|(Q-c)^{\otimes r}\|_F^2\Big|\nonumber\\
 &=
 \Big|\E_{\alpha}[\langle H_{\mathbf s},H_{\mathbf t}\rangle_F\mid Q]
 -\|(Q-c)^{\otimes r}\|_F^2 \Big|\nonumber\\
 &\leq
 \Big|\E_{\alpha}[
 \langle H_{\mathbf s},H_{\mathbf t}\rangle_F\mid Q]\Big|
 +\|(Q-c)^{\otimes r}\|_F^2\nonumber\\
 &\leq 2^\ell b^{2(r-\ell)}
 +2^\ell b^{2(r-\ell)}
 =2^{\ell+1}b^{2(r-\ell)}.\label{eq:ine_variance_lemma}
\end{align}
By the definition of $U_r(c)$ and bilinearity of the
Frobenius inner product, we obtain that 
\begin{align*}
 &\E_{\alpha}\left[
 \|U_r(c)-(Q-c)^{\otimes r}\|_F^2\mid Q\right]\\
 &\quad=
 \frac{1}{(m)_{r,\downarrow}^2}
 \sum_{\mathsf s,\mathsf t}
 \E_{\alpha}\left[
 \left\langle
 H_{\mathsf s}-(Q-c)^{\otimes r},
 H_{\mathsf t}-(Q-c)^{\otimes r}
 \right\rangle_F\mid Q\right],
\end{align*}
where the summation is taken over all pairs of ordered
$r$-tuples of distinct word positions. For each fixed
tuple $\mathsf s$, there are
$\binom r\ell\binom{m-r}{r-\ell}r!$ tuples $\mathsf t$
sharing exactly $\ell$ positions with $\mathsf s$.
Since the conditional covariance vanishes for $\ell=0$,
the bounds \eqref{eq:ine_variance_lemma} yield
\begin{align*}
 \E_{\alpha}\left[
 \|U_r(c)-(Q-c)^{\otimes r}\|_F^2\mid Q\right]
 &\leq
 \sum_{\ell=1}^r
 \frac{\binom r\ell\binom{m-r}{r-\ell}r!}
 {(m)_{r,\downarrow}}
 2^{\ell+1}b^{2(r-\ell)}\\
 &\quad=
 \sum_{\ell=1}^r
 \frac{\binom r\ell\binom{m-r}{r-\ell}}
 {\binom mr}
 2^{\ell+1}b^{2(r-\ell)}
 \leq C(r)\sum_{\ell=1}^r
 m^{-\ell}b^{2(r-\ell)},
\end{align*}
where the last inequality follows from
\[
 \frac{\binom r\ell\binom{m-r}{r-\ell}}{\binom mr}
 \leq
 \binom r\ell\frac{(r)_{\ell,\downarrow}}
 {(m)_{\ell,\downarrow}}
 \leq C(r)m^{-\ell}.
\]
Now, since $\|Q-c\|\leq b$ almost surely, we have
\begin{align*}
 \E_{a,\alpha}\left\|
 (Q-c)^{\otimes r}
 -\E_{a,\alpha}[(Q-c)^{\otimes r}]
 \right\|_F^2
 &=
 \E_{a,\alpha}\|(Q-c)^{\otimes r}\|_F^2
 -\left\|\E_{a,\alpha}[(Q-c)^{\otimes r}]\right\|_F^2\\
 &\leq\E_{a,\alpha}\|Q-c\|^{2r}
 \leq b^{2r}.
\end{align*}
Consequently, by applying the preceding inequalities, we obtain that 
\begin{align*}
 &\E_{a,\alpha}\left\|
 U_r(c)-\E_{a,\alpha}[(Q-c)^{\otimes r}]
 \right\|_F^2\\
 &=
 \E_{a,\alpha}\|U_r(c)-(Q-c)^{\otimes r}\|_F^2
 +\E_{a,\alpha}\left\|
 (Q-c)^{\otimes r}
 -\E_{a,\alpha}[(Q-c)^{\otimes r}]
 \right\|_F^2\\
 &\le \E_{a}\left[
 \E_{\alpha}\left[
 \left\|U_r(c)-(Q-c)^{\otimes r}\right\|_F^2
 \mid Q\right]\right] + b^{2r}\\
 &\leq \E_{a}[
 C(r)\sum_{\ell=1}^rm^{-\ell}b^{2(r-\ell)}]
 +b^{2r}\\
 &\leq C(r)\sum_{\ell=0}^r
 m^{-\ell}b^{2(r-\ell)}
 \leq C(r)(b^2+m^{-1})^r,
\end{align*}
which establishes \eqref{eq:within-variance}. The proof is complete. 
\end{proof}

\subsection{Moment-Preserving Perturbations}\label{app:moment-path}

\begin{lemma}[Moment-preserving perturbations with varying total concentration]\label{lem:moment-preserving-path}
Let $Z=\sum_{j=1}^q\Pi_jz_j$, where $0<z_1<\cdots<z_q<1$, $\Pi\sim\Dir(\alpha)$, and $\alpha\in(0,\infty)^q$. There exist $\varepsilon>0$ and a continuously differentiable path $(z(t),\alpha(t))$, where $|t|<\varepsilon$, satisfying $(z(0),\alpha(0))=(z,\alpha)$ and
\[
 \phi(\alpha(t))=\phi(\alpha)+t,\qquad
 \E_{\alpha(t)}[Z_t^r]=\E_\alpha[Z^r],
 \forall \,  r\in[2q-1],
\]
where $Z_t=\sum_{j=1}^q\Pi_j(t)z_j(t)$ and $\Pi(t)\sim\Dir(\alpha(t))$. Moreover, $z_i(t) \ne z_j(t) ,\forall \, 1 \le i \ne j \le q$ and  $w_j(\alpha(t)) > 0,\forall \, j \in [q]$ along this path.
\end{lemma}

\begin{proof}
At a fixed total concentration $\phi(\alpha)$, consider the mapping
\[
 (z_1,\ldots,z_q,w_1,\ldots,w_{q-1})
 \longmapsto
 \left(\sum_{j=1}^qw_jz_j^r\right)_{r=1}^{2q-1},
\]
where $w_q=1-\sum_{j=1}^{q-1}w_j$. Let $(\dot z_1,\ldots,\dot z_q,
\dot w_1,\ldots,\dot w_{q-1})$
belong to the kernel of the Jacobian of the
preceding moment mapping, and set
$\dot w_q=-\sum_{j=1}^{q-1}\dot w_j$.
Then, we have 
\[
 \sum_{j=1}^q\dot w_jz_j^r
 +r\sum_{j=1}^qw_j\dot z_jz_j^{r-1}=0,
 \forall\, r\in[2q-1].
\]
Together with $\sum_{j=1}^q\dot w_j=0$, these identities imply that
\begin{equation}\label{eq:moment-jacobian-kernel}
 \sum_{j=1}^q\dot w_jP(z_j)
 +\sum_{j=1}^qw_j\dot z_jP'(z_j)=0
\end{equation}
for every polynomial $P$ of degree at most $2q-1$. Since $z_1,\ldots,z_q$ are pairwise distinct, Hermite interpolation ensures that, for each $i\in[q]$, there exist polynomials $P_i$ and $Q_i$ of degree at most $2q-1$ satisfying
\[
 \begin{aligned}
 P_i(z_j)&=\ind\{i=j\}, & P_i'(z_j)&=0,\\
 Q_i(z_j)&=0, & Q_i'(z_j)&=\ind\{i=j\},
 \end{aligned}
 \qquad ,\forall \,  j\in[q].
\]
Substituting $P=P_i$ and $P=Q_i$ into \eqref{eq:moment-jacobian-kernel} yields $\dot w_i=0$ and $w_i\dot z_i=0$, respectively. Since $w_i>0$ for every $i\in[q]$, we obtain $\dot z=\dot w=0$. Consequently, the Jacobian has rank $2q-1$ and is nonsingular.

For every fixed $\kappa >0$, the Jacobian of the transformation from $(\E_{\PP_Z}[Z^r])_{r=1}^{2q-1}$ to $(s_r(\kappa;Z))_{r=1}^{2q-1}$ is lower triangular, with strictly positive diagonal entries
\[
 \frac{\partial s_r(\kappa;Z)}
 {\partial\E_{\PP_Z}[Z^r]}
 =\frac{(\kappa+1)_{r-1,\uparrow}}{(r-1)!}>0, \forall r\in[2q-1].
\]
Consequently, by the chain rule, the Jacobian of the mapping $$(z_1,\ldots,z_q,w_1,\ldots,w_{q-1})\mapsto(\E_\alpha[Z^r])_{r=1}^{2q-1}$$ is also nonsingular at every fixed $\phi(\alpha)>0$. Moreover, the moments are continuously differentiable with respect to the topics, Dirichlet weights, and total concentration. Applying the implicit function theorem to the system, we have 
\[
 \E_{\alpha(t)}\left[
 \left(\sum_{j=1}^q\Pi_j(t)z_j(t)\right)^r
 \right]-\E_\alpha[Z^r]=0,\forall\,  r\in[2q-1],
\]
where $\Pi(t)\sim\Dir(\alpha(t))$ and $\alpha_j(t)=(\phi(\alpha)+t)w_j(t)$ establish the existence of $\varepsilon>0$ and a continuously differentiable path $(z(t),\alpha(t))$ satisfying $(z(0),\alpha(0))=(z,\alpha)$ and $\phi(\alpha(t))=\phi(\alpha)+t$ for every $|t|<\varepsilon$. Since the initial points $z_i$ are pairwise distinct and $\alpha\in(0,\infty)^q$, continuity ensures that $z_1(t)<\cdots<z_q(t)$ and $\alpha(t)\in(0,\infty)^q$ for every $|t|<\varepsilon$, which completes the proof. 
\end{proof}

The following lemma establishes the parameter displacements
and higher-order moment discrepancies along the perturbation
path in Lemma~\ref{lem:moment-preserving-path}.

\begin{lemma}[Parameter displacements along moment-preserving perturbations]
\label{lem:path-props}
Let $q\geq2$, $z_1<\cdots<z_q$ and
$\alpha\in(0,\infty)^q$. Consider the perturbation path
$(z(t),\alpha(t))$ established in
Lemma~\ref{lem:moment-preserving-path}.
Then, for sufficiently small $|t|$, we have 
\begin{equation}
 \|z(t)-z(0)\|\asymp|t|,
 \qquad
 \min_{\tau\in\mathfrak S_q}
 \|\alpha(t)^\tau-\alpha(0)\|_1\geq|t|.
\end{equation}
Moreover, there exist constants $C,R_1>0$ such that
\begin{equation}
 \left|\E_{\alpha(t)}[Z_t^r]-\E_\alpha[Z^r]\right|
 \leq C|t|(r+1)R_1^r,\qquad r\geq1,
\end{equation}
where $Z_t=\sum_{j=1}^q\Pi_j(t)z_j(t)$ and
$\Pi(t)\sim\Dir(\alpha(t))$.
\end{lemma}

\begin{proof}
Since the total concentration is invariant under permutations,
Lemma~\ref{lem:moment-preserving-path} implies that 
\[
 \min_{\tau\in\mathfrak S_q}
 \|\alpha(t)^\tau-\alpha(0)\|_1
 \geq|\phi(\alpha(t))-\phi(\alpha(0))|=|t|.
\]
To establish the displacement of the points $z_j$, consider
the polynomial
\[
 P(x)=(x-z_1)(x-z_q)\prod_{j=2}^{q-1}(x-z_j)^2.
\]
By construction, we have $\deg(P)=2q-2$, $P(z_j)=0$ for every
$j\in[q]$, and $P(x)<0$ for every
$x\in(z_j,z_{j+1})$, $j\in[q-1]$.
Since the moments of $Z_t$ through order $2q-1$
remain unchanged by Lemma~\ref{lem:moment-preserving-path}, Lemma~\ref{lem:dirichlet-transform}
gives
\[
 \sum_{j=1}^q w_j(\alpha(t))P(z_j(t))
 =\ip{P}{s(\phi(\alpha(t));Z)}.
\]
Differentiating both sides at $t=0$ and applying
Lemma~\ref{lem:concentration-derivative}, we obtain that 
\[
 \sum_{j=1}^q w_j(\alpha)\dot z_j(0)P'(z_j)
 =-\frac{1}{\phi(\alpha)}
 \E_\alpha\left[\sum_{\ell=1}^{q-1}P(y_\ell(\Pi))\right]>0,
\]
where $y_\ell(\Pi)\in(z_\ell,z_{\ell+1})$.
As a result, we have $\dot z(0)\neq0$. By continuous
differentiability of the perturbation path,
$\|z(t)-z(0)\|\asymp|t|$ for sufficiently small $|t|$. Finally, differentiating the Dirichlet integral yields 
\begin{align*}
 \frac{\dd}{\dd t}\E_{\alpha(t)}[Z_t^r]
 &=\frac{\dd}{\dd t}
 \int_{\Si_q}
 \left(\sum_{j=1}^q\pi_jz_j(t)\right)^r
 \Dir_{\alpha(t)}(\dd\pi)\\
 &=r\int_{\Si_q}
 \left(\sum_{j=1}^q\pi_jz_j(t)\right)^{r-1}
 \left(\sum_{j=1}^q\pi_j\dot z_j(t)\right)
 \Dir_{\alpha(t)}(\dd\pi)\\
 &\quad+\int_{\Si_q}
 \left(\sum_{j=1}^q\pi_jz_j(t)\right)^r
 \frac{\dd}{\dd t}\left\{
 \frac{\Gamma(\phi(\alpha(t)))}
 {\prod_{j=1}^q\Gamma(\alpha_j(t))}
 \prod_{j=1}^q\pi_j^{\alpha_j(t)-1}
 \right\}\dd\pi\\
 &=r\int_{\Si_q}
 \left(\sum_{j=1}^q\pi_jz_j(t)\right)^{r-1}
 \left(\sum_{j=1}^q\pi_j\dot z_j(t)\right)
 \Dir_{\alpha(t)}(\dd\pi)\\
 &\quad+\sum_{j=1}^q\dot\alpha_j(t)
 \int_{\Si_q}
 \left(\sum_{k=1}^q\pi_kz_k(t)\right)^r
 \left\{
 \psi(\phi(\alpha(t)))-\psi(\alpha_j(t))
 +\log\pi_j
 \right\}\Dir_{\alpha(t)}(\dd\pi)\\
 &=r\E_{\alpha(t)}\left[
 Z_t^{r-1}\sum_{j=1}^q\Pi_j(t)\dot z_j(t)\right]\\
 &\quad+\sum_{j=1}^q\dot\alpha_j(t)
 \E_{\alpha(t)}\left[
 Z_t^r\left\{
 \psi(\phi(\alpha(t)))-\psi(\alpha_j(t))
 +\log\Pi_j(t)\right\}\right],
\end{align*}
where $\psi(x)$ denotes the digamma
function. Since the perturbation path is continuously differentiable,
after restricting it to a compact interval, there exists
$b>0$ such that $\min_{t,j}\alpha_j(t)\geq b$.
For $R_1\geq\max\{1,\sup_{t,j}|z_j(t)|\}$, the
boundedness of the parameter path and its derivatives yields
\begin{align*}
 &\left|\frac{\partial}{\partial t}\left\{
 \left(\sum_{j=1}^q\pi_jz_j(t)\right)^r
 \frac{\Gamma(\phi(\alpha(t)))}
 {\prod_{j=1}^q\Gamma(\alpha_j(t))}
 \prod_{j=1}^q\pi_j^{\alpha_j(t)-1}
 \right\}\right|\\
 &\qquad\leq
 C(r+1)R_1^r
 \left(1+\sum_{j=1}^q|\log\pi_j|\right)
 \prod_{j=1}^q\pi_j^{b-1}.
\end{align*}
Since $|\log x|\leq C(b)x^{-b/2}$ for $x\in(0,1]$,
we have
\begin{align*}
 \int_{\Si_q}
 \left(1+\sum_{j=1}^q|\log\pi_j|\right)
 \prod_{j=1}^q\pi_j^{b-1}\dd\pi\leq C(q,b)
 \int_{\Si_q}\prod_{j=1}^q\pi_j^{b/2-1}\dd\pi
 = C(q,b)\frac{\Gamma(b/2)^q}{\Gamma(qb/2)}
 <\infty.
\end{align*}
Consequently, differentiation under the integral is justified
by the dominated convergence theorem. Moreover, the same
integrable upper bound yields
\[
 \sup_t\E_{\alpha(t)}[|\log\Pi_j(t)|]
 \leq C\int_{\Si_q}|\log\pi_j|
 \prod_{k=1}^q\pi_k^{b-1}\dd\pi<\infty,
 \forall \, j\in[q].
\]
Combining the preceding inequalities with $|Z_t|\leq R_1$
and $\sum_{j=1}^q\Pi_j(t)=1$, we obtain that 
\begin{align*}
 \left|\frac{\dd}{\dd t}\E_{\alpha(t)}[Z_t^r]\right|
 \leq CrR_1^{r-1}
 +CR_1^r\left(
 1+\sum_{j=1}^q\E_{\alpha(t)}[|\log\Pi_j(t)|]
 \right)\leq C(r+1)R_1^r.
\end{align*}
Therefore, we deduce that 
\begin{align*}
 \left|\E_{\alpha(t)}[Z_t^r]-\E_\alpha[Z^r]\right|
 =\left|\int_0^t
 \frac{\dd}{\dd u}\E_{\alpha(u)}[Z_u^r]\dd u\right|\leq C|t|(r+1)R_1^r,
\end{align*}
which completes the proof.
\end{proof}

\begin{remark}\label{remark:1}
Suppose that $\max_{j\in[q]}|z_j(t)|\leq R$ and
$\alpha(t)\in\Aset$ along the perturbation path.
Then there exist constants $C,R_1>0$, depending only on
$q$, $R$, and $\Aset$, such that
\begin{equation}\label{eq:path-moment-bound}
 \left|\E_{\alpha(t)}[Z_t^r]-\E_\alpha[Z^r]\right|
 \leq C|t|(r+1)R_1^r,\qquad r\geq1,
\end{equation}
where $Z_t=\sum_{j=1}^q\Pi_j(t)z_j(t)$ and
$\Pi(t)\sim\Dir(\alpha(t))$. In particular, the constants
are independent of the minimum separation among the nodes.
\end{remark}

\begin{proof}[Proof of Remark~\ref{remark:1}]
Throughout the proof, $C>0$ denotes a constant depending
only on $q$, $R$, and $\Aset$, and we may assume $R\geq1$.
For every $k\geq1$, define
\[
 D_k(t):=
 \left.
 \frac{\partial}{\partial t}s_k(\kappa;Z_t)
 \right|_{\kappa=\phi(\alpha(t))}.
\]
Since the moments of $Z_t$ through order $2q-1$ remain
unchanged along the perturbation path and
$s_k(\kappa;Z_t)$ depends only on the moments of $Z_t$
through order $k$, we have $D_k(t)=0,\forall\, k\in[2q-1]$.
Now, for every $k\geq2q$ and fixed $t$, consider the Hermite
interpolation polynomial
\begin{align*}
 P(x)
 &=\sum_{j=1}^q
 \left[
 z_j(t)^k\left(
 1-2(x-z_j(t))
 \sum_{i\neq j}\frac{1}{z_j(t)-z_i(t)}
 \right)
 +kz_j(t)^{k-1}(x-z_j(t))
 \right]
 \prod_{i\neq j}
 \frac{(x-z_i(t))^2}{(z_j(t)-z_i(t))^2}.
\end{align*}
By construction, $P$ has degree at most $2q-1$ and satisfies
\[
 P(z_j(t))=z_j(t)^k,\qquad
 P'(z_j(t))=kz_j(t)^{k-1},\qquad \forall \, j\in[q].
\]
Since $\frac{\dd}{\dd t}\phi(\alpha(t))=1$ and
$\ip{P}{s(\kappa;Z_t)}$ is independent of $t$ for every
fixed $\kappa>0$ when the polynomial $P$ is held fixed,
the chain rule yields
\begin{align*}
 D_k(t)
 =\left.
 \frac{\dd}{\dd u}
 \ip{x^k-P}{s(\phi(\alpha(u));Z_u)}
 \right|_{u=t}-
 \left.
 \frac{\partial}{\partial\kappa}
 \ip{x^k-P}{s(\kappa;Z_t)}
 \right|_{\kappa=\phi(\alpha(t))}.
\end{align*}
Moreover, Lemma~\ref{lem:dirichlet-transform} and the
interpolation conditions imply that
\begin{align*}
 &\left.
 \frac{\dd}{\dd u}
 \ip{x^k-P}{s(\phi(\alpha(u));Z_u)}
 \right|_{u=t}\\
 &\quad=
 \left.
 \frac{\dd}{\dd u}
 \sum_{j=1}^q w_j(\alpha(u))
 \left\{z_j(u)^k-P(z_j(u))\right\}
 \right|_{u=t}\\
 &\quad=
 \sum_{j=1}^q
 \left[
 \frac{\dd}{\dd t}w_j(\alpha(t))
 \left\{z_j(t)^k-P(z_j(t))\right\}
 +w_j(\alpha(t))\dot z_j(t)
 \left\{kz_j(t)^{k-1}-P'(z_j(t))\right\}
 \right]
 =0.
\end{align*}
Consequently, by Lemma~\ref{lem:concentration-derivative}, we obtain
\begin{align*}
 D_k(t)
 &=-
 \left.
 \frac{\partial}{\partial\kappa}
 \ip{x^k-P}{s(\kappa;Z_t)}
 \right|_{\kappa=\phi(\alpha(t))}\\
 &=\frac{1}{\phi(\alpha(t))}
 \E_{\alpha(t)}\left[
 \sum_{\ell=1}^{q-1}
 \left\{
 y_\ell(\Pi(t))^k-P(y_\ell(\Pi(t)))
 \right\}\right].
\end{align*}
By the Hermite interpolation remainder formula, for every
$x\in[-R,R]$ distinct from the interpolation points,
there exists $\zeta\in[-R,R]$ such that
\[
 x^k-P(x)=\binom{k}{2q}\zeta^{k-2q}
 \prod_{j=1}^q(x-z_j(t))^2.
\]
Since $|z_j(t)|\leq R$, we deduce that 
\begin{align*}
 |x^k-P(x)|
 &\leq\binom{k}{2q}R^{k-2q}
 \prod_{j=1}^q|x-z_j(t)|^2\\
 &\leq\binom{k}{2q}R^{k-2q}(2R)^{2q}
 =2^{2q}\binom{k}{2q}R^k.
\end{align*}
The same inequality holds at the interpolation points
by construction of $P$. Since
$y_\ell(\Pi(t))\in[-R,R]$ and
$\phi(\alpha(t))\geq q\amin$, we deduce that
\begin{equation}\label{eq:transformed-moment-derivative}
 |D_k(t)|\leq C\binom{k}{2q}R^k,\forall \, k\geq2q.
\end{equation}
Back to the main proof, by the recursive definition of $s_k(\kappa;Z_t)$,
we have the following identity of power series
for every $\kappa>0$,
\[
 \log\left(
 \sum_{r\geq0}\frac{(\kappa)_{r,\uparrow}}{r!}
 \E_{\alpha(t)}[Z_t^r]\xi^r
 \right)
 =\kappa\sum_{k\geq1}\frac{s_k(\kappa;Z_t)}{k}\xi^k.
\]
Differentiating both sides with respect to $t$ while
keeping $\kappa$ fixed, and then multiplying both sides
by the power series inside the logarithm, yields
\begin{align*}
 \sum_{r\geq1}\frac{(\kappa)_{r,\uparrow}}{r!}
 \frac{\dd}{\dd t}\E_{\alpha(t)}[Z_t^r]\xi^r=
 \kappa\left(
 \sum_{r\geq0}\frac{(\kappa)_{r,\uparrow}}{r!}
 \E_{\alpha(t)}[Z_t^r]\xi^r
 \right)
 \left(
 \sum_{k\geq1}\frac{1}{k}
 \frac{\partial}{\partial t}s_k(\kappa;Z_t)\xi^k
 \right).
\end{align*}
Evaluating this identity at $\kappa=\phi(\alpha(t))$
and comparing the coefficients of $\xi^r$, we obtain
\[
 \frac{(\kappa)_{r,\uparrow}}{r!}
 \frac{\dd}{\dd t}\E_{\alpha(t)}[Z_t^r]
 =\kappa\sum_{k=2q}^r
 \frac{(\kappa)_{r-k,\uparrow}}{k(r-k)!}
 \E_{\alpha(t)}[Z_t^{r-k}]D_k(t),
\]
where we have used $D_k(t)=0$ for every $k\in[2q-1]$.
Moreover, since $\kappa\geq q\amin$, we have
\[
 \frac{r!}{(\kappa)_{r,\uparrow}}
 \frac{(\kappa)_{r-k,\uparrow}}{(r-k)!}
 =\prod_{i=r-k+1}^r\frac{i}{\kappa+i-1}
 \leq\max\{1,(q\amin)^{-1}\}^k.
\]
Combining this inequality with
\eqref{eq:transformed-moment-derivative},
$\kappa\leq q\amax$, and
$|\E_{\alpha(t)}[Z_t^{r-k}]|\leq R^{r-k}$, we obtain
\begin{align*}
 \left|\frac{\dd}{\dd t}\E_{\alpha(t)}[Z_t^r]\right|
 &\leq CR^r\sum_{k=2q}^r
 \frac{1}{k}\binom{k}{2q}
 \max\{1,(q\amin)^{-1}\}^k\\
 &\leq C(r+1)
 \left(2R\max\{1,(q\amin)^{-1}\}\right)^r.
\end{align*}
Integrating the preceding inequality from $0$ to $t$
establishes \eqref{eq:path-moment-bound} with
$R_1=2R\max\{1,(q\amin)^{-1}\}$.
\end{proof}

\begin{lemma}[Moment-preserving perturbations at two separation scales]
\label{lem:two-scale-path}
Let $K\geq3$, $R,g_0>0$, and
$0<\rho<\min\{g_0/2,(\amax-\amin)/2\}$.
There exist constants $\varepsilon_0,c_2,c,C,R_1>0$,
depending only on $K,R,g_0,\Aset,\rho$, such that the
following statements hold for every separation scale
$0<\varepsilon\leq\varepsilon_0$ and initial parameter
$(z,\alpha)$ satisfying
\begin{equation}\label{eq:separation_condition}
     \max_{j<K}|z_j|\leq R\varepsilon,\quad
 \min_{j\in[K-2]}(z_{j+1}-z_j)\geq g_0\varepsilon,
 \quad |z_K-1|\leq R\varepsilon, \quad \alpha_j \in [\amin + \rho, \amax - \rho],\forall \, j \in [K].
\end{equation}
The perturbation path $(z(t),\alpha(t))$ initialized at
$(z(0),\alpha(0))=(z,\alpha)$ in
Lemma~\ref{lem:moment-preserving-path} extends to
$|t|\leq c_2\varepsilon^{2K-3}$ and satisfies
the following properties:
\begin{enumerate}[(i)]
\item $\phi(\alpha(t))=\phi(\alpha)+t$,
$\alpha(t)\in\Aset$, and
\[
 \max_{j\in[K]}|z_j(t)-z_j|\leq\rho\varepsilon/4,
 \qquad
 \|\alpha(t)-\alpha\|_1\leq\rho/4.
\]

\item For $Z_t=\sum_{j=1}^K\Pi_j(t)z_j(t)$,
where $\Pi(t)\sim\Dir(\alpha(t))$, we have 
\[
 \E_{\alpha(t)}[Z_t^r]=\E_\alpha[Z_0^r],\forall\, r\in[2K-1].
\]

\item For every $r\geq2K$, we have 
\[
 \left|\E_{\alpha(t)}[Z_t^r]-\E_\alpha[Z_0^r]\right|
 \leq C|t|(r+1)R_1^r.
\]

\item For every $j\in[K]$, we have 
\[
 |z_j(t)-z_j|\leq C|t|\varepsilon^{-(2K-4)},
 \qquad
 |\alpha_j(t)-\alpha_j|
 \leq C|t|\varepsilon^{-(2K-3)}.
\]
Furthermore, we have 
\[
 \min_{j<K}|z_j(t)-z_j|
 \geq c|t|\varepsilon^{-(2K-4)},\qquad
 |\alpha_1(t)-\alpha_1|
 \geq c|t|\varepsilon^{-(2K-3)}.
\]
\end{enumerate}
\end{lemma}

\begin{proof}
By Lemma~\ref{lem:moment-preserving-path}, the perturbation path satisfies
$\phi(\alpha(t))=\phi(\alpha)+t$ and
$\E_{\alpha(t)}[Z_t^r]=\E_\alpha[Z_0^r]$
for every $r\in[2K-1]$. We establish the dependence of
the parameter displacements on $\varepsilon$ in the
following steps.

\textbf{Step 1: Derivatives of the perturbation path.}
Since the moments through order $2K-1$ remain unchanged,
for every polynomial $P$ of degree at most $2K-1$,
Lemma~\ref{lem:dirichlet-transform} gives
\[
 \sum_{j=1}^Kw_j(\alpha(t))P(z_j(t))
 =\ip{P}{s(\phi(\alpha(t));Z_0)}.
\]
Differentiating both sides, 
we obtain that 
\begin{equation}\label{eq:hermite-system}
\begin{aligned}
 &\phi(\alpha(t))\sum_{j=1}^K
 \left\{
 \frac{\dd}{\dd t}w_j(\alpha(t))P(z_j(t))
 +w_j(\alpha(t))\dot z_j(t)P'(z_j(t))
 \right\}\\
 &\quad=
 \phi(\alpha(t))\frac{\dd}{\dd t}
 \ip{P}{s(\phi(\alpha(t));Z_0)}\\
 &\quad=
 \phi(\alpha(t))
 \left.\frac{\partial}{\partial\kappa}
 \ip{P}{s(\kappa;Z_0)}
 \right|_{\kappa=\phi(\alpha(t))}\\
 &\quad=
 \phi(\alpha(t))
 \left.\frac{\partial}{\partial\kappa}
 \ip{P}{s(\kappa;Z_t)}
 \right|_{\kappa=\phi(\alpha(t))}\\
 &\quad=
 \sum_{j=1}^K(1-w_j(\alpha(t)))P(z_j(t))
 -\E_{\alpha(t)}\left[
 \sum_{\ell=1}^{K-1}P(x_\ell(\Pi(t)))\right],
\end{aligned}
\end{equation}
where the second equality follows from
$\frac{\dd}{\dd t}\phi(\alpha(t))=1$, the third follows
from the equality of the moments of $Z_t$ and $Z_0$
through order $2K-1$, and the last follows from
Lemma~\ref{lem:concentration-derivative}. Here,
$x_\ell(\Pi(t))\in(z_\ell(t),z_{\ell+1}(t))$
is the unique zero of
$x\mapsto\sum_{j=1}^K\Pi_j(t)/(x-z_j(t))$
in the corresponding interval. Now, consider the Hermite interpolation polynomials
\[
 P_j(x)=(x-z_j)\prod_{i\neq j}(x-z_i)^2,\qquad
 H_j(x)=\ell_j(x)^2\Big(1-2\ell_j'(z_j)(x-z_j)\Big),
\]
where $\ell_j(x)=\prod_{i\neq j}(x-z_i)/(z_j-z_i)$.
By construction, we have 
\[
 \begin{aligned}
 P_j(z_i)&=0,&
 P_j'(z_i)&=\ind\{i=j\}\prod_{k\neq j}(z_j-z_k)^2,\\
 H_j(z_i)&=\ind\{i=j\},&
 H_j'(z_i)&=0.
 \end{aligned}
\]
Substituting $P_j$ and $H_j$ into
\eqref{eq:hermite-system} and using
$\dot\alpha_j=w_j+\phi(\alpha)\dot w_j$ yields
\begin{equation}\label{eq:explicit-field}
 \begin{aligned}
 \dot z_j
 =-\frac{\E_\alpha[
 \sum_{\ell=1}^{K-1}P_j(x_\ell(\Pi))]}
 {\alpha_j\prod_{i\neq j}(z_j-z_i)^2}, \qquad 
 \dot\alpha_j
 =1-\E_\alpha\left[
 \sum_{\ell=1}^{K-1}H_j(x_\ell(\Pi))\right].
 \end{aligned}
\end{equation}
Along the perturbation path, we write $P_j(x;t)$,
$H_j(x;t)$, and $\ell_j(x;t)$ for the corresponding
polynomials obtained by replacing each point $z_i$
with $z_i(t)$.

\textbf{Step 2: Upper bounds on parameter displacements.}
Since the perturbation path $(z(t),\alpha(t))$ is continuous
at $t=0$, we have
\[
 \lim_{t\to0}\max_{j\in[K]}|z_j(t)-z_j(0)|=0,
 \qquad
 \lim_{t\to0}\|\alpha(t)-\alpha(0)\|_1=0.
\]
Thus, since $\rho,\varepsilon>0$, there exists $\eta>0$
such that, for every $|t|<\eta$,
\[
 \max_{j\in[K]}|z_j(t)-z_j(0)|<\rho\varepsilon/2,
 \qquad
 \|\alpha(t)-\alpha(0)\|_1<\rho/2.
\]
Let $I$ be the maximal open interval containing zero
to which the perturbation path can be extended while
satisfying both of the above inequalities. Then, we have
$(-\eta,\eta)\subseteq I$.
Then, for every $t\in I$, the initial separation \eqref{eq:separation_condition} conditions
imply that, for sufficiently small $\varepsilon>0$,
\begin{align*}
 \min_{i<j<K}|z_i(t)-z_j(t)|
 &\geq \min_{i<j<K}|z_i(0)-z_j(0)|
 -2\max_{j\in[K]}|z_j(t)-z_j(0)|\ge  g_0\varepsilon-\rho\varepsilon
 \geq\frac{g_0\varepsilon}{2},\\
 \min_{j<K}|z_K(t)-z_j(t)|
 &\geq\min_{j<K}|z_K(0)-z_j(0)|
 -2\max_{j\in[K]}|z_j(t)-z_j(0)|\ge 1-2R\varepsilon-\rho\varepsilon
 \geq\frac12,
\end{align*}
Consequently, we deduce that 
\[
 \prod_{i\neq j}|z_j(t)-z_i(t)|^2
 \geq c\varepsilon^{2K-4},\forall \,  j\in[K].
\]
Moreover, for sufficiently small $\varepsilon>0$, we have
\[
 \max_{j\in[K]}|z_j(t)|
 \leq\max_{j\in[K]}|z_j(0)|
 +\max_{j\in[K]}|z_j(t)-z_j(0)|
 \leq1+(R+\rho/2)\varepsilon\leq2.
\]
Since $x_\ell(\Pi(t))\in(z_\ell(t),z_{\ell+1}(t))$,
the points and their interlacing zeros belong to $[-2,2]$.
Consequently, for every $x\in[-2,2]$ and $j\in[K]$, we obtain that 
\begin{align*}
 |P_j(x;t)|
 &\leq4^{2K-1},\\
 |\ell_j(x;t)|
 &\leq\frac{4^{K-1}}
 {\prod_{i\neq j}|z_j(t)-z_i(t)|}
 \leq C\varepsilon^{-(K-2)},\\
 |\ell_j'(z_j(t);t)|
 &=\left|\sum_{i\neq j}\frac{1}{z_j(t)-z_i(t)}\right|
 \leq C\varepsilon^{-1}.
\end{align*}
As a result, we have
\begin{align*}
 |H_j(x;t)|
 =|\ell_j(x;t)|^2
 \left|1-2\ell_j'(z_j(t);t)(x-z_j(t))\right|\leq C\varepsilon^{-(2K-4)}
 (1+\varepsilon^{-1})
 \leq C\varepsilon^{-(2K-3)}.
\end{align*}
Since $\alpha_j(0)\geq\amin+\rho$ and $\|\alpha(t)-\alpha(0)\|_1<\rho/2$, we have $\alpha_j(t)\geq\amin+\rho/2\geq\amin$ for every $j\in[K]$.
Combining the preceding polynomial
bounds with \eqref{eq:explicit-field}, we obtain
\begin{equation}\label{eq:two-scale-derivative-upper}
\begin{aligned}
 |\dot z_j(t)|
 &=
 \frac{\left|\E_{\alpha(t)}\left[
 \sum_{\ell=1}^{K-1}P_j(x_\ell(\Pi(t));t)\right]\right|}
 {\alpha_j(t)\prod_{i\neq j}|z_j(t)-z_i(t)|^2}
 \leq
 \frac{(K-1)4^{2K-1}}
 {\amin c\varepsilon^{2K-4}}
 \leq C\varepsilon^{-(2K-4)},\\
 |\dot\alpha_j(t)|
 &=
 \left|1-\E_{\alpha(t)}\left[
 \sum_{\ell=1}^{K-1}H_j(x_\ell(\Pi(t));t)\right]\right|\\
 &\leq1+\sum_{\ell=1}^{K-1}
 \E_{\alpha(t)}\left[|H_j(x_\ell(\Pi(t));t)|\right]\\
 &\leq1+C(K-1)\varepsilon^{-(2K-3)}
 \leq C\varepsilon^{-(2K-3)}.
\end{aligned}
\end{equation}
Integrating \eqref{eq:two-scale-derivative-upper} from $0$ to $t$, we obtain that 
\begin{align*}
 \max_{j\in[K]}|z_j(t)-z_j(0)|
 &\leq C|t|\varepsilon^{-(2K-4)},\\
 \|\alpha(t)-\alpha(0)\|_1
 &\leq C|t|\varepsilon^{-(2K-3)}.
\end{align*}
Thus, choosing $c_2>0$ sufficiently small, we have
\[
 \max_{j\in[K]}|z_j(t)-z_j(0)|
 \leq\rho\varepsilon/4,\qquad
 \|\alpha(t)-\alpha(0)\|_1\leq\rho/4
\]
for $|t|\leq c_2\varepsilon^{2K-3}$ whenever the path exists. For $t\in I$ with $|t|\leq c_2\varepsilon^{2K-3}$, these bounds are strictly smaller than those defining $I$, so that the points remain distinct and the Dirichlet parameters remain in the interior of $\Aset$. Since Lemma~\ref{lem:moment-preserving-path} continues the path from every such point, the maximality of $I$ gives $[-c_2\varepsilon^{2K-3},c_2\varepsilon^{2K-3}]\subseteq I$, which establishes parts~(i), (ii), and the upper bounds in part~(iv).

\textbf{Step 3: Lower bounds on parameter displacements.}
By Dirichlet aggregation, we have 
\[
 T:=\sum_{j=1}^{K-1}\Pi_j
 \sim\mathrm{Beta}\left(\sum_{j=1}^{K-1}\alpha_j,\alpha_K\right).
\]
Since $\alpha\in\Aset$, by the compactness of $\Aset$ and
strict positivity of the Beta density on $[1/3,2/3]$, 
we have $\PP_{\alpha}(1/3\leq T\leq2/3)\geq c>0$. For sufficiently small
$\varepsilon$, the bounds in part~(i) ensure that
$|z_j|\leq1/16$ for $j<K$ and $|z_K-1|\leq1/16$
throughout the path. 
Since $\Pi_j\geq0$, $\sum_{j<K}\Pi_j=T$ and $\Pi_K=1-T$, we obtain on event $\{1/3\leq T\leq2/3\}$ that
\begin{align*}
 \sum_{j=1}^K\frac{\Pi_j}{1/4-z_j}
 &\geq\frac{16}{5}T-\frac{16}{11}(1-T)
 \geq\frac{16}{5}\cdot\frac13-\frac{16}{11}\cdot\frac23=\frac{16}{165}>0,\\
 \sum_{j=1}^K\frac{\Pi_j}{3/4-z_j}
 &\leq\frac{16}{11}T-\frac{16}{5}(1-T)
 \leq\frac{16}{11}\cdot\frac23-\frac{16}{5}\cdot\frac13=-\frac{16}{165}<0.
\end{align*}
Since $x\mapsto\sum_{j}\Pi_j/(x-z_j)$ is strictly decreasing on $(z_{K-1},z_K)\supset[1/4,3/4]$, its zero $x_{K-1}(\Pi)$ lies in $(1/4,3/4)$.
For every $j<K$, since $x_{K-1}(\Pi)>z_j$,
we have $P_j(x_{K-1}(\Pi))\geq0$. Fix $j<K$. Along the path, $|z_i|\leq(R+\rho)\varepsilon\leq1/16$ for $i<K$ and $|z_K-1|\leq1/16$.
For $x\in[1/4,3/4]$, we have $x-z_j\geq3/16$, $|x-z_i|\geq3/16$ for $i<K$, and $|x-z_K|\geq15/16-3/4=3/16$. Since $P_j$ has one linear factor and $K-1$ squared factors,
\[
 P_j(x)=(x-z_j)\prod_{i\neq j}(x-z_i)^2
 \geq\Big(\frac{3}{16}\Big)^{1+2(K-1)}
 =\Big(\frac{3}{16}\Big)^{2K-1}.
\]
For $|x|\leq(R+\rho)\varepsilon$, we have $|x-z_i|\leq2(R+\rho)\varepsilon$ for every $i<K$, and $|x-z_K|\leq2$. Since $j$ and the remaining $K-2$ indices $i<K$ contribute one linear and $K-2$ squared factors, we have 
\begin{equation}\label{eq:preceding_bounds}
    |P_j(x)|
 \leq[2(R+\rho)\varepsilon]\cdot [2(R+\rho)\varepsilon]^{2(K-2)}\cdot4
 =4[2(R+\rho)]^{2K-3}\varepsilon^{2K-3}.
\end{equation}
Let $E:=\{1/3\leq T\leq2/3\}$ and $c_0:=(3/16)^{2K-1}$. We split the sum into the first $K-2$ zeros and the last zero.
For $\ell\leq K-2$, interlacing gives $x_\ell(\Pi)\in(z_\ell,z_{\ell+1})\subseteq[-(R+\rho)\varepsilon,(R+\rho)\varepsilon]$, so that the bound \eqref{eq:preceding_bounds} yields
\[
 \sum_{\ell=1}^{K-2}P_j(x_\ell(\Pi))\geq-(K-2)C\varepsilon^{2K-3}.
\]
For $\ell=K-1$, we have $x_{K-1}(\Pi)>z_{K-1}\geq z_j$, so that every factor of $P_j(x_{K-1}(\Pi))=(x_{K-1}(\Pi)-z_j)\prod_{i\neq j}(x_{K-1}(\Pi)-z_i)^2$ is nonnegative. On $E$, moreover, $x_{K-1}(\Pi)\in[1/4,3/4]$, so that
\[
 P_j(x_{K-1}(\Pi))\geq c_0\ind_E .
\]
Since $T\sim\mathrm{Beta}(\sum_{j<K}\alpha_j,\alpha_K)$, $\PP_\alpha(E)$ is a continuous and positive function of $\alpha$ on the compact set $\Aset$, so that $p_0:=\inf_{\alpha\in\Aset}\PP_\alpha(E)>0$. Taking expectations, we obtain
\[
 \E_\alpha\Big[\sum_{\ell=1}^{K-1}P_j(x_\ell(\Pi))\Big]
 \geq c_0\PP_\alpha(E)-(K-2)C\varepsilon^{2K-3}
 \geq c_0p_0-(K-2)C\varepsilon^{2K-3}
 \geq\frac{c_0p_0}{2}
\]
whenever $(K-2)C\varepsilon^{2K-3}\leq c_0p_0/2$, which holds for sufficiently small $\varepsilon$. Combining this
inequality with
$\prod_{i\neq j}|z_j-z_i|^2\leq C\varepsilon^{2K-4}$
for $j<K$ and derivative representations \eqref{eq:explicit-field} yields
\[
 \dot z_j\leq-c\varepsilon^{-(2K-4)},
 \forall \, j<K.
\]
Since $\ell_1(z_1)=1$, we have
$\ell_1'(z_1)=\sum_{i\neq1}(z_1-z_i)^{-1}$, and every term is negative because $z_1$ is the smallest point. Hence, for every $x\geq z_1$, we have 
\[
 H_1(x)=\ell_1(x)^2\big(1+2|\ell_1'(z_1)|(x-z_1)\big)\geq0.
\]
As a result, we obtain $H_1(x_\ell(\Pi))\geq0$ for every $\ell$, since $x_\ell(\Pi)>z_1$. Next, keeping only the term $i=2$ and using $|z_2-z_1|\leq2(R+\rho)\varepsilon$, we obtain that 
\[
 |\ell_1'(z_1)|\geq\frac{1}{|z_2-z_1|}\geq\frac{1}{2(R+\rho)\varepsilon}.
\]
For $x\in[1/4,3/4]$, we have $|x-z_i|\geq3/16$ for every $i$, $|z_1-z_i|\leq2(R+\rho)\varepsilon$ for $1<i<K$, and $|z_1-z_K|\leq9/8$, so that
\[
 |\ell_1(x)|\geq\frac{3/16}{9/8}\prod_{1<i<K}\frac{3/16}{2(R+\rho)\varepsilon}
 =\frac16\Big[\frac{3}{32(R+\rho)}\Big]^{K-2}\varepsilon^{-(K-2)}.
\]
Since moreover $x-z_1\geq3/16$, we deduce that, for $x\in[1/4,3/4]$,
\[
 H_1(x)\geq2\ell_1(x)^2|\ell_1'(z_1)|(x-z_1)
 \geq c_1\varepsilon^{-(2K-3)}, \text{ where }
 c_1:=\frac{1}{192(R+\rho)}\Big[\frac{3}{32(R+\rho)}\Big]^{2K-4}.
\]
Since $x_{K-1}(\Pi)\in[1/4,3/4]$ on $E$, we deduce that $\sum_{\ell}H_1(x_\ell(\Pi))\geq c_1\varepsilon^{-(2K-3)}\ind_E$, and hence
\[
 \E_\alpha\Big[\sum_{\ell=1}^{K-1}H_1(x_\ell(\Pi))\Big]\geq c_1p_0\,\varepsilon^{-(2K-3)}.
\]
Consequently, by \eqref{eq:explicit-field}, we obtain  $\dot\alpha_1\leq1-c_1p_0\varepsilon^{-(2K-3)}\leq-\frac{c_1p_0}{2}\varepsilon^{-(2K-3)}$ whenever $\varepsilon^{2K-3}\leq c_1p_0/2$.
Integrating these derivative bounds between $0$ and $t$
establishes the lower bounds in part~(iv).

Finally, since $\max_{j\in[K]}|z_j(t)|\leq2$ and
$\alpha(t)\in\Aset$ throughout the perturbation path,
Lemma~\ref{lem:path-props} and Remark~\ref{remark:1} with $q=K$ and $R=2$ give
\[
 \left|\E_{\alpha(t)}[Z_t^r]-\E_\alpha[Z_0^r]\right|
 \leq C|t|(r+1)R_1^r,\forall \, r\geq2K,
\]
where $C,R_1>0$ are independent of $\varepsilon$.
This establishes part~(iii) and completes the proof.
\end{proof}

\subsection{Moment-preserving perturbations of discrete measures}
\label{app:moment-curves}

\begin{lemma}[Perturbations preserving moments through order $2q-2$]
\label{lem:moment-curve}
Let $q\geq2$, $z_1<\cdots<z_q$, and $w\in\operatorname{int}(\Si_q)$. There exist $t_0>0$ and a smooth path $(z(t),w(t))$, $|t|\leq t_0$, satisfying $(z(0),w(0))=(z,w)$, $z_1(t)<\cdots<z_q(t)$, and $w(t)\in\operatorname{int}(\Si_q)$, such that
\begin{align*}
 \sum_{j=1}^qw_j(t)z_j(t)^r
 &=\sum_{j=1}^qw_jz_j^r,\forall\,  0\leq r\leq2q-2,\\
 \sum_{j=1}^qw_j(t)z_j(t)^{2q-1}
 &=\sum_{j=1}^qw_jz_j^{2q-1}+t.
\end{align*}
Moreover, for sufficiently small $|t|$, we have
\[
 \|z(t)-z\|_1\asymp|t|,\qquad
 \|w(t)-w\|_1\asymp|t|,
\]
and
\[
 W_1\left(\frac1q\sum_{j=1}^q\delta_{z_j(t)},
 \frac1q\sum_{j=1}^q\delta_{z_j}\right)
 \asymp
 W_1\left(\sum_{j=1}^qw_j(t)\delta_{z_j(t)},
 \sum_{j=1}^qw_j\delta_{z_j}\right)
 \asymp|t|,
\]
where the implicit constants depend only on the initial configuration $(z,w)$.
\end{lemma}

\begin{proof}
Consider the moment mapping $F:\R^{2q}\to\R^{2q}$ defined by
\[
 F(z,w):=\left(\sum_{j=1}^qw_jz_j^r\right)_{r=0}^{2q-1}.
\]
Its Jacobian satisfies
\[
 \frac{\partial F_r}{\partial w_j}=z_j^r,\qquad
 \frac{\partial F_r}{\partial z_j}=rw_jz_j^{r-1},
 \qquad \forall\,  0\leq r\leq2q-1.
\]
Suppose that the rows of the Jacobian are linearly dependent. Then there exists a nonzero polynomial $P(x)=\sum_{r=0}^{2q-1}p_rx^r$ satisfying
\[
 P(z_j)=0,\qquad w_jP'(z_j)=0,\qquad \forall\,  j\in[q].
\]
Since $w_j>0$ and the points are distinct, $P$ has at least $2q$ roots counted with multiplicity, contradicting $\deg(P)\leq2q-1$. Thus, the Jacobian is nonsingular. The inverse function theorem establishes the existence of a smooth path $(z(t),w(t))$ satisfying
\begin{equation}\label{eq:moment_identity}
 F(z(t),w(t))=F(z,w)+(0,\ldots,0,t).
\end{equation}
By continuity, the points remain ordered and the weights remain strictly positive for sufficiently small $|t|$. Moreover, the zeroth moment identity ensures $\sum_{j=1}^qw_j(t)=1$. 
By continuity, for sufficiently small $|t|$, we have
$z_1(t)<\cdots<z_q(t)$ and $w_j(t)>0$ for every $j\in[q]$.
Moreover, the moment identity \eqref{eq:moment_identity} at $r=0$ implies that
$\sum_{j=1}^qw_j(t)=1$. Differentiating the moment identities \eqref{eq:moment_identity}
at $t=0$ yields
\begin{equation}\label{eq:moment-curve-derivative}
 \sum_{j=1}^q\dot w_j(0)z_j^r
 +\sum_{j=1}^qw_j\dot z_j(0)
 \left.\frac{\dd}{\dd x}x^r\right|_{x=z_j}
 =\ind\{r=2q-1\},
 \forall\, 0\leq r\leq2q-1.
\end{equation}
If $\dot z(0)=0$, then \eqref{eq:moment-curve-derivative}
with $r=0,\ldots,q-1$ yields
\[
 \begin{pmatrix}
 1&1&\cdots&1\\
 z_1&z_2&\cdots&z_q\\
 \vdots&\vdots&\ddots&\vdots\\
 z_1^{q-1}&z_2^{q-1}&\cdots&z_q^{q-1}
 \end{pmatrix}
 \begin{pmatrix}
 \dot w_1(0)\\
 \dot w_2(0)\\
 \vdots\\
 \dot w_q(0)
 \end{pmatrix}
 =0.
\]
Since the determinant of the Vandermonde matrix is
$\prod_{1\leq i<j\leq q}(z_j-z_i)>0$,
we obtain $\dot w(0)=0$, which contradicts with
\eqref{eq:moment-curve-derivative}. Hence, $\dot z(0)\neq0$, and therefore $\dot w(0)\neq0$. As a result, by differentiability, we have 
\[
 \|z(t)-z\|_1\asymp|t|,\qquad
 \|w(t)-w\|_1\asymp|t|.
\]
Since the ordering of the points is preserved, the optimal matching between the uniformly weighted measures gives
\[
 W_1\left(\frac1q\sum_{j=1}^q\delta_{z_j(t)},
 \frac1q\sum_{j=1}^q\delta_{z_j}\right)
 =\frac1q\|z(t)-z\|_1\asymp|t|.
\]
Furthermore, for sufficiently small $|t|$, the closest node to $z_j$ among $\{z_i(t):i\in[q]\}$ is $z_j(t)$. Consequently, we have 
\begin{align*}
 W_1\left(\sum_{j=1}^qw_j(t)\delta_{z_j(t)},
 \sum_{j=1}^qw_j\delta_{z_j}\right)
 &\geq\sum_{j=1}^qw_j\min_{i\in[q]}|z_j-z_i(t)|\\
 &=\sum_{j=1}^qw_j|z_j-z_j(t)|\\
 &\geq\min_{j\in[q]}w_j\,\|z(t)-z\|_1
 \gtrsim|t|.
\end{align*}
Conversely, transporting the common mass $\min\{w_j(t),w_j\}$ between corresponding points and the remaining mass across the bounded interval containing all points yields
\[
 W_1\left(\sum_{j=1}^qw_j(t)\delta_{z_j(t)},
 \sum_{j=1}^qw_j\delta_{z_j}\right)
 \leq\|z(t)-z\|_1+C\|w(t)-w\|_1
 \lesssim|t|.
\]
This completes the proof.
\end{proof}

\subsection{Chi-square divergence bounds for binary distributions}

For a probability measure $\Lambda$ on $[0,1]$, let
$P_\Lambda^{(m)}$ denote the joint distribution of $m$
conditionally independent $\Bern(Z)$ variables, where
$Z\sim\Lambda$.

\begin{lemma}[Chi-square divergence under moment matching]
\label{lem:binary-channel}
Let $\Lambda$ and $\Lambda'$ be probability measures on
$[0,1]$ such that $\E_{\Lambda'}[Z]=p\in[\eta,1-\eta]$,
where $\eta\in(0,1/2)$, and $|Z-p|\leq R\delta$
$\Lambda'$-almost surely. Suppose that, for some integer
$s\geq1$ and $\varepsilon>0$, we have 
\[
 \E_\Lambda[Z^r]=\E_{\Lambda'}[Z^r],
 \forall \,  1\leq r<s,
\]
and
\[
 \left|\E_\Lambda[(Z-p)^r]-\E_{\Lambda'}[(Z-p)^r]\right|
 \leq\varepsilon(r+1)(R_1\delta)^r,
 \forall \,  s\leq r\leq m,
\]
where $R_1\geq\max\{R,1\}$. Then there exist constants
$C_1,C>0$, depending only on $\eta,R,R_1$, and $s$,
such that, whenever $m\delta^2\leq C_1$, we have 
\begin{equation}\label{eq:binary-channel}
 \chi^2(P_\Lambda^{(m)},P_{\Lambda'}^{(m)})
 \leq C\varepsilon^2(m\delta^2)^s.
\end{equation}
\end{lemma}

\begin{proof}
Let $L_\Lambda$ and $L_{\Lambda'}$ denote the likelihood ratios of $P_\Lambda^{(m)}$ and $P_{\Lambda'}^{(m)}$ with respect to $\Bern(p)^{\otimes m}$, and let $\E_p$ denote expectation under this product distribution. By conditional independence given $Z$, we have 
\begin{align*}
 L_\Lambda
 =\E_\Lambda\left[\prod_{j=1}^m
 \left(1+(Z-p)\frac{X_j-p}{p(1-p)}\right)\right]=\sum_{I\subseteq[m]}\E_\Lambda[(Z-p)^{|I|}]
 \prod_{j\in I}\frac{X_j-p}{p(1-p)},
\end{align*}
Since $X_1,\ldots,X_m$ are independent Bernoulli random variables with success probability $p$, and $\E_p[X_j-p]=0$ for every $j\in[m]$, we have
\[
 \E_p\left[
 \prod_{i\in I}(X_i-p)\prod_{j\in J}(X_j-p)
 \right]
 =
 \begin{cases}
 0, & I\neq J,\\
 [p(1-p)]^{|I|}, & I=J,
 \end{cases}
 \forall \,  I,J\subseteq[m],
\]
where the second equality follows from $\E_p[(X_j-p)^2]=p(1-p)$. Together with the moment-matching assumption, this yields
\begin{equation}\label{eq:channel-expansion}
 \E_p[(L_\Lambda-L_{\Lambda'})^2]
 =\sum_{r=s}^m\binom mr
 \frac{\left(
 \E_\Lambda[(Z-p)^r]-\E_{\Lambda'}[(Z-p)^r]
 \right)^2}{[p(1-p)]^r}.
\end{equation}
For sufficiently small $C_1$, the condition $m\delta^2\leq C_1$ ensures that
\[
 \left|(Z-p)\frac{X_j-p}{p(1-p)}\right|
 \leq\frac{2R\delta}{\eta}\leq1, \text{ $\Lambda'$-almost surely.}
\]
 By Jensen's inequality, $\log(1+x)\geq x-Cx^2$ for $|x|\leq1/2$, and $\E_{\Lambda'}[Z-p]=0$, we obtain
\begin{align*}
 \log L_{\Lambda'}
 &\geq\sum_{j=1}^m\E_{\Lambda'}\left[
 \log\left(1+(Z-p)\frac{X_j-p}{p(1-p)}\right)
 \right]
 \geq-Cm\delta^2.
\end{align*}
Combining this bound with \eqref{eq:channel-expansion}, $\binom mr\leq m^r/r!$, and the assumed moment discrepancies yields
\begin{align*}
 \chi^2(P_\Lambda^{(m)},P_{\Lambda'}^{(m)})
 &=\E_p\left[\frac{(L_\Lambda-L_{\Lambda'})^2}{L_{\Lambda'}}\right]\\
 &\leq C\varepsilon^2\exp(Cm\delta^2)
 \sum_{r=s}^{\infty}\frac{(r+1)^2}{r!}
 \left(\frac{R_1^2m\delta^2}{\eta(1-\eta)}\right)^r\\
 &\leq C\varepsilon^2(m\delta^2)^s,
\end{align*}
where the last inequality follows from $m\delta^2\leq C_1$.
\end{proof}

\subsection{Hellinger distance under beta mixing}
\label{app:latent}

\begin{lemma}[Hellinger distance under beta mixing]
\label{lem:beta-smoothing}
Let $Z=z^\top\Pi$ and $Z'=(z')^\top\Pi'$, where
$\Pi\sim\Dir(\alpha)$ and $\Pi'\sim\Dir(\beta)$,
with $\alpha,\beta$ belonging to a compact subset of
$(0,\infty)^q$ and $\|z\|_\infty,\|z'\|_\infty\leq R$.
Suppose that, for some integer $s\geq1$,
\[
 \E_\alpha[Z^r]=\E_\beta[(Z')^r],
 \qquad 1\leq r<s.
\]
Let $T\sim\mathrm{Beta}(\alpha_L,\alpha_R)$ be independent
of $(Z,Z')$, where $\alpha_L>0$ and $\alpha_R>2s$.
For every $\varepsilon\in(0,1]$ satisfying
$\varepsilon\max_{j\in[q]}\{z_j,z_j'\}\leq1-\eta$
for some fixed $\eta>0$, define
\[
 X:=1-T+\varepsilon TZ,\qquad
 X':=1-T+\varepsilon TZ'.
\]
Denote their respective probability distributions by
$\PP_X$ and $\PP_{X'}$. Then,
\begin{equation}\label{eq:beta-smoothing}
 h^2(\PP_X,\PP_{X'})
 \leq C\varepsilon^{2s}
 \left(\|z-z'\|_\infty^2+\|\alpha-\beta\|_1^2\right),
\end{equation}
where $C>0$ is independent of $\varepsilon$ and the
separations $\Delta(z)$ and $\Delta(z')$.
\end{lemma}

\begin{proof}
For $u<1$, the probability density function of $1-T+Tu$ is given by
\begin{equation}\label{eq:beta-kernel}
 k(x;u)=
 \frac{(1-x)^{\alpha_L-1}(x-u)^{\alpha_R-1}}
 {B(\alpha_L,\alpha_R)(1-u)^{\alpha_L+\alpha_R-1}}
 \ind\{u<x<1\}.
\end{equation}
Consequently, the densities of $X$ and $X'$ are respectively
\[
 p(x)=\E_\alpha[k(x;\varepsilon Z)],\qquad
 p'(x)=\E_\beta[k(x;\varepsilon Z')].
\]
Moreover, the identity
$
 h^2(\Dir_\alpha,\Dir_\beta)
 =1-\frac{B((\alpha+\beta)/2)}
 {\sqrt{B(\alpha)B(\beta)}}
$, where $B(\alpha) := \prod_{j=1}^q\Gamma(\alpha_j)/\Gamma(\phi(\alpha))$,
and the boundedness of the second derivatives of $\log B$ on compact subsets of $(0,\infty)^q$ imply
\begin{equation}\label{eq:dirichlet-hellinger}
 \|\Dir_\alpha-\Dir_\beta\|_1^2
 \leq8h^2(\Dir_\alpha,\Dir_\beta)
 \leq C\|\alpha-\beta\|_1^2.
\end{equation}

\textbf{Step 1: Hellinger distance near the lower endpoint.}
By the reverse triangle inequality in $L^2(\Si_q)$ and
$(a+b)^2\leq2(a^2+b^2)$, we have
\begin{align*}
 (\sqrt{p(x)}-\sqrt{p'(x)})^2
 &\leq\int_{\Si_q}
 \left(
 \sqrt{\Dir_\alpha(\pi)k(x;\varepsilon z^\top\pi)}
 -\sqrt{\Dir_\beta(\pi)k(x;\varepsilon(z')^\top\pi)}
 \right)^2\dd\pi\\
 &\leq2\int_{\Si_q}
 \left(\sqrt{\Dir_\alpha(\pi)}-\sqrt{\Dir_\beta(\pi)}\right)^2
 k(x;\varepsilon z^\top\pi)\dd\pi\\
 &\quad+2\int_{\Si_q}
 \left(\sqrt{k(x;\varepsilon z^\top\pi)}
 -\sqrt{k(x;\varepsilon(z')^\top\pi)}\right)^2
 \Dir_\beta(\dd\pi).
\end{align*}
For $|u|\leq R\varepsilon$ and $u\leq1-\eta$, the change of variables $y=(x-u)/(1-u)$ in \eqref{eq:beta-kernel} yields
\[
 k(x;u)\dd x
 =\frac{y^{\alpha_R-1}(1-y)^{\alpha_L-1}}
 {B(\alpha_L,\alpha_R)}\dd y.
\]
Moreover, differentiating \eqref{eq:beta-kernel} with respect to $u$ gives, for $u<x<1$,
\begin{align*}
 |\partial_u\sqrt{k(x;u)}|^2
 &=\frac{k(x;u)}{4(1-u)^2}
 \left(\alpha_L+\alpha_R-1
 -\frac{\alpha_R-1}{y}\right)^2
 \leq Ck(x;u)y^{-2}.
\end{align*}
We have
\[
 \int_0^{1\wedge v}y^{a-1}(1-y)^{b-1}\dd y
 \leq C(a,b)v^a, \text{ for any } a,b,v>0.
\]
Since $y\leq3R\varepsilon/\eta$ whenever $x\leq2R\varepsilon$, together with $\alpha_R>2$, we deduce that 
\begin{align}
 \int_{-\infty}^{2R\varepsilon}k(x;u)\dd x
 &\leq C\int_0^{1\wedge(3R\varepsilon/\eta)}
 y^{\alpha_R-1}(1-y)^{\alpha_L-1}\dd y
 \leq C\varepsilon^{\alpha_R},
 \label{eq:beta-boundary-mass}\\
 \int_{-\infty}^{2R\varepsilon}
 |\partial_u\sqrt{k(x;u)}|^2\dd x
 &\leq C\int_0^{1\wedge(3R\varepsilon/\eta)}
 y^{\alpha_R-3}(1-y)^{\alpha_L-1}\dd y
 \leq C\varepsilon^{\alpha_R-2}.
 \label{eq:beta-boundary-derivative}
\end{align}
Since $u\mapsto\sqrt{k(x;u)}$ is absolutely continuous, the Cauchy--Schwarz inequality, and \eqref{eq:beta-boundary-derivative} imply that 
\begin{align*}
 &\int_{-\infty}^{2R\varepsilon}
 \left(\sqrt{k(x;\varepsilon z^\top\pi)}
 -\sqrt{k(x;\varepsilon(z')^\top\pi)}\right)^2\dd x\\
 &\qquad\leq C\varepsilon^{\alpha_R-2}
 \left|\varepsilon(z-z')^\top\pi\right|^2
 \leq C\varepsilon^{\alpha_R}\|z-z'\|_\infty^2.
\end{align*}
Combining the preceding inequalities with \eqref{eq:dirichlet-hellinger} and \eqref{eq:beta-boundary-mass}, and using $\alpha_R>2s$, we obtain
\begin{equation}\label{eq:beta-boundary}
\begin{aligned}
 \int_{-\infty}^{2R\varepsilon}
 (\sqrt p-\sqrt{p'})^2\dd x
 &\leq C\varepsilon^{\alpha_R}
 \left(\|\alpha-\beta\|_1^2+\|z-z'\|_\infty^2\right)\\
 &\leq C\varepsilon^{2s}
 \left(\|\alpha-\beta\|_1^2+\|z-z'\|_\infty^2\right).
\end{aligned}
\end{equation}

\textbf{Step 2: Moment cancellation on the remaining interval.}
For $2R\varepsilon<x<1$ and $|u|\leq R\varepsilon$, we have $x-u\asymp x$ and $1-u\asymp1$. Consequently, \eqref{eq:beta-kernel} implies
\[
 k(x;u)\asymp k(x;0),\qquad
 |\partial_u^rk(x;u)|
 \leq C(r)k(x;0)x^{-r},\forall\,  0\leq r\leq s.
\]
By Taylor's theorem, for every $|u|\leq R$, we have
\[
 k(x;\varepsilon u)
 =\sum_{r=0}^{s-1}
 \frac{\varepsilon^ru^r}{r!}\partial_u^rk(x;0)
 +R_s(x,u).
\]
Applying Taylor's theorem to $k(x;\cdot)$ and its first
derivative, respectively, yields
\begin{align*}
 |R_s(x,u)|
 &\leq\frac{\varepsilon^s|u|^s}{s!}
 \sup_{|v|\leq R\varepsilon}
 |\partial_v^sk(x;v)|
 \leq C\varepsilon^sk(x;0)x^{-s},\\
 |\partial_uR_s(x,u)|
 &\leq\frac{\varepsilon^s|u|^{s-1}}{(s-1)!}
 \sup_{|v|\leq R\varepsilon}
 |\partial_v^sk(x;v)|
 \leq C\varepsilon^sk(x;0)x^{-s},
\end{align*}
where the last inequalities follow from the preceding
derivative bounds and $|u|\leq R$. Consequently,
\begin{equation}\label{eq:beta-remainder}
 |R_s(x,u)|+|\partial_uR_s(x,u)|
 \leq C\varepsilon^sk(x;0)x^{-s}.
\end{equation}
Substituting the Taylor expansion into the definitions of
$p(x)$ and $p'(x)$, we obtain
\begin{align*}
 p(x)-p'(x)
 &=\sum_{r=0}^{s-1}
 \frac{\varepsilon^r}{r!}\partial_u^rk(x;0)
 \left(\E_\alpha[Z^r]-\E_\beta[(Z')^r]\right)+\E_\alpha[R_s(x,Z)]
 -\E_\beta[R_s(x,Z')]\\
 &=\E_\alpha[R_s(x,Z)]
 -\E_\beta[R_s(x,Z')],
\end{align*}
where the last equality follows from the moment-matching
assumption $\E_\alpha[Z^r]=\E_\beta[(Z')^r]$ for
$0\leq r\leq s-1$. Hence, by the mean value theorem, inequalities \eqref{eq:beta-remainder}, and \eqref{eq:dirichlet-hellinger}, we have 
\begin{align*}
 |p(x)-p'(x)|
 &=\left|\E_\alpha[R_s(x,Z)]
 -\E_\beta[R_s(x,Z')]\right|\\
 &=\int_{\Si_q}[R_s(x,z^\top\pi)-R_s(x,(z')^\top\pi)]\Dir_\alpha(\dd\pi)
+\int_{\Si_q}R_s(x,(z')^\top\pi)\,(\Dir_\alpha-\Dir_\beta)(\dd\pi),\\
 &\leq\sup_{|u|\leq R}|\partial_uR_s(x,u)|
 \|z-z'\|_\infty+\sup_{|u|\leq R}|R_s(x,u)|
 \|\Dir_\alpha-\Dir_\beta\|_1\\
 &\leq C\varepsilon^sk(x;0)x^{-s}
 \left(\|z-z'\|_\infty+\|\alpha-\beta\|_1\right).
\end{align*}
Since $p'(x)\asymp k(x;0)$, we obtain
\begin{align*}
 \int_{\{2R\varepsilon<x<1\}}
 (\sqrt p-\sqrt{p'})^2\dd x
 &\leq\int_{\{2R\varepsilon<x<1\}}
 \frac{(p-p')^2}{p'}\dd x\\
 &\leq C\varepsilon^{2s}
 \left(\|z-z'\|_\infty^2+\|\alpha-\beta\|_1^2\right)
 \int_0^1k(x;0)x^{-2s}\dd x\\
 &\leq C\varepsilon^{2s}
 \left(\|z-z'\|_\infty^2+\|\alpha-\beta\|_1^2\right),
\end{align*}
where the last inequality follows from
\[
 \int_0^1k(x;0)x^{-2s}\dd x
 =\frac{B(\alpha_L,\alpha_R-2s)}
 {B(\alpha_L,\alpha_R)}<\infty
\]
under the assumption $\alpha_R>2s$. Combining this bound with \eqref{eq:beta-boundary} establishes \eqref{eq:beta-smoothing}.
\end{proof}

\subsection{Rescaled Inverse Inequalities}\label{app:scale-free}

\begin{lemma}[Rescaled inverse inequalities]\label{lem:scale-free}
Let $K\geq3$, $R_0\geq1$, $c\in\Si_V$, and $b>0$. Suppose that $(a^*,\alpha^*),(\widehat a,\widehat\alpha)\in\Si_V^K\times\Aset$ satisfy $\Delta(a^*)>0$ and
\[
 \max_{j\in[K]}\{\|a_j^*-c\|,\|\widehat a_j-c\|\}\leq R_0b.
\]
Then, we have
\begin{align}
 &\diam(a^*)^3\Delta(a^*)^{2K-4}
 \left\{W_1(G_{a^*},G_{\widehat a})
 +\Delta(a^*)\|\widehat\alpha^{\tau^*}-\alpha^*\|_1\right\}
 \nonumber\\
 &\qquad\leq C(K,\Aset,R_0)b^{2K}
 \sum_{r=1}^{2K}b^{-r}
 \left\|\E_{a^*,\alpha^*}[(Q-c)^{\otimes r}]
 -\E_{\widehat a,\widehat\alpha}[(Q-c)^{\otimes r}]\right\|_F.
 \label{eq:rescaled-discrepancy}
\end{align}
\end{lemma}

\begin{proof}
Consider the rescaled topic vectors
\[
 \widetilde a_j^*:=\frac{a_j^*-c}{b},\qquad
 \widetilde{\widehat a}_j:=\frac{\widehat a_j-c}{b},
 \qquad \forall\, j\in[K].
\]
Then $\|\widetilde a_j^*\|,\|\widetilde{\widehat a}_j\|
\leq R_0$ for all $j\in[K]$. Since $\sum_{j=1}^K\Pi_j=1$,
we have
$\widetilde Q=\sum_{j=1}^K\Pi_j\widetilde a_j=(Q-c)/b$.
Consequently, we obtain that 
\begin{align*}
 e_{2K}((\widetilde a^*,\alpha^*),
 (\widetilde{\widehat a},\widehat\alpha))
 &=
 \sum_{r=1}^{2K}
 \left\|\E_{\widetilde a^*,\alpha^*}[\widetilde Q^{\otimes r}]
 -\E_{\widetilde{\widehat a},\widehat\alpha}
 [\widetilde Q^{\otimes r}]\right\|_F\\
 &=
 \sum_{r=1}^{2K}b^{-r}
 \left\|\E_{a^*,\alpha^*}[(Q-c)^{\otimes r}]
 -\E_{\widehat a,\widehat\alpha}[(Q-c)^{\otimes r}]\right\|_F.
\end{align*}
Moreover, the transformation rescales all Euclidean distances
by $b^{-1}$. In particular, we have
\[
 \diam(\widetilde a^*)=\frac{\diam(a^*)}{b},\qquad
 \Delta(\widetilde a^*)=\frac{\Delta(a^*)}{b},\qquad
 W_1(G_{\widetilde a^*},G_{\widetilde{\widehat a}})
 =\frac{W_1(G_{a^*},G_{\widehat a})}{b}.
\]
Since the rescaled topic vectors need not belong to $\Si_V$,
we first embed them into $\Si_{2K+1}$. We have 
 $\dim\operatorname{span}
 \{\widetilde a_j^*,\widetilde{\widehat a}_j:j\in[K]\}
 \leq 2K,$
whereas the subspace
\[
 H:=\left\{y\in\R^{2K+1}:
 \sum_{v=1}^{2K+1}y_v=0\right\}
\]
has dimension $2K$. Hence, there exists a linear isometry
$L$ from the span of the rescaled topic vectors into $H$.
Define the affine map $\Phi$ coordinatewise by
\[
 [\Phi(x)]_v:=\frac{1+(Lx)_v/R_0}{2K+1},
 \forall\,  v\in[2K+1].
\]
For every rescaled topic vector $x$, we have
$|(Lx)_v|\leq\|Lx\|=\|x\|\leq R_0$ and
$\sum_{v=1}^{2K+1}(Lx)_v=0$. Consequently, we deduce that $[\Phi(x)]_v\geq0,\forall \, v \in [2K+1]$ and $\sum_{v=1}^{2K+1}[\Phi(x)]_v=1$. As a result, $\Phi(x)\in\Si_{2K+1}$. Moreover, we also have 
\[
 \|\Phi(x)-\Phi(y)\|
 =\frac{\|L(x-y)\|}{(2K+1)R_0}
 =\frac{\|x-y\|}{(2K+1)R_0}.
\]
Hence, $\Phi$ preserves the optimal matching permutations
and leaves the aligned Dirichlet loss unchanged. Since $\Phi$ is affine and $\sum_{j=1}^K\Pi_j=1$, we have
\[
 \sum_{j=1}^K\Pi_j\Phi(\widetilde a_j)
 =\Phi(\widetilde Q)
 =\Phi(0)+\frac{L\widetilde Q}{(2K+1)R_0}.
\]
Expanding the $r$-th tensor power of the above expression,
the constant term $\Phi(0)^{\otimes r}$ cancels when taking
the difference between the two expectations. Since
$\|\Phi(0)\|\leq1$ and $L^{\otimes k}$ preserves the
Frobenius norm, the triangle inequality yields
\begin{align*}
 \left\|
 \E_{\widetilde a^*,\alpha^*}
 [\Phi(\widetilde Q)^{\otimes r}]
 -\E_{\widetilde{\widehat a},\widehat\alpha}
 [\Phi(\widetilde Q)^{\otimes r}]
 \right\|_F\leq
 \sum_{k=1}^r\binom{r}{k}
 \left\|
 \E_{\widetilde a^*,\alpha^*}
 [\widetilde Q^{\otimes k}]
 -\E_{\widetilde{\widehat a},\widehat\alpha}
 [\widetilde Q^{\otimes k}]
 \right\|_F.
\end{align*}
Summing over $r=1,\ldots,2K$ gives
\begin{equation}\label{ine:scale1}
    e_{2K}((\Phi(\widetilde a^*),\alpha^*),
 (\Phi(\widetilde{\widehat a}),\widehat\alpha))
 \leq C(K)
 e_{2K}((\widetilde a^*,\alpha^*),
 (\widetilde{\widehat a},\widehat\alpha)).
\end{equation}
Applying Theorems~\ref{thm:spatial-arbitrary}
and~\ref{thm:dirichlet-arbitrary} to the transformed
configurations, we have
\begin{align}
 &\diam(\Phi(\widetilde a^*))^3
 \Delta(\Phi(\widetilde a^*))^{2K-4}
 \Big[W_1(G_{\Phi(\widetilde a^*)},
 G_{\Phi(\widetilde{\widehat a})})
 +\Delta(\Phi(\widetilde a^*))
 \|\widehat\alpha^{\tau^*}-\alpha^*\|\Big] \nonumber \\
&\leq C(K,\Aset)
 e_{2K}((\Phi(\widetilde a^*),\alpha^*),
 (\Phi(\widetilde{\widehat a}),\widehat\alpha)). \label{ine:scale2}
\end{align}
By the distance scaling property of $\Phi$, we also have 
\begin{equation}\label{ine:scale3}
    \diam(\Phi(\widetilde a^*))
 =\frac{\diam(a^*)}{(2K+1)R_0b},
 \Delta(\Phi(\widetilde a^*))
 =\frac{\Delta(a^*)}{(2K+1)R_0b},
 W_1(G_{\Phi(\widetilde a^*)},
 G_{\Phi(\widetilde{\widehat a})})
 =\frac{W_1(G_{a^*},G_{\widehat a})}{(2K+1)R_0b}.
\end{equation}
Combining \eqref{ine:scale1}, \eqref{ine:scale2}, and \eqref{ine:scale3} together, we obtain that 
\begin{align*}
 \frac{\diam(a^*)^3\Delta(a^*)^{2K-4}}
 {((2K+1)R_0b)^{2K}}
 \Big[W_1(G_{a^*},G_{\widehat a})
 +\Delta(a^*)\|\widehat\alpha^{\tau^*}-\alpha^*\|\Big]\leq C(K,\Aset)
 e_{2K}((\widetilde a^*,\alpha^*),
 (\widetilde{\widehat a},\widehat\alpha)).
\end{align*}
Multiplying both sides by $((2K+1)R_0b)^{2K}$ and
absorbing $((2K+1)R_0)^{2K}$ into the constant establishes
\eqref{eq:rescaled-discrepancy}. The proof is complete.
\end{proof}

\section{Proofs of Inverse Inequalities}\label{app:inverse}

Throughout this section, let $S = \mathrm{span}\{a_1^*, \ldots,a_K^*, \widehat a_1, \ldots, \widehat a_K\}$ denote the joint linear span of the true and fitted topic vectors. All polynomial coefficient norms are taken with respect to orthonormal coordinates on $S$. We first introduce an interpolation polynomial used in the subsequent proofs.

\begin{lemma}[Coefficient norm of interpolation polynomial]\label{lem:collision-interpolation}
Let $z_1,\ldots,z_N\in S$ satisfy $\max_{1\leq i\leq N}\|z_i\|\leq R$, $N\leq2K$, and $z_1\neq z_i,\forall \, i \ge 2$. Consider polynomial $
 \displaystyle P(x)=\prod_{i=2}^N
 \left\langle\frac{z_1-z_i}{\|z_1-z_i\|},x-z_i\right\rangle
$. Then, we have $\|P\|_{\coef}\leq C(K,R)$.
\end{lemma}

\begin{proof}
 Let $e_1,\ldots,e_{\dim(S)}$ be an orthonormal basis of $S$.
For every affine factor of the form $\ip{v}{x-z}$, where
$\|v\|_2=1$ and $\|z\|_2\leq R$, we have
\[
 \ip{v}{x-z}
 =\sum_{i=1}^{\dim(S)}\ip{v}{e_i}\ip{e_i}{x}
 -\ip{v}{z}.
\]
By the Cauchy--Schwarz inequality and $\dim(S)\leq2K$, we deduce that 
\begin{align*}
 \|\ip{v}{x-z}\|_{\coef}
 =\sum_{i=1}^{\dim(S)}|\ip{v}{e_i}|+|\ip{v}{z}|\leq\sqrt{\dim(S)}
 \left(\sum_{i=1}^{\dim(S)}|\ip{v}{e_i}|^2\right)^{1/2}
 +\|z\|_2\leq\sqrt{2K}+R.
\end{align*}
Since the coefficient norm is submultiplicative and polynomial $P$ is
a product of $N-1$ such affine factors, we obtain that 
\[
 \|P\|_{\coef}\leq(\sqrt{2K}+R)^{N-1}\leq C(K,R),
\]
where the last inequality follows from $N \le 2K$. 
\end{proof}

\subsection{Proof of Inverse Inequality of the Dirichlet Total Concentration}\label{app:proof-total}

Using the uniqueness of the total concentration established in Appendix~\ref{app:moment-hull}, we first introduce an inverse inequality for scalar Dirichlet means.

\begin{lemma}[Scalar inverse inequality for the total concentration]\label{lem:scalar-stability}
Fix $K\geq2$, $R>0$, and $g_0>0$. Let $z,z'\in[-R,R]^K$, $\alpha,\beta\in\Aset$, and define $Z=\sum_{j=1}^K\Pi_jz_j$ and $Z'=\sum_{j=1}^K\Pi'_jz'_j$, where $\Pi\sim\Dir(\alpha)$ and $\Pi'\sim\Dir(\beta)$. If $\max\{\max_{j,k\in[K]}|z_j-z_k|, \max_{j,k\in[K]} |z_j'-z_k'|\}\geq g_0$, then there exists a constant $C(K,R,g_0,\Aset)>0$ such that
\begin{equation}\label{eq:scalar-stability}
 |\phi(\alpha)-\phi(\beta)|
 \leq C(K,R,g_0,\Aset)
 \sum_{r=1}^{2K}
 \left|\E_\alpha[Z^r]-\E_\beta[(Z')^r]\right|.
\end{equation}
\end{lemma}

\begin{proof}
We may assume that $\phi(\alpha)\le \phi(\beta)$. Define $P_z(x):=\prod_{j=1}^K(x-z_j)$. By Lemma~\ref{lem:dirichlet-transform}, for every $0\leq r\leq2K$, we have
\[
 s_r(\phi(\alpha);Z)=\sum_{j=1}^Kw_j(\alpha)z_j^r,
 \qquad
 s_r(\phi(\beta);Z')=\sum_{j=1}^Kw_j(\beta)(z'_j)^r.
\]
Since $P_z^2$ is a polynomial of degree $2K$, it follows that
\[
 \ip{P_z^2}{s(\phi(\alpha);Z)}
 =\sum_{j=1}^Kw_j(\alpha)P_z(z_j)^2=0,
 \qquad
 \ip{P_z^2}{s(\phi(\beta);Z')}
 =\sum_{j=1}^Kw_j(\beta)P_z(z'_j)^2\geq0.
\]
Consider the compact set $\mathcal V$ of tuples $(z,\alpha,z',\beta,\kappa)$ satisfying the assumptions of the lemma and $\phi(\alpha)\leq\kappa\le \phi(\beta)$. Let $\mathcal V_0\subseteq\mathcal V$ be the closed subset
on which $\E_\alpha[Z^r]=\E_\beta[(Z')^r]$ for every
$r\in[2K]$. Since at least one of $Z$ and $Z'$ is nonconstant and their
first two moments coincide on $\mathcal V_0$, both are
nonconstant on $\mathcal V_0$. Proposition~\ref{lem:unique-total}
therefore implies that $\phi(\alpha)=\kappa=\phi(\beta)$. Since $P_z(z_j)=0$ for every $j\in[K]$, after
aggregating repeated points, Lemma~\ref{lem:concentration-derivative}
yields
\[
 \left.\frac{\partial}{\partial\kappa}
 \ip{P_z^2}{s(\kappa;Z)}\right|_{\kappa=\phi(\alpha)}<0,
 \forall\,(z,\alpha,z',\beta,\kappa)
 \in\mathcal V_0.
\]
By continuity of the derivative of the mean transform and the compactness of
$\mathcal V_0$, there exists a constant
$C(K,R,g_0,\Aset)>0$ such that
\[
 \frac{\partial}{\partial\kappa}
 \ip{P_z^2}{s(\kappa;Z)}\leq-2C(K,R,g_0,\Aset),
 \forall\,(z,\alpha,z',\beta,\kappa)
 \in\mathcal V_0.
\]
Consequently, the compact subset $\mathcal{V}_1 \subset \mathcal V$
on which
\[
 \frac{\partial}{\partial\kappa}
 \ip{P_z^2}{s(\kappa;Z)}\geq-C(K,R,g_0,\Aset)
\]
is disjoint from $\mathcal V_0$. Hence, the
moment discrepancy
$\sum_{r=1}^{2K}
|\E_\alpha[Z^r]-\E_\beta[(Z')^r]|>\delta$, for some $\delta > 0$ depends only on $K,R,g_0$, and $\mathcal{A}$,
on $\mathcal V_1$ whenever it is nonempty. Hence, if
$
 \sum_{r=1}^{2K}
 \left|\E_\alpha[Z^r]-\E_\beta[(Z')^r]\right|<\delta,
$
we have
\begin{equation}\label{eq:uniform-boundary-derivative}
 \frac{\partial}{\partial\kappa}
 \ip{P_z^2}{s(\kappa;Z)}
 \leq-C(K,R,g_0,\Aset),
 \forall\,\kappa\in[\phi(\alpha),\phi(\beta)].
\end{equation}
Integrating \eqref{eq:uniform-boundary-derivative} over $[\phi(\alpha),\phi(\beta)]$ and using $\ip{P_z^2}{s(\phi(\alpha);Z)}=0$, we obtain that 
\[
 \ip{P_z^2}{s(\phi(\beta);Z)} = \ip{P_z^2}{s(\phi(\beta);Z)}-\ip{P_z^2}{s(\phi(\alpha);Z)}
 \leq-C(K,R,g_0,\Aset)(\phi(\beta)-\phi(\alpha)).
\]
By the recursion \eqref{eq:cand-recursion}, for each fixed
$\kappa>0$, $s_r(\kappa;Z)$ and $s_r(\kappa;Z')$ are given
by the same polynomial in their respective moments up to
order $r$, with coefficients continuous in $\kappa$.
Evaluating both transforms at $\kappa=\phi(\beta)$ and using
$|Z|,|Z'|\leq R$ and $\phi(\beta)\in[K\amin,K\amax]$,
the mean value theorem yields
\[
 |s_r(\phi(\beta);Z)-s_r(\phi(\beta);Z')|
 \leq C(K,R,\Aset)\sum_{\ell=1}^r
 |\E_\alpha[Z^\ell]-\E_\beta[(Z')^\ell]|,
 \forall\, 1\leq r\leq 2K.
\]
Combining this bound with $\|P_z^2\|_{\coef}\leq(1+R)^{2K}$ and $\ip{P_z^2}{s(\phi(\beta);Z')}\geq0$, we obtain that 
\begin{align*}
 C(K,R,g_0,\Aset)(\phi(\beta)-\phi(\alpha))
 \leq\ip{P_z^2}{s(\phi(\beta);Z')-s(\phi(\beta);Z)}\leq C(K,R,\Aset)
 \sum_{r=1}^{2K}|\E_\alpha[Z^r]-\E_\beta[(Z')^r]|.
\end{align*}
Otherwise, if $\sum_{r=1}^{2K}|\E_\alpha[Z^r]-\E_\beta[(Z')^r]|\geq\delta$, then
\[
 |\phi(\alpha)-\phi(\beta)|
 \leq K(\amax-\amin)
 \leq\frac{K(\amax-\amin)}{\delta}
 \sum_{r=1}^{2K}
 \left|\E_\alpha[Z^r]-\E_\beta[(Z')^r]\right|.
\]
Combining the two cases establishes \eqref{eq:scalar-stability}.
\end{proof}

\subsubsection{Proof of Theorem~\ref{prop:total}}
\begin{proof}
If $\diam(a^*)=0$, the desired inequality holds trivially. If $e_{2K}((a^*,\alpha^*),(\widehat a,\widehat\alpha))\geq\diam(a^*)^2$, we obtain that
\begin{align*}
 \diam(a^*)^{2K}|\phi(\alpha^*)-\phi(\widehat\alpha)|
 \leq 2^{K-1}K(\amax-\amin)\diam(a^*)^2\leq C(K,\Aset)e_{2K}((a^*,\alpha^*),(\widehat a,\widehat\alpha)),
\end{align*}
where the first inequality follows from $\diam(a^*) \le \sqrt{2}$. 
It therefore suffices to consider the case $0\leq e_{2K}((a^*,\alpha^*),(\widehat a,\widehat\alpha))<\diam(a^*)^2$. Let $u\in\R^V$ be a unit vector parallel to the difference between two true topics whose distance is $\diam(a^*)$. We define
\[
 z_j^*:=\frac{u^\top(a_j^*-a_1^*)}{\diam(a^*)},
 \widehat z_j:=\frac{u^\top(\widehat a_j-a_1^*)}{\diam(a^*)},
 \forall j\in[K].
\]
By construction, we have $\max_{j\in[K]}|z_j^*|\leq1$ and $\max_{j,k\in[K]}|z_j^*-z_k^*|=1$. Writing $Q^*=A^*\Pi^*$ and $\widehat Q=\widehat A\widehat\Pi$, where $\Pi^*\sim\Dir(\alpha^*)$ and $\widehat\Pi\sim\Dir(\widehat\alpha)$, the corresponding scalar Dirichlet means can be expressed as 
\[
 Z^*=\sum_{j=1}^K\Pi_j^*z_j^*
 =\frac{u^\top(Q^*-a_1^*)}{\diam(a^*)},
 \qquad
 \widehat Z=\sum_{j=1}^K\widehat\Pi_j\widehat z_j
 =\frac{u^\top(\widehat Q-a_1^*)}{\diam(a^*)}.
\]
By the binomial expansion and the identity $\E_{\alpha^*}[(u^\top Q^*)^k]=\ip{T_k(a^*,\alpha^*)}{u^{\otimes k}}$, we obtain that 
\begin{align*}
 \left|\E_{\alpha^*}[(Z^*)^r]
 -\E_{\widehat\alpha}[\widehat Z^r]\right|
 &\leq\diam(a^*)^{-r}
 \sum_{k=1}^r\binom{r}{k}|u^\top a_1^*|^{r-k}
 \left|\ip{T_k(a^*,\alpha^*)-
 T_k(\widehat a,\widehat\alpha)}{u^{\otimes k}}\right|\\
 &\leq\diam(a^*)^{-r}
 \sum_{k=1}^r\binom{r}{k}
 \|T_k(a^*,\alpha^*)-T_k(\widehat a,\widehat\alpha)\|_F\\
 &\leq2^r\diam(a^*)^{-r}
 e_{2K}((a^*,\alpha^*),(\widehat a,\widehat\alpha)), \forall\, r \le 2K.
\end{align*}
As a result, taking $r=2$ and using $|Z^*|\leq1$, we obtain that 
\[
 \E_{\widehat\alpha}[\widehat Z^2]
 \leq1+4\diam(a^*)^{-2}
 e_{2K}((a^*,\alpha^*),(\widehat a,\widehat\alpha))
 \leq5.
\]
In contrast, by the Dirichlet second-moment identity, we have 
\begin{align*}
 \E_{\widehat\alpha}[\widehat Z^2]
 =\frac{1}{\phi(\widehat\alpha)+1}
 \sum_{j=1}^Kw_j(\widehat\alpha)\widehat z_j^2
 +\frac{\phi(\widehat\alpha)}{\phi(\widehat\alpha)+1}
 \left(\sum_{j=1}^Kw_j(\widehat\alpha)\widehat z_j\right)^2\geq\frac{\wmin}{K\amax+1}
 \max_{j\in[K]}|\widehat z_j|^2.
\end{align*}
Consequently, $\max_{j\in[K]}|\widehat z_j|\leq\{5(K\amax+1)/\wmin\}^{1/2}$. Thus, the norm of both scalar normalized topics is bounded by a scalar depends only on $K$ and $\Aset$. Applying Lemma~\ref{lem:scalar-stability} with $g_0=1$ gives
\begin{align*}
 |\phi(\alpha^*)-\phi(\widehat\alpha)|
 &\leq C(K,\Aset)\sum_{r=1}^{2K}
 \left|\E_{\alpha^*}[(Z^*)^r]
 -\E_{\widehat\alpha}[\widehat Z^r]\right|\\
 &\leq C(K,\Aset)
 \sum_{r=1}^{2K}2^r\diam(a^*)^{-r}
 e_{2K}((a^*,\alpha^*),(\widehat a,\widehat\alpha))\\
 &\leq C'(K,\Aset)\diam(a^*)^{-2K}
 e_{2K}((a^*,\alpha^*),(\widehat a,\widehat\alpha)),
\end{align*}
where the last inequality follows from $\diam(a^*)\leq\sqrt{2}$. Multiplying both sides by $\diam(a^*)^{2K}$ completes the proof.
\end{proof}
\subsection{Proof of Inverse Inequality for Topics under Arbitrary Regime}\label{app:proof-arbitrary}

\begin{proof}[Proof of Theorem~\ref{thm:spatial-arbitrary}]

Recall that $\Delta\leq\diam(a^*)\leq \sqrt{2}$ and $W_1(G_{a^*},G_{\widehat a})\leq 2$. 

Now, if $e_{2K}((a^*,\alpha^*),(\widehat a,\widehat\alpha))\geq \delta\diam(a^*)^2$, with $\delta$ depends on $K,\Aset$ that we will choose later, then we have 
\begin{align*}
 \diam(a^*)^3\Delta^{2K-4}W_1(G_{a^*},G_{\widehat a})
 &\leq2\diam(a^*)^{2K-1}\\
 &\leq C(K)\diam(a^*)^2\\
 &\leq \dfrac{C(K)}{\delta}e_{2K}((a^*,\alpha^*),(\widehat a,\widehat\alpha)),
\end{align*}
which establishes the desired inequality. Consequently, we suppose $e_{2K}((a^*,\alpha^*),(\widehat a,\widehat\alpha))<\delta \diam(a^*)^2$. 

\textbf{Step 1: Diameter normalization and polynomial bounds.} 
Let $Q^*=A^*\Pi^*$ and $\widehat Q=\widehat A\widehat\Pi$, where $\Pi^*\sim\Dir(\alpha^*)$ and $\widehat\Pi\sim\Dir(\widehat\alpha)$. Since $Q^*\in\conv\{a_1^*,\ldots,a_K^*\}$ almost surely, we have $\E_{\alpha^*}\|Q^*-a_1^*\|^2\leq\diam(a^*)^2$. Moreover, by the Dirichlet second-moment identity, we have 
\begin{align*}
 \E_{\widehat\alpha}\|\widehat Q-a_1^*\|^2
 &=\E_{\widehat\alpha}
 \left\|\sum_{j=1}^K\widehat\Pi_j(\widehat a_j-a_1^*)\right\|^2\\
 &=\sum_{j,k=1}^K
 \E_{\widehat\alpha}[\widehat\Pi_j\widehat\Pi_k]
 \ip{\widehat a_j-a_1^*}{\widehat a_k-a_1^*}\\
 &=\frac{1}{\phi(\widehat\alpha)+1}
 \sum_{j=1}^Kw_j(\widehat\alpha)\|\widehat a_j-a_1^*\|^2
 +\frac{\phi(\widehat\alpha)}{\phi(\widehat\alpha)+1}
 \left\|\sum_{j=1}^Kw_j(\widehat\alpha)(\widehat a_j-a_1^*)\right\|^2\\
 &=\frac{1}{\phi(\widehat\alpha)+1}
 \sum_{j=1}^Kw_j(\widehat\alpha)\|\widehat a_j-a_1^*\|^2
 +\frac{\phi(\widehat\alpha)}{\phi(\widehat\alpha)+1}
 \|\E_{\widehat\alpha}[\widehat Q]-a_1^*\|^2 \\
 &\geq\frac{\wmin}{K\amax+1}
 \max_{j\in[K]}\|\widehat a_j-a_1^*\|^2.
\end{align*}
Since the column spaces of $T_2(a^*,\alpha^*)$ and $T_2(\widehat a,\widehat\alpha)$ are contained in the joint linear span $S$, we have $\rank(T_2(a^*,\alpha^*)-T_2(\widehat a,\widehat\alpha))\leq\dim(S)\leq2K$. By expanding the squared Euclidean norms and using the definitions of the first- and second-order moment tensors, we have 
\begin{align*}
\E_{\alpha^*}\|Q^*-a_1^*\|^2
&=\operatorname{tr}(T_2(a^*,\alpha^*))
-2(a_1^*)^\top T_1(a^*,\alpha^*)
+\|a_1^*\|^2,\\
\E_{\widehat\alpha}\|\widehat Q-a_1^*\|^2
&=\operatorname{tr}(T_2(\widehat a,\widehat\alpha))
-2(a_1^*)^\top T_1(\widehat a,\widehat\alpha)
+\|a_1^*\|^2.
\end{align*}
Applying $|\operatorname{tr}(M)|\leq\sqrt{\rank(M)}\|M\|_F$ for symmetric matrices $M$, we deduce that 
\begin{align*}
 \left|\E_{\alpha^*}\|Q^*-a_1^*\|^2
 -\E_{\widehat\alpha}\|\widehat Q-a_1^*\|^2\right|
 &\leq
 \left|\operatorname{tr}\big(T_2(a^*,\alpha^*)-T_2(\widehat a,\widehat\alpha)\big)\right|
 +2\left|(a_1^*)^\top\big(T_1(a^*,\alpha^*)-T_1(\widehat a,\widehat\alpha)\big)\right|\\
 &\leq
 \sqrt{2K}\|T_2(a^*,\alpha^*)-T_2(\widehat a,\widehat\alpha)\|_F
 +2\|T_1(a^*,\alpha^*)-T_1(\widehat a,\widehat\alpha)\|\\
 &\leq C(K)e_{2K}((a^*,\alpha^*),(\widehat a,\widehat\alpha)),
\end{align*}
where the second inequality follows from $\|a_1^*\|\leq1$. Combining the preceding inequalities yields
\begin{align*}
 \frac{\wmin}{K\amax+1}\max_{j\in[K]}\|\widehat a_j-a_1^*\|^2
 \leq\E_{\widehat\alpha}\|\widehat Q-a_1^*\|^2&\leq\diam(a^*)^2+C(K)e_{2K}((a^*,\alpha^*),(\widehat a,\widehat\alpha))\\
 &\leq C(K)\diam(a^*)^2,
\end{align*}
and consequently, we have
\begin{equation}\label{eq:spatial-fitted-diameter}
    \max_{j\in[K]}\|\widehat a_j-a_1^*\|
 \leq C(K,\Aset)\diam(a^*),
\end{equation}
As a result, by \eqref{eq:spatial-fitted-diameter} and the
triangle inequality, we have
\begin{align}
 W_1(G_{a^*},G_{\widehat a})
 \leq\max_{j,k\in[K]}\|a_j^*-\widehat a_k\|\leq\max_{j\in[K]}\|a_j^*-a_1^*\|
 +\max_{k\in[K]}\|\widehat a_k-a_1^*\|\leq C(K,\Aset)\diam(a^*).
 \label{eq:wasserstein-diameter}
\end{align}
We next establish a lower bound on the diameter of the fitted
topics. Let $u\in\R^V$ be a unit vector parallel to the
difference between two true topics whose distance is
$\diam(a^*)$. By the Dirichlet covariance identity, we have
\begin{align*}
 \operatorname{Var}_{\alpha^*}(u^\top Q^*)
 =\frac{1}{\phi(\alpha^*)+1}
 \sum_{1\leq j<k\leq K}
 w_j(\alpha^*)w_k(\alpha^*)
 |u^\top(a_j^*-a_k^*)|^2\geq\frac{\wmin^2}{K\amax+1}\diam(a^*)^2.
\end{align*}
Moreover, since $\|Q^*\|,\|\widehat Q\|\leq1$,
we obtain that 
\begin{align*}
 \left|\operatorname{Var}_{\alpha^*}(u^\top Q^*)
 -\operatorname{Var}_{\widehat\alpha}(u^\top\widehat Q)\right|
 &\leq
 \|T_2(a^*,\alpha^*)-T_2(\widehat a,\widehat\alpha)\|_F
 +2\|T_1(a^*,\alpha^*)-T_1(\widehat a,\widehat\alpha)\|\\
 &\leq
 2e_{2K}((a^*,\alpha^*),(\widehat a,\widehat\alpha)).
\end{align*}
Consequently, since $\widehat Q$ belongs to the convex hull
of the fitted topics almost surely, we have
\begin{align*}
 \diam(\widehat a)^2
 &\geq\operatorname{Var}_{\widehat\alpha}
 (u^\top\widehat Q)\\
 &\geq\operatorname{Var}_{\alpha^*}(u^\top Q^*)
 -2e_{2K}((a^*,\alpha^*),(\widehat a,\widehat\alpha))\\
 &\geq\left(
 \frac{\wmin^2}{K\amax+1}-2\delta
 \right)\diam(a^*)^2.
\end{align*}
By choosing
$\delta \leq\wmin^2/\{4(K\amax+1)\}$,
we deduce that
\begin{equation}\label{eq:fitted-diameter-lower}
 \diam(\widehat a)
 \geq C(K,\Aset)\diam(a^*).
\end{equation}
Next, we define the normalized topic vectors
\[
 \widetilde a_j^*:=\frac{a_j^*-a_1^*}{\diam(a^*)},
 \widetilde{\widehat a}_j:=\frac{\widehat a_j-a_1^*}{\diam(a^*)},\, \forall \,  j\in[K].
\]
By inequality \eqref{eq:spatial-fitted-diameter}, both normalized topic vectors have norms bounded by a scalar that depends only on $K$ and $\Aset$. By the definitions of $\widetilde a^*$ and $\widetilde{\widehat a}$,
the corresponding Dirichlet mean vectors are
$(Q^*-a_1^*)/\diam(a^*)$ and
$(\widehat Q-a_1^*)/\diam(a^*)$, respectively. Expanding their
tensor powers and noting that the terms involving only $a_1^*$
cancel, we obtain that 
\begin{align*}
 &T_r(\widetilde a^*,\alpha^*)
 -T_r(\widetilde{\widehat a},\widehat\alpha)\\
 &=\diam(a^*)^{-r}
 \left\{
 \E_{\alpha^*}[(Q^*-a_1^*)^{\otimes r}]
 -\E_{\widehat\alpha}[(\widehat Q-a_1^*)^{\otimes r}]
 \right\}\\
 &=\diam(a^*)^{-r}
 \sum_{k=1}^r(-1)^{r-k}\binom{r}{k}
 \operatorname{Sym}\left(
 [T_k(a^*,\alpha^*)-T_k(\widehat a,\widehat\alpha)]
 \otimes(a_1^*)^{\otimes(r-k)}
 \right), \forall \, r \le 2K.
\end{align*}
where $\operatorname{Sym}$ denotes symmetrization over the tensor
indices. Since symmetrization does not increase the Frobenius
norm and the Frobenius norm is multiplicative under tensor
products, we deduce that
\begin{align*}
 \|T_r(\widetilde a^*,\alpha^*)
 -T_r(\widetilde{\widehat a},\widehat\alpha)\|_F
 &\leq\diam(a^*)^{-r}\sum_{k=1}^r\binom{r}{k}
 \|a_1^*\|^{r-k}
 \|T_k(a^*,\alpha^*)-T_k(\widehat a,\widehat\alpha)\|_F\\
 &\leq 2^{2K}\diam(a^*)^{-2K}
 e_{2K}((a^*,\alpha^*),(\widehat a,\widehat\alpha)),
\end{align*}
where the last inequality follows from $\|a_1^*\|\leq1$,
$\binom{r}{k}\leq2^r$, and
$\diam(a^*)^{2K-r}\leq2^{2K-r}$. Moreover, Theorem~\ref{prop:total} gives
\[
 |\phi(\alpha^*)-\phi(\widehat\alpha)|
 \leq C(K,\mathcal{A})\diam(a^*)^{-2K}e_{2K}((a^*,\alpha^*),(\widehat a,\widehat\alpha)).
\]
Applying Lemma~\ref{prop:duality-varying} to the normalized topics therefore yields
\begin{equation}\label{eq:normalized-polynomial-bound}
 \left|\int P\dd(G_{\widetilde a^*,\alpha^*}-G_{\widetilde{\widehat a},\widehat\alpha})\right|
 \leq C\|P\|_{\coef}\diam(a^*)^{-2K}
 e_{2K}((a^*,\alpha^*),(\widehat a,\widehat\alpha))
\end{equation}
for every polynomial $P$ of degree at most $2K-1$ on the joint linear span of the normalized topic vectors. Specifically, for any polynomial of the form
\begin{equation}\label{eq:polynomial-form}
    P(x)=\prod_{i=1}^{2K-1}\ip{v_i}{x-z_i},
\end{equation}
where $v_i \in S$ such that $\|v_i\|= 1$ and $z_i \in \{a_1^*,\ldots,a_K^*, \widehat a_1,\ldots,\widehat a_K\}$, 
we define the rescaled polynomial
\[
 \widetilde P(x)
 :=\diam(a^*)^{-(2K-1)}P(a_1^*+\diam(a^*)x)
 =\prod_{i=1}^{2K-1}
 \ip{v_i}{x-\frac{z_i-a_1^*}{\diam(a^*)}}.
\]
Since the normalized topic vectors are uniformly bounded by
\eqref{eq:spatial-fitted-diameter}, Lemma~\ref{lem:collision-interpolation} implies that
$\|\widetilde P\|_{\coef}\leq C(K,\Aset)$. By the definition of
the normalized topic vectors and inequality \eqref{eq:normalized-polynomial-bound},
we deduce that 
\begin{align*}
 \left|\int P\dd(G_{a^*,\alpha^*}
 -G_{\widehat a,\widehat\alpha})\right|
 &=\diam(a^*)^{2K-1}
 \left|\int\widetilde P\dd(G_{\widetilde a^*,\alpha^*}
 -G_{\widetilde{\widehat a},\widehat\alpha})\right|\\
 &\leq C(K,\Aset)\diam(a^*)^{-1}
 e_{2K}((a^*,\alpha^*),(\widehat a,\widehat\alpha)).
\end{align*}
It follows that 
\begin{equation}\label{eq:scaled-interpolation-bound}
 \diam(a^*)\left|\int P\dd(G_{a^*,\alpha^*}
 -G_{\widehat a,\widehat\alpha})\right|
 \leq C(K,\Aset) e_{2K}((a^*,\alpha^*),(\widehat a,\widehat\alpha)),
\end{equation}
for every polynomial $P$ of the form \eqref{eq:polynomial-form}.

\textbf{Step 2: Topic recovery under a matching condition.}
Suppose that there exist a permutation $\tau \in \mathfrak S_k$ such that for each $a_i^*$, we have $\|a_i^* - \widehat a_{\tau(i)}\| \le \dfrac{\Delta}{4}$. Without loss of generality, we assume that  
\[
 \|\widehat a_j-a_j^*\|\leq\frac{\Delta}{4},
 \forall\, j\in[K].
\]
This 
matching condition ensures that $\widehat a_j\neq a_k^*$ and $\widehat a_j\neq\widehat a_k$ for every
$k\neq j$. If $\widehat a_j \ne a_j^*$, we define the interpolation polynomial
\begin{equation}\label{eq:step2}
    P_j(x):=
 \prod_{k=1}^K
 \ip{\frac{\widehat a_j-a_k^*}
 {\|\widehat a_j-a_k^*\|}}{x-a_k^*}
 \prod_{k\neq j}
 \ip{\frac{\widehat a_j-\widehat a_k}
 {\|\widehat a_j-\widehat a_k\|}}{x-\widehat a_k}.
\end{equation}
By construction, $P_j$ has degree $2K-1$ and satisfies $P_j(a_k^*) = 0,\forall \, k \in [K]$, $P_j(\widehat a_k) = 0,\forall k \ne j$ and  
\[
 P_j(\widehat a_j)
 =\|\widehat a_j-a_j^*\|
 \prod_{k\neq j}\|\widehat a_j-a_k^*\|
 \prod_{k\neq j}\|\widehat a_j-\widehat a_k\|.
\]
Consequently, by the definition of the weighted
topic measures $G_{a,\alpha}$, we have 
\begin{align}
 \left|\int P_j\dd(G_{a^*,\alpha^*}
 -G_{\widehat a,\widehat\alpha})\right|
 &=\left|\sum_{k=1}^K w_k(\alpha^*)P_j(a_k^*)
 -\sum_{k=1}^K w_k(\widehat\alpha)P_j(\widehat a_k)\right|
 \nonumber\\
 &=w_j(\widehat\alpha)\|\widehat a_j-a_j^*\|
 \prod_{k\neq j}\|\widehat a_j-a_k^*\|
 \prod_{k\neq j}\|\widehat a_j-\widehat a_k\|.
 \label{eq:matched-interpolation-product}
\end{align}
Moreover, for every $k\neq j$, the triangle inequality and
the matching condition yield
\begin{align}
 \|\widehat a_j-a_k^*\|
 &\geq\|a_j^*-a_k^*\|-\|\widehat a_j-a_j^*\|
 \geq\frac34\|a_j^*-a_k^*\|,\label{eq:triangle_arbitrary1}\\
 \|\widehat a_j-\widehat a_k\|
 &\geq\|a_j^*-a_k^*\|
 -\|\widehat a_j-a_j^*\|-\|\widehat a_k-a_k^*\|
 \geq\frac12\|a_j^*-a_k^*\|.\label{eq:triangle_arbitrary2}
\end{align}
Furthermore, for every $j \in [K]$, we also have
\begin{align*}
 \diam(a^*)
 =\max_{p,q\in[K]}\|a_p^*-a_q^*\|\leq\max_{p,q\in[K]}
 \left(\|a_p^*-a_j^*\|+\|a_j^*-a_q^*\|\right)\leq2\max_{k\neq j}\|a_j^*-a_k^*\|.
\end{align*}
Hence, at least one of the $K-1$ distance factors
$\|a_j^*-a_k^*\|$, $k\neq j$, is at least
$\diam(a^*)/2$, while every remaining factor is at least $\Delta$. Consequently, we have 
\begin{equation}\label{eq:true-topic-product}
 \prod_{k\neq j}\|a_j^*-a_k^*\|^2
 \geq\frac14\diam(a^*)^2\Delta^{2K-4},
\forall \, j\in[K].
\end{equation}
Combining \eqref{eq:scaled-interpolation-bound},
\eqref{eq:matched-interpolation-product}, \eqref{eq:triangle_arbitrary1}, \eqref{eq:triangle_arbitrary2} and
\eqref{eq:true-topic-product}, we deduce that
\begin{align}\label{eq:81}
 C(K,\Aset) e_{2K}((a^*,\alpha^*),(\widehat a,\widehat\alpha))
 &\geq \diam(a^*)w_j(\widehat\alpha)
 \|\widehat a_j-a_j^*\|
 \prod_{k\neq j}\|\widehat a_j-a_k^*\|
 \prod_{k\neq j}\|\widehat a_j-\widehat a_k\| \nonumber\\
 &\geq\frac{\wmin}{4}\left(\frac38\right)^{K-1}
 \diam(a^*)\|\widehat a_j-a_j^*\|
 \prod_{k\neq j}\|a_j^*-a_k^*\|^2\nonumber\\
 &\geq\frac{\wmin}{4}\left(\frac38\right)^{K-1}
 \diam(a^*)^3\Delta^{2K-4}\|\widehat a_j-a_j^*\|.
\end{align}
The same inequality holds when $\widehat a_j = a_j^*$. 
Under the matching condition, the induced matching is optimal, and hence
$W_1(G_{a^*},G_{\widehat a})=\frac{1}{K}\sum_{j=1}^K
\|\widehat a_j-a_j^*\|$. Combining this identity with \eqref{eq:81}
and summing over $j\in[K]$ yields the desired inverse inequality.

\textbf{Step 3: Topic recovery without a matching condition.} Suppose that the matching condition in Step 2 does not hold.
Since the closed balls of radius $\Delta/4$ centered at the
true topics are pairwise disjoint, the set
\[
 U:=\left\{j\in[K]:
 \min_{i\in[K]}\|a_j^*-\widehat a_i\|
 >\frac{\Delta}{4}\right\}
\]
is nonempty. We show that there exist $j\in U$ and two distinct fitted indices
$i_1,i_2\in[K]$ such that
\begin{equation}\label{eq:two-fitted-distances}
 \|a_j^*-\widehat a_{i_1}\|
 \geq C(K,\Aset)\diam(a^*),
 \qquad
 \|a_j^*-\widehat a_{i_2}\|
 \geq C(K,\Aset)W_1(G_{a^*},G_{\widehat a}).
\end{equation}
By \eqref{eq:fitted-diameter-lower} and the triangle
inequality, for every $j\in U$, we have
\begin{align*}
 \max_{i\in[K]}\|a_j^*-\widehat a_i\|
 \geq\frac12\diam(\widehat a)\geq C(K,\Aset)\diam(a^*).
\end{align*}
It therefore suffices to show that there exists $j\in U$
for which at least two distinct fitted topic vectors $\widehat a_{i_1}$ and $\widehat a_{i_2}$ satisfy
\[
 \|a_j^*-\widehat a_i\|
 \geq C(K,\Aset)W_1(G_{a^*},G_{\widehat a}), \text{ where } \widehat a_i \in \{\widehat a_{i_1}, \widehat a_{i_2}\},
\]
where $C(K,\Aset)\in(0,1/8]$ is sufficiently small.
From inequalities \eqref{eq:wasserstein-diameter} and
\eqref{eq:fitted-diameter-lower}, we may choose
$C(K,\Aset)$ such that
\[
 C(K,\Aset)W_1(G_{a^*},G_{\widehat a})
 \leq\min\left\{
 \frac{\diam(a^*)}{16},
 \frac{\diam(\widehat a)}{4}
 \right\}.
\]
If $K=2$, then $\diam(a^*)=\Delta$. By the definition
of $U$, for every $j\in U$ and $i\in[K]$, we have
\[
 \|a_j^*-\widehat a_i\|
 >\frac{\Delta}{4}
 \geq C(K,\Aset)W_1(G_{a^*},G_{\widehat a}),
\]
which proves \eqref{eq:two-fitted-distances}. Suppose henceforth that $K\geq3$ and, for contradiction,
that for every $j\in U$, at most one fitted topic vector $\widehat a_i$ satisfies
\[
 \|a_j^*-\widehat a_i\|
 \geq C(K,\Aset)W_1(G_{a^*},G_{\widehat a}).
\]
If
$\|a_j^* - \widehat a_i\| \le C(K,\Aset)W_1(G_{a^*},G_{\widehat a}),\forall \, i \in [K]$, 
then the triangle inequality would imply
\[
 \diam(\widehat a)
 <2C(K,\Aset)W_1(G_{a^*},G_{\widehat a})
 \leq\frac12\diam(\widehat a),
\]
which is a contradiction. Consequently, for every $j\in U$,
exactly $K-1$ fitted indices satisfy
\[
 \|a_j^*-\widehat a_i\|
 <C(K,\Aset)W_1(G_{a^*},G_{\widehat a}).
\]
Since $2(K-1)>K$, for any $j,k\in U$, there exists
at least one fitted topics satisfying the above inequality
for both $a_j^*$ and $a_k^*$. Thus, by the triangle
inequality, we have 
\begin{equation}\label{eq:unmatched-topic-distance}
 \|a_j^*-a_k^*\|
 <2C(K,\Aset)W_1(G_{a^*},G_{\widehat a}), \forall \, j \ne k \in U.
\end{equation}
Fix $j_0\in U$ and let $i_0\in[K]$ be the unique
fitted index satisfying
\[
 \|a_{j_0}^*-\widehat a_{i_0}\|
 \geq C(K,\Aset)W_1(G_{a^*},G_{\widehat a}).
\]
For every $j\in[K]\setminus U$, choose a fitted index
$\sigma(j)$ such that
$\|a_j^*-\widehat a_{\sigma(j)}\|\leq\Delta/4$.
The pairwise disjointness of the closed balls of radius
$\Delta/4$ ensures that this assignment $\sigma$ is injective. If $i_0\notin\sigma([K]\setminus U)$, then for every
$j\in[K]\setminus U$, we have
\begin{align*}
 \|a_j^*-a_{j_0}^*\|
 \leq\|a_j^*-\widehat a_{\sigma(j)}\|
 +\|\widehat a_{\sigma(j)}-a_{j_0}^*\|<\frac{\Delta}{4}
 +C(K,\Aset)W_1(G_{a^*},G_{\widehat a}).
\end{align*}
Combining this inequality with
\eqref{eq:unmatched-topic-distance}, we obtain
\begin{align*}
 \diam(a^*)
 \leq2\max_{j\in[K]}\|a_j^*-a_{j_0}^*\|\leq\frac{\Delta}{2}
 +4C(K,\Aset)W_1(G_{a^*},G_{\widehat a})\leq\frac34\diam(a^*),
\end{align*}
which is a contradiction. As a result, $i_0\in\sigma([K]\setminus U)$.
Extend $\sigma$ to a permutation of $[K]$ by assigning
the remaining fitted indices to the true topics in $U$.
Since none of these remaining fitted indices equals $i_0$,
for every $j\in U$, we have
\begin{align*}
 \|a_j^*-\widehat a_{\sigma(j)}\|
 \leq\|a_j^*-a_{j_0}^*\|
 +\|a_{j_0}^*-\widehat a_{\sigma(j)}\|<3C(K,\Aset)W_1(G_{a^*},G_{\widehat a}).
\end{align*}
Consequently, we deduce that 
\begin{align*}
 W_1(G_{a^*},G_{\widehat a})
 \leq\frac1K\sum_{j=1}^K
 \|a_j^*-\widehat a_{\sigma(j)}\|\leq\frac{\Delta}{4}
 +3C(K,\Aset)W_1(G_{a^*},G_{\widehat a}).
\end{align*}
Moreover, by the definition of $U$ and the fact that
there exists a fitted topic at distance less than
$C(K,\Aset)W_1(G_{a^*},G_{\widehat a})$ from $a_{j_0}^*$,
we have $
 \frac{\Delta}{4}
 <C(K,\Aset)W_1(G_{a^*},G_{\widehat a}).$ We deduce that 
\[
 W_1(G_{a^*},G_{\widehat a})
 <4C(K,\Aset)W_1(G_{a^*},G_{\widehat a})
 \leq\frac12W_1(G_{a^*},G_{\widehat a}),
\]
which is again a contradiction. Therefore, it establishes
\eqref{eq:two-fitted-distances}. For the index $j\in U$ obtained in
\eqref{eq:two-fitted-distances}, consider the polynomial
\begin{equation}\label{eq:step3}
 P_j(x):=
 \prod_{k=1}^K
 \ip{\frac{a_j^*-\widehat a_k}
 {\|a_j^*-\widehat a_k\|}}{x-\widehat a_k}
 \prod_{k\neq j}
 \ip{\frac{a_j^*-a_k^*}
 {\|a_j^*-a_k^*\|}}{x-a_k^*}.
\end{equation}
By construction, $P_j$ has degree $2K-1$ and satisfies $P_j(\widehat a_k) = 0,\forall \, k \in [K]$, $P_j(a_k^*) = 0,\forall \, k \ne j$ and  
\[
 P_j(a_j^*)
 =\|a_j^*-\widehat  a_j\|
 \prod_{k\neq j}\|a_j^*-\widehat  a_k\|
 \prod_{k\neq j}\| a_j^*- a_k^*\|.
\]
Similar to step 2, we also have 
\begin{equation}\label{eq:isolating-product}
 \left|\int P_j\dd(G_{a^*,\alpha^*}-G_{\widehat a,\widehat\alpha})\right|
 =w_j(\alpha^*)
 \prod_{k\neq j}\|a_j^*-a_k^*\|
 \prod_{i=1}^K\|a_j^*-\widehat a_i\|.
\end{equation}
By \eqref{eq:true-topic-product}, we have
$
 \prod_{k\neq j}\|a_j^*-a_k^*\|
 \geq\frac12\diam(a^*)\Delta^{K-2}.$
Moreover, by \eqref{eq:two-fitted-distances}, we also have
\begin{align*}
 \prod_{i=1}^K\|a_j^*-\widehat a_i\|
 \geq
 \|a_j^*-\widehat a_{i_1}\|
 \|a_j^*-\widehat a_{i_2}\|
 \left(\frac{\Delta}{4}\right)^{K-2}\geq C(K,\Aset)\diam(a^*)\Delta^{K-2}
 W_1(G_{a^*},G_{\widehat a}).
\end{align*}
Combining these inequalities with
\eqref{eq:scaled-interpolation-bound} and
\eqref{eq:isolating-product}, we obtain that 
\begin{align*}
 C(K,\Aset)
 e_{2K}((a^*,\alpha^*),(\widehat a,\widehat\alpha))
 &\geq\diam(a^*)w_j(\alpha^*)
 \prod_{k\neq j}\|a_j^*-a_k^*\|
 \prod_{i=1}^K\|a_j^*-\widehat a_i\|\\
 &\geq C(K,\Aset)\diam(a^*)^3
 \Delta^{2K-4}W_1(G_{a^*},G_{\widehat a}),
\end{align*}
which establishes the desired inverse inequality in
the absence of the matching condition. The proof is complete.
\end{proof}

\subsection{Proof of Inverse Inequality for Topics under Multi-Cluster Regime}
\label{app:proof-multicluster}

\begin{proof}[Proof of Theorem~\ref{thm:spatial-multicluster}]
Since $\diam(a^*)\geq D_0$, Theorem~\ref{prop:total} gives
\[
 |\phi(\alpha^*)-\phi(\widehat\alpha)|
 \leq C(K,\Aset,D_0)
 e_{2K}((a^*,\alpha^*),(\widehat a,\widehat\alpha)).
\]
Combining this inequality with
Lemma~\ref{prop:duality-varying} yields
\begin{equation}\label{eq:multicluster-polynomial-bound}
 \left|\int P\dd(G_{a^*,\alpha^*}
 -G_{\widehat a,\widehat\alpha})\right|
 \leq C(K,\Aset,D_0)\|P\|_{\coef}
 e_{2K}((a^*,\alpha^*),(\widehat a,\widehat\alpha))
\end{equation}
for every polynomial $P$ of degree at most $2K-1$ on $S$.

Assign each fitted topic to the cluster containing its
nearest true topic, using a fixed rule whenever the nearest
true topic is not unique. Let $J_\ell$ denote the set of
indices of fitted topics assigned to true topics in $I_\ell$.
Then $[K]=J_1\cup\cdots\cup J_L$ is a partition of the fitted
topic indices, allowing some $J_\ell$ to be empty. By construction, for every $j\in I_\ell$ and $i\notin J_\ell$, there exists
$k\notin I_\ell$ such that
$\|\widehat a_i-a_k^*\|\leq\|\widehat a_i-a_j^*\|$.
By the multi-cluster condition and the triangle inequality, we obtain that 
\begin{align*}
 \Delta \le D_0
 \leq\|a_j^*-a_k^*\|\leq\|a_j^*-\widehat a_i\|
 +\|\widehat a_i-a_k^*\|\leq2\|a_j^*-\widehat a_i\|.
\end{align*}
Consequently, we have 
\begin{equation}\label{eq:multicluster-external-distance}
 \|a_j^*-\widehat a_i\|
 \geq\frac{D_0}{2} \ge \dfrac{\Delta}{2},\forall\,  j\in I_\ell,i\notin J_\ell.
\end{equation}

\textbf{Step 1: Unequal cluster cardinalities.}
Suppose that $|J_\ell|\neq|I_\ell|$ for some $\ell\in[L]$.
Since $\sum_{\ell=1}^L|J_\ell|
=\sum_{\ell=1}^L|I_\ell|=K$, there exists a cluster
$I_\ell$ such that $|J_\ell|<|I_\ell|$.
The closed balls of radius $\Delta/4$ centered at the
true topics in $I_\ell$ are pairwise disjoint, and every
fitted topic in any of these balls must be assigned to
$I_\ell$. Combining with inequality \eqref{eq:multicluster-external-distance}, there exists $j\in I_\ell$ such that
$$\|a_j^*-\widehat a_i\|>\Delta/4,\forall \, i \in [K].$$
Consider the polynomial \eqref{eq:step3} constructed in Step 3 of the
proof of Theorem~\ref{thm:spatial-arbitrary}. By
\eqref{eq:isolating-product} and
\eqref{eq:multicluster-polynomial-bound}, we deduce that 
\[
 C(K,\Aset,D_0) e_{2K}((a^*,\alpha^*),(\widehat a,\widehat\alpha))
 \geq w_j(\alpha^*)
 \prod_{k\neq j}\|a_j^*-a_k^*\|
 \prod_{i=1}^K\|a_j^*-\widehat a_i\|.
\]
For $k\in I_\ell\setminus\{j\}$, we have
$\|a_j^*-a_k^*\|\geq\Delta$, whereas for
$k\notin I_\ell$, we have $\|a_j^*-a_k^*\|\geq D_0$.
Moreover, $\|a_j^*-\widehat a_i\|>\Delta/4$ for
$i\in J_\ell$, while
$\|a_j^*-\widehat a_i\|\geq D_0/2$ for
$i\notin J_\ell$ by
\eqref{eq:multicluster-external-distance}.
Consequently, we have
\begin{align*}
 C(K,\Aset,D_0) e_{2K}((a^*,\alpha^*),(\widehat a,\widehat\alpha))
 &\geq \wmin
 \Delta^{|I_\ell|-1}
 D_0^{K-|I_\ell|}
 \left(\frac{\Delta}{4}\right)^{|J_\ell|}
 \left(\frac{D_0}{2}\right)^{K-|J_\ell|}\\
 &\geq C(K,\Aset,D_0)\Delta^{|I_\ell|+|J_\ell|-1}\geq C(K,\Aset,D_0)\Delta^{2q-2},
\end{align*}
where the last inequality follows from
$|J_\ell|<|I_\ell|\leq q$ and $\Delta\leq2$.
Since $W_1(G_{a^*},G_{\widehat a})\leq2$, we obtain
\begin{equation}\label{eq:collision-global}
 \Delta^{2q-2}W_1(G_{a^*},G_{\widehat a})
 \leq C(K,\Aset,D_0) e_{2K}((a^*,\alpha^*),(\widehat a,\widehat\alpha)).
\end{equation}

\textbf{Step 2: Equal cluster cardinalities.}
Suppose that $|J_\ell|=|I_\ell|$ for every $\ell\in[L]$.
After simultaneously relabeling the fitted topics and their
associated Dirichlet parameters, we may assume that
$J_\ell=I_\ell$ for every $\ell\in[L]$.
We consider two cases for each cluster $I_\ell$.

\textbf{Case 2.1.} First, suppose that the fitted topics in $I_\ell$ admit
a matching with the corresponding true topics within
distance $\Delta/4$. After relabeling within this cluster,
we may assume that $\|\widehat a_j-a_j^*\|\leq\Delta/4$
for every $j\in I_\ell$. For each $j\in I_\ell$ such that
$\widehat a_j\neq a_j^*$, consider the interpolation
polynomial \eqref{eq:step2} constructed in Step 2 of the proof of
Theorem~\ref{thm:spatial-arbitrary}. By
\eqref{eq:matched-interpolation-product} and
\eqref{eq:multicluster-polynomial-bound}, we obtain that 
\begin{align*}
 C(K,\Aset)e_{2K}((a^*,\alpha^*),(\widehat a,\widehat\alpha))
 &\geq w_j(\widehat\alpha)
 \|\widehat a_j-a_j^*\|
 \prod_{k\neq j}\|\widehat a_j-a_k^*\|
 \prod_{k\neq j}\|\widehat a_j-\widehat a_k\|.
\end{align*}
For every $k\in I_\ell\setminus\{j\}$, the triangle
inequality gives
\[
 \|\widehat a_j-a_k^*\|\geq\frac{3\Delta}{4},
 \qquad
 \|\widehat a_j-\widehat a_k\|\geq\frac{\Delta}{2}.
\]
For every $k\notin I_\ell$, we have
\begin{align*}
 \|\widehat a_j-a_k^*\|
 &\geq\|a_j^*-a_k^*\|-\frac{\Delta}{4}
 \geq\frac{3D_0}{4},\\
 \|\widehat a_j-\widehat a_k\|
 &\geq\|a_j^*-\widehat a_k\|-\frac{\Delta}{4}\geq\frac{D_0}{2}-\frac{\Delta}{4}
 \geq\frac{D_0}{4},
\end{align*}
where the second inequality in the last line follows from
\eqref{eq:multicluster-external-distance}.
Consequently, we also deduce that 
\begin{align*}
 C(K,\Aset) e_{2K}((a^*,\alpha^*),(\widehat a,\widehat\alpha))
 \geq C(K,\Aset,D_0)\Delta^{2|I_\ell|-2}
 \|\widehat a_j-a_j^*\|\geq C(K,\Aset,D_0)\Delta^{2q-2}\|\widehat a_j-a_j^*\|.
\end{align*}
The inequality holds trivially when $\widehat a_j=a_j^*$.
Summing over $j\in I_\ell$ yields
\begin{equation}\label{eq:cluster-displacement}
 \Delta^{2q-2}\sum_{j\in I_\ell}\|\widehat a_j-a_j^*\|
 \leq C(K,\Aset,D_0) e_{2K}((a^*,\alpha^*),(\widehat a,\widehat\alpha)).
\end{equation}
\textbf{Case 2.2.} Suppose instead that the fitted topics in $I_\ell$ do not
admit a matching within distance $\Delta/4$. Then there exists $j\in I_\ell$
such that $\|a_j^*-\widehat a_i\|>\Delta/4$ for every
$i\in[K]$. Applying the polynomial \eqref{eq:step3} constructed
in Step 3 of the proof of
Theorem~\ref{thm:spatial-arbitrary}, together with
\eqref{eq:multicluster-external-distance}, gives
\begin{align*}
 C(K,\Aset)e_{2K}((a^*,\alpha^*),(\widehat a,\widehat\alpha))
 &\geq w_j(\alpha^*)
 \prod_{k\neq j}\|a_j^*-a_k^*\|
 \prod_{i=1}^K\|a_j^*-\widehat a_i\|\\
 &\geq C(K,\Aset,D_0)
 \prod_{k\in I_\ell\setminus\{j\}}\|a_j^*-a_k^*\|
 \prod_{i\in I_\ell}\|a_j^*-\widehat a_i\|.
\end{align*}
By the triangle inequality, we obtain that 
\begin{align*}
 \max_{i\in I_\ell}\|a_i^*-\widehat a_i\|
 &\leq\max_{i\in I_\ell}\|a_i^*-a_j^*\|
 +\max_{i\in I_\ell}\|a_j^*-\widehat a_i\|\\
 &\leq2\max\left\{
 \max_{i\in I_\ell}\|a_j^*-a_i^*\|,
 \max_{i\in I_\ell}\|a_j^*-\widehat a_i\|
 \right\}.
\end{align*}
Hence, at least one of the $2|I_\ell|-1$ distance factors
in the product $\prod_{k\in I_\ell\setminus\{j\}}\|a_j^*-a_k^*\|
 \prod_{i\in I_\ell}\|a_j^*-\widehat a_i\|$ is at least
$\frac12\max_{i\in I_\ell}\|a_i^*-\widehat a_i\|$,
while every remaining factor is at least
$\Delta/4$. Therefore,
\begin{align*}
 e_{2K}((a^*,\alpha^*),(\widehat a,\widehat\alpha))
 \geq C(K,\Aset,D_0)\left(\frac{\Delta}{4}\right)^{2|I_\ell|-2}
 \max_{i\in I_\ell}\|a_i^*-\widehat a_i\|\geq C(K,\Aset,D_0)\Delta^{2q-2}
 \sum_{i\in I_\ell}\|a_i^*-\widehat a_i\|.
\end{align*}
Consequently, \eqref{eq:cluster-displacement} holds uniformly over all clusters, regardless of the existence of a matching between the true and fitted topics within distance $\Delta/4$. Summing \eqref{eq:cluster-displacement} over $\ell\in[L]$
and using
\[
 W_1(G_{a^*},G_{\widehat a})
 \leq\frac1K\sum_{\ell=1}^L
 \sum_{j\in I_\ell}\|\widehat a_j-a_j^*\|
\]
establishes \eqref{eq:collision-global}, which completes the proof.
\end{proof}

\subsection{Proof of Inverse Inequality for Dirichlet parameter under Arbitrary Regime}
\label{app:proof-dirichlet-arbitrary}

We first establish a polynomial interpolation result for the individual mean topic weights, which will also be used in the proof of Theorem~\ref{thm:dirichlet-multicluster}.

\begin{lemma}[Stability of individual mean topic weights]
\label{lem:matched-weights}
Let $a,b\in(\R^d)^K$ and $\alpha,\beta\in\Aset$ satisfy
$\max_{j\in[K]}\{\|a_j\|,\|b_j\|\}\leq R$.
Suppose that the vectors $a_1,\ldots,a_K$ are pairwise distinct,
with minimum separation $\Delta(a):=\min_{j\ne k}\|a_j-a_k\|$,
and that there exists a permutation $\tau\in\mathfrak S_K$
satisfying
\[
 \max_{j\in[K]}\|b_{\tau(j)}-a_j\|
 \leq\frac{\Delta(a)}{4}.
\]
As a result, for every $j\in[K]$, we have
\begin{equation}\label{eq:matched-weights}
 \Delta(a)\rho_j(a)
 |w_j(\alpha)-w_{\tau(j)}(\beta)|
 \leq C(K,R,\Aset)\left\{
 e_{2K}((a,\alpha),(b,\beta))
 +|\phi(\beta)-\phi(\alpha)|
 \right\},
\end{equation}
where $\rho_j(a):=\prod_{k\ne j}\|a_j-a_k\|^2$.
\end{lemma}

\begin{proof}
Without loss of generality, simultaneously relabel the vectors
in $b$ and their corresponding Dirichlet parameters so that
$\tau$ is the identity permutation. In particular, we assume
\begin{equation}\label{eq:weight-matching}
 \|b_j-a_j\|\leq\frac{\Delta(a)}{4},
 \quad \forall\, j\in[K].
\end{equation}
For every $j\in[K]$, we construct a polynomial $P_j$ of degree
at most $2K-1$ satisfying $P_j(a_j)=P_j(b_j)=1$ and
$P_j(a_k)=P_j(b_k)=0$ for every $k\ne j$.
To this end, consider the polynomial
\[
 H_j(x)=\prod_{k\ne j}
 \frac{\ip{a_j-a_k}{x-a_k}
 \ip{a_j-a_k}{x-b_k}}
 {\|a_j-a_k\|^4}.
\]
By construction, $H_j(a_k)=H_j(b_k)=0$ for every $k\ne j$.
By Lemma~\ref{lem:collision-interpolation}, we deduce that
\[
 \|H_j\|_{\coef}
 \leq C(K,R)\prod_{k\ne j}
 \frac{1}{\|a_j-a_k\|^2}
 =\frac{C(K,R)}{\rho_j(a)}.
\]
To determine such a polynomial $P_j$, we introduce the affine
polynomial $L_j(x)$ such that $P_j(x)\equiv H_j(x)L_j(x)$,
where $L_j(x)=1/H_j(x)$ for $x\in\{a_j,b_j\}$.
Such an affine polynomial is chosen as
\[
 L_j(x)=\frac{1}{H_j(a_j)}
 +\left(\frac{1}{H_j(b_j)}
 -\frac{1}{H_j(a_j)}\right)
 \left\langle\frac{b_j-a_j}
 {\|b_j-a_j\|^2},x-a_j\right\rangle
\]
whenever $a_j\ne b_j$, and set
$L_j(x)\equiv H_j(a_j)^{-1}$ otherwise.
Now, by the triangle inequality, the condition
\eqref{eq:weight-matching} yields
\begin{align}
 \left|\frac{\ip{a_j-a_k}{x-a_k}}
 {\|a_j-a_k\|^2}-1\right|
 &\leq\frac{\|x-a_j\|}{\|a_j-a_k\|}
 \leq\frac14, \label{ine:matching1}\\
 \left|\frac{\ip{a_j-a_k}{x-b_k}}
 {\|a_j-a_k\|^2}-1\right|
 &\leq\frac{\|x-a_j\|+\|b_k-a_k\|}
 {\|a_j-a_k\|}
 \leq\frac12, \label{ine:matching2}
\end{align}
for every $x=a_j+t(b_j-a_j)$, where $t\in[0,1]$.
By both \eqref{ine:matching1} and \eqref{ine:matching2},
we deduce that
$4^{-(K-1)}\leq H_j(x)\leq(9/4)^{K-1}$
for every $x=a_j+t(b_j-a_j)$, where $t\in[0,1]$.
Furthermore, since
$\ip{a_j-a_k}{x-y}\geq\|a_j-a_k\|^2/2$
for $y\in\{a_k,b_k\}$ and $k\ne j$, we also have
\begin{align*}
 \|\nabla H_j(x)\|
 &=\left\|H_j(x)\sum_{k\ne j}\left\{
 \frac{a_j-a_k}{\ip{a_j-a_k}{x-a_k}}
 +\frac{a_j-a_k}{\ip{a_j-a_k}{x-b_k}}
 \right\}\right\|\\
 &\leq |H_j(x)|\cdot\sum_{k\ne j}
 \frac{4}{\|a_j-a_k\|}\\
 &\leq\frac{4(K-1)H_j(x)}{\Delta(a)}.
\end{align*}
It follows that
\begin{align*}
 \left\|\nabla\frac{1}{H_j(x)}\right\|
 =\frac{\|\nabla H_j(x)\|}{H_j(x)^2}
 \leq\frac{4(K-1)}{\Delta(a)H_j(x)}
 \leq\frac{4^K(K-1)}{\Delta(a)}
 =\frac{C(K)}{\Delta(a)}.
\end{align*}
By the mean value theorem, we deduce that
\begin{align*}
 \left|\frac{1}{H_j(b_j)}
 -\frac{1}{H_j(a_j)}\right|
 \leq\frac{C(K)}{\Delta(a)}\|b_j-a_j\|.
\end{align*}
Combining the above result with
Lemma~\ref{lem:collision-interpolation}, whenever $a_j\ne b_j$,
we obtain that
\begin{align*}
 \|L_j\|_{\coef}
 &\leq\frac{1}{H_j(a_j)}
 +\frac{C(K)}{\Delta(a)}
 \left\|
 \left\langle
 \frac{b_j-a_j}{\|b_j-a_j\|},
 x-a_j
 \right\rangle
 \right\|_{\coef}\\
 &\leq4^{K-1}+\frac{C(K,R)}{\Delta(a)}
 \leq\frac{C(K,R)}{\Delta(a)},
\end{align*}
where the last inequality follows from $\Delta(a)\leq2R$.
The same bound holds when $a_j=b_j$, since in this case
$L_j(x)\equiv H_j(a_j)^{-1}$.
Therefore, the polynomial $P_j:=H_jL_j$ satisfies the required
interpolation conditions, has degree at most $2K-1$, and
\[
 \|P_j\|_{\coef}
 \leq\|H_j\|_{\coef}\|L_j\|_{\coef}
 \leq\frac{C(K,R)}{\Delta(a)\rho_j(a)}.
\]
By the polynomial moment duality established in
Lemma~\ref{prop:duality-varying}, we obtain that
\begin{align*}
 |w_j(\alpha)-w_j(\beta)|
 &=\left|\int P_j\dd(G_{a,\alpha}-G_{b,\beta})\right|\\
 &\leq C(K,R,\Aset)\|P_j\|_{\coef}\left\{
 e_{2K}((a,\alpha),(b,\beta))
 +|\phi(\beta)-\phi(\alpha)|
 \right\}\\
 &\leq\frac{C(K,R,\Aset)}{\Delta(a)\rho_j(a)}
 \left\{
 e_{2K}((a,\alpha),(b,\beta))
 +|\phi(\beta)-\phi(\alpha)|
 \right\}.
\end{align*}
Restoring the original indexing establishes
\eqref{eq:matched-weights}.
\end{proof}
\subsubsection{Proof of Theorem~\ref{thm:dirichlet-arbitrary}}
\begin{proof}
Suppose first that $W_1(G_{a^*},G_{\widehat a})>\Delta/(4K)$.
Since $\alpha^*,\widehat\alpha\in\Aset = [\amin, \amax]^K$, 
applying Theorem~\ref{thm:spatial-arbitrary} gives us
\begin{align*}
 \diam(a^*)^3\Delta^{2K-3}
 \|\widehat\alpha^{\tau^*}-\alpha^*\|_1
 &\leq \diam(a^*)^3\Delta^{2K-3}\cdot K(\amax-\amin)\\
 &\leq C(K,\Aset)\diam(a^*)^3\Delta^{2K-4}
 W_1(G_{a^*},G_{\widehat a})\\
 &\leq C(K,\Aset)e_{2K}((a^*,\alpha^*),
 (\widehat a,\widehat\alpha)).
\end{align*}
It remains to consider the case
$W_1(G_{a^*},G_{\widehat a})\leq\Delta/(4K)$. 
Consequently, we have 
\[
 \max_{j\in[K]}\|\widehat a_{\tau^*(j)}-a_j^*\|
 \leq KW_1(G_{a^*},G_{\widehat a})
 \leq\frac{\Delta}{4}.
\]
As in the proof of Theorem~\ref{thm:spatial-arbitrary},
consider the normalized topics
\[
 \widetilde a_j^*=\frac{a_j^*-a_1^*}{\diam(a^*)},
 \qquad
 \widetilde{\widehat a}_j
 =\frac{\widehat a_j-a_1^*}{\diam(a^*)},
 \forall\, j\in[K].
\]
Since $\Delta\leq\diam(a^*)$, we deduce that
$\max\{\max_{1\leq j\leq K}\|\widetilde a_j^*\|,
\max_{1\leq j\leq K}\|\widetilde{\widehat a}_j\|\}
\leq\dfrac{5}{4}$. Furthermore, their moment discrepancy 
satisfies
\[
 e_{2K}((\widetilde a^*,\alpha^*),
 (\widetilde{\widehat a},\widehat\alpha))
 \leq C(K)\diam(a^*)^{-2K}
 e_{2K}((a^*,\alpha^*),(\widehat a,\widehat\alpha)).
\]
Moreover, by Theorem~\ref{prop:total}, we also have
\[
 |\phi(\widehat\alpha)-\phi(\alpha^*)|
 \leq C(K,\Aset)\diam(a^*)^{-2K}
 e_{2K}((a^*,\alpha^*),(\widehat a,\widehat\alpha)).
\]
Applying Lemma~\ref{lem:matched-weights} to the normalized
topic vectors with separation $\Delta/\diam(a^*)$ and radius $R=5/4$
and using
\[
 \rho_j(\widetilde a^*)
 =\diam(a^*)^{-(2K-2)}\rho_j(a^*)
 \geq\frac14
 \left(\frac{\Delta}{\diam(a^*)}\right)^{2K-4},
\]
where the last inequality follows from 
\eqref{eq:true-topic-product}, we obtain that 
\begin{align*}
 \left(\frac{\Delta}{\diam(a^*)}\right)^{2K-3}
 |w_{\tau^*(j)}(\widehat\alpha)-w_j(\alpha^*)|
 &\leq C(K,\Aset)\left\{
 e_{2K}((\widetilde a^*,\alpha^*),
 (\widetilde{\widehat a},\widehat\alpha))
 +|\phi(\widehat\alpha)-\phi(\alpha^*)|\right\}\\
 &\leq C(K,\Aset)\diam(a^*)^{-2K}
 e_{2K}((a^*,\alpha^*),(\widehat a,\widehat\alpha)),
 \forall\,j\in[K].
\end{align*}
Summing over $j\in[K]$ and rearranging yields
\begin{equation}\label{eq:arbitrary-weight-stability}
 \diam(a^*)^3\Delta^{2K-3}
 \|w(\widehat\alpha^{\tau^*})-w(\alpha^*)\|_1
 \leq C(K,\Aset)e_{2K}((a^*,\alpha^*),
 (\widehat a,\widehat\alpha)).
\end{equation}
Since $\alpha=\phi(\alpha)w(\alpha)$ and 
$\|w(\alpha^*)\|_1=1$, we have
\begin{equation}\label{eq:shape-split}
 \|\widehat\alpha^{\tau^*}-\alpha^*\|_1
 \leq\phi(\widehat\alpha)
 \|w(\widehat\alpha^{\tau^*})-w(\alpha^*)\|_1
 +|\phi(\widehat\alpha)-\phi(\alpha^*)|.
\end{equation}
Combining \eqref{eq:arbitrary-weight-stability},
\eqref{eq:shape-split}, and Theorem~\ref{prop:total},
together with $\phi(\widehat\alpha)\leq K\amax$ and
$\diam(a^*)^3\Delta^{2K-3}\leq\diam(a^*)^{2K}$,
we obtain that 
\begin{align*}
 \diam(a^*)^3\Delta^{2K-3}
 \|\widehat\alpha^{\tau^*}-\alpha^*\|_1
 &\leq C(K,\Aset)e_{2K}((a^*,\alpha^*),
 (\widehat a,\widehat\alpha))
 +\diam(a^*)^{2K}|\phi(\widehat\alpha)-\phi(\alpha^*)|\\
 &\leq C(K,\Aset)e_{2K}((a^*,\alpha^*),
 (\widehat a,\widehat\alpha)).
\end{align*}
The proof is complete.
\end{proof}

\subsection{Proof of Inverse Inequality for Dirichlet parameter under Multi-Cluster Regime}
\label{app:proof-dirichlet-multicluster}

\begin{proof}[Proof of Theorem~\ref{thm:dirichlet-multicluster}]
Under the multi-cluster condition with at least two clusters, we have $\diam(a^*)\geq D_0$. Theorem~\ref{prop:total} therefore implies
\begin{equation}\label{eq:cluster-total-stability}
 |\phi(\widehat\alpha)-\phi(\alpha^*)|
 \leq C(K,\Aset,D_0)e_{2K}((a^*,\alpha^*),(\widehat a,\widehat\alpha)).
\end{equation}
Suppose first that $W_1(G_{a^*},G_{\widehat a})\leq\Delta/(4K)$. Then
\[
 \max_{j\in[K]}\|\widehat a_{\tau^*(j)}-a_j^*\|
 \leq KW_1(G_{a^*},G_{\widehat a})
 \leq\frac{\Delta}{4}.
\]
For every $j\in I_\ell$, the multi-cluster condition implies that 
\begin{align*}
 \rho_j(a^*)
 =\prod_{\substack{k\in I_\ell\\k\ne j}}
 \|a_j^*-a_k^*\|^2
 \prod_{k\notin I_\ell}\|a_j^*-a_k^*\|^2\geq\Delta^{2(|I_\ell|-1)}
 D_0^{2(K-|I_\ell|)}\geq C(K,D_0)\Delta^{2q-2},
\end{align*}
where the last inequality follows from $|I_\ell|\leq q$ and $\Delta\leq2$. Consequently, Lemma~\ref{lem:matched-weights} yields
\[
 \Delta^{2q-1}
 |w_{\tau^*(j)}(\widehat\alpha)-w_j(\alpha^*)|
 \leq C(K,\Aset)\Delta\rho_j(a^*)
 |w_{\tau^*(j)}(\widehat\alpha)-w_j(\alpha^*)|
 \leq C(K,\Aset)e_{2K}((a^*,\alpha^*),(\widehat a,\widehat\alpha)).
\]
Summing over $j\in[K]$, we obtain
\begin{equation}\label{eq:multicluster-weight-stability}
 \Delta^{2q-1}
 \|w(\widehat\alpha^{\tau^*})-w(\alpha^*)\|_1
 \leq C(K,\Aset)e_{2K}((a^*,\alpha^*),(\widehat a,\widehat\alpha)).
\end{equation}
Combining \eqref{eq:shape-split}, \eqref{eq:cluster-total-stability}, and \eqref{eq:multicluster-weight-stability}, we deduce that 
\begin{align*}
 \Delta^{2q-1}\|\widehat\alpha^{\tau^*}-\alpha^*\|_1
 &\leq
 \phi(\widehat\alpha)\Delta^{2q-1}
 \|w(\widehat\alpha^{\tau^*})-w(\alpha^*)\|_1
 +\Delta^{2q-1}|\phi(\widehat\alpha)-\phi(\alpha^*)|\\
 & \le \phi(\widehat\alpha)\Delta^{2q-1}
 \|w(\widehat\alpha^{\tau^*})-w(\alpha^*)\|_1
 +2^{2K-1}|\phi(\widehat\alpha)-\phi(\alpha^*)|\\
 &\leq C(K,\Aset,D_0)e_{2K}((a^*,\alpha^*),(\widehat a,\widehat\alpha)),
\end{align*}
where the last inequality follows from $\phi(\widehat\alpha)\leq K\amax$ and $\Delta\leq2$.

Otherwise, suppose that $W_1(G_{a^*},G_{\widehat a})>\Delta/(4K)$. Since $\|\widehat\alpha^{\tau^*}-\alpha^*\|_1\leq K(\amax-\amin)$, we have
\begin{align*}
 \Delta^{2q-1}\|\widehat\alpha^{\tau^*}-\alpha^*\|_1
 &\leq K(\amax-\amin)\Delta^{2q-1}\\
 &\leq4K^2(\amax-\amin)
 \Delta^{2q-2}W_1(G_{a^*},G_{\widehat a})\\
 &\leq C(K,\Aset)e_{2K}((a^*,\alpha^*),(\widehat a,\widehat\alpha)),
\end{align*}
where the last inequality follows from Theorem~\ref{thm:spatial-multicluster}. Combining the two cases establishes
\[
 \Delta^{2q-1}\|\widehat\alpha^{\tau^*}-\alpha^*\|_1
 \leq C(K,\Aset,D_0)e_{2K}((a^*,\alpha^*),(\widehat a,\widehat\alpha)),
\]
which complete the proofs.
\end{proof}

\section{Proofs of Minimax Rates}\label{app:minimax}

This appendix establishes the minimax rates in Theorems~\ref{thm:minimax-arbitrary} and~\ref{thm:minimax-multicluster}. The upper bounds follow from the inverse inequalities in Section~\ref{sec:spatial} and moment estimation. For the lower bounds, we apply Le Cam's two-point method to binary topic configurations constructed through moment-preserving perturbations. Since restricting the topic vectors to the first two coordinates of $\Si_V$ preserves their pairwise distances and the corresponding document distributions, these minimax lower bounds hold for every $V\geq2$.
\subsection{Proof of Theorem~\ref{thm:minimax-arbitrary}}
\label{app:proof-minimax-arbitrary}

\begin{proof}
\textbf{Step 1: Upper bounds.} Let $\{Y_j^{(i)}: i\in[n],\,j\in[m]\}$ denote the observations from $n$ independent documents, each generated under the true model $(a^*,\alpha^*)$. We have 
$\|Q-\mu_{a^*,\alpha^*}\|\leq\diam(a^*)\leq2KD$ almost surely under the true model $(a^*, \alpha^*)$. 
Suppose first that $n\geq2$. Let $n_1=\lfloor n/2\rfloor$
and define
\[
 \widehat c:=\frac{1}{n_1m}
 \sum_{i=1}^{n_1}\sum_{j=1}^mY_j^{(i)}.
\]
For every $r\in[2K]$, define the empirical centered moment
tensor across the remaining $n-n_1$ documents by
\[
 \bar U_r(\widehat c):=\frac{1}{n-n_1}\sum_{i=n_1+1}^n
 U_r^{(i)}(\widehat c),
\]
where $U_r^{(i)}(\widehat c)$ is the empirical centered
moment tensor of order $r$ for the $i$-th document,
as defined in Lemma~\ref{lem:within-variance}
with center $\widehat c$. We consider the estimator
\begin{equation}\label{eq:centered-estimator}
 (\widehat a,\widehat\alpha)
 \in\argmin_{\substack{
 (a,\alpha)\in\Si_V^K\times\Aset\\
 \max_{j\in[K]}\|a_j-\widehat c\|\leq(2K+2)D}}
 \sum_{r=1}^{2K}D^{-r}
 \left\|\bar U_r(\widehat c)-
 \E_{a,\alpha}[(Q-\widehat c)^{\otimes r}]
 \right\|_F,
\end{equation}
where $Q=\sum_{j=1}^K a_j\Pi_j$ with $\Pi\sim\Dir(\alpha)$
under the candidate model $(a,\alpha)$, and the expectation
is evaluated with $\widehat c$ held fixed.
Moreover, conditional independence of the words given $Q$
yields
\[
 \E_{a^*,\alpha^*}\left[
 \left\|\frac1m\sum_{j=1}^mY_j-Q\right\|^2
 \,\middle|\,Q\right]
 =\frac{1-\|Q\|^2}{m}\leq\frac1m.
\]
Since different documents are independent and $\E_{a^*,\alpha^*}[Y_j^{(i)}]=\mu_{a^*,\alpha^*}$, we deduce that 
\begin{align*}
 \E_{a^*,\alpha^*}
 \|\widehat c-\mu_{a^*,\alpha^*}\|^2
 &=
 \frac{1}{n_1^2}\sum_{i=1}^{n_1}
 \E_{a^*,\alpha^*}\left\|
 \frac1m\sum_{j=1}^mY_j^{(i)}
 -\mu_{a^*,\alpha^*}\right\|^2\\
 &=
 \frac1{n_1}\E_{a^*,\alpha^*}\left\|
 \frac1m\sum_{j=1}^mY_j-\mu_{a^*,\alpha^*}
 \right\|^2.
\end{align*}
Since $\E_{a^*,\alpha^*}[Y_j\mid Q]=Q$,
the conditional variance decomposition yields
\begin{align*}
 \E_{a^*,\alpha^*}\left\|
 \frac1m\sum_{j=1}^mY_j-\mu_{a^*,\alpha^*}
 \right\|^2
 &=
 \E_{a^*,\alpha^*}\left[
 \E_{a^*,\alpha^*}\left[
 \left\|\frac1m\sum_{j=1}^mY_j-Q\right\|^2
 \mid Q\right]\right]
 +\E_{a^*,\alpha^*}\|Q-\mu_{a^*,\alpha^*}\|^2\\
 &=
 \frac1m\E_{a^*,\alpha^*}[1-\|Q\|^2]
 +\E_{a^*,\alpha^*}\|Q-\mu_{a^*,\alpha^*}\|^2\\
 &\leq m^{-1}+\diam(a^*)^2
 \leq m^{-1}+4K^2D^2.
\end{align*}
Consequently, we obtain that 
\[
 \E_{a^*,\alpha^*}
 \|\widehat c-\mu_{a^*,\alpha^*}\|^2
 \leq\frac{4K^2D^2+m^{-1}}{n_1}
 \leq\frac{C(K)(D^2+m^{-1})}{n}.
\]
As a result, the event
$\mathcal G:=\{\|\widehat c-\mu_{a^*,\alpha^*}\|
\leq2D\}$ satisfies
\[
 \PP_{a^*,\alpha^*}(\mathcal G^c)
 \leq\frac{C(K)}{n}\left(1+\frac1{mD^2}\right).
\]
On the event $\mathcal G$, 
the triangle inequality yields
\[
 \max_{j\in[K]}\|a_j^*-\widehat c\|
 \leq\diam(a^*)+
 \|\mu_{a^*,\alpha^*}-\widehat c\|
 \leq(2K+2)D.
\]
Consequently, the true parameter $(a^*,\alpha^*)$
satisfies the constraint in \eqref{eq:centered-estimator}. Since $\widehat c$ is independent of the remaining
$n-n_1$ documents, Lemma~\ref{lem:within-variance}
yields
\[
 \E_{a^*,\alpha^*}
 [U_r^{(i)}(\widehat c)\mid\widehat c]
 =\E_{a^*,\alpha^*}[(Q-\widehat c)^{\otimes r}],
\]
where the expectation on the right-hand side is evaluated
with $\widehat c$ held fixed. Moreover, the tensors
$\{U_r^{(i)}(\widehat c)\}_{i=n_1+1}^n$ are independent
conditional on $\widehat c$. Since
$\|Q-\widehat c\|\leq(2K+2)D$ almost surely on $\mathcal G$, Lemma~\ref{lem:within-variance} gives
\begin{align*}
 &\E_{a^*,\alpha^*}\left[
 \left\|\bar U_r(\widehat c)-
 \E_{a^*,\alpha^*}[(Q-\widehat c)^{\otimes r}]
 \right\|_F^2
 \,\middle|\,\widehat c\right]\\
 &=
 \frac{1}{(n-n_1)^2}\sum_{i=n_1+1}^n
 \E_{a^*,\alpha^*}\left[
 \left\|U_r^{(i)}(\widehat c)-
 \E_{a^*,\alpha^*}[(Q-\widehat c)^{\otimes r}]
 \right\|_F^2
 \,\middle|\,\widehat c\right]\\
 &\leq
 \frac{C(r)}{n-n_1}
 \left((2K+2)^2D^2+m^{-1}\right)^r\\
 &\leq\frac{C(K)}{n}(D^2+m^{-1})^r,
\end{align*}
where the last inequality follows from $r\leq2K$
and $n-n_1\geq n/2$. Consequently, by the Cauchy--Schwarz
inequality, we deduce that, on $\mathcal G$, we have 
\[
 \E_{a^*,\alpha^*}\left[
 \left\|\bar U_r(\widehat c)-
 \E_{a^*,\alpha^*}[(Q-\widehat c)^{\otimes r}]
 \right\|_F
 \,\middle|\,\widehat c\right]
 \leq\frac{C(K)(D^2+m^{-1})^{r/2}}{\sqrt n},
 \forall \,  r\in[2K].
\]
 Since $(a^*,\alpha^*)$ satisfies the constraint in
\eqref{eq:centered-estimator} on $\mathcal G$, the
minimizing property of $(\widehat a,\widehat\alpha)$ yields
\[
 \sum_{r=1}^{2K}D^{-r}
 \left\|\bar U_r(\widehat c)-
 \E_{\widehat a,\widehat\alpha}
 [(Q-\widehat c)^{\otimes r}]\right\|_F
 \leq
 \sum_{r=1}^{2K}D^{-r}
 \left\|\bar U_r(\widehat c)-
 \E_{a^*,\alpha^*}[(Q-\widehat c)^{\otimes r}]
 \right\|_F.
\]
Consequently, by the triangle inequality, we obtain
\begin{align*}
 &\sum_{r=1}^{2K}D^{-r}
 \left\|
 \E_{\widehat a,\widehat\alpha}
 [(Q-\widehat c)^{\otimes r}]
 -\E_{a^*,\alpha^*}
 [(Q-\widehat c)^{\otimes r}]
 \right\|_F\\
 &\quad\leq
 \sum_{r=1}^{2K}D^{-r}
 \left\|
 \E_{\widehat a,\widehat\alpha}
 [(Q-\widehat c)^{\otimes r}]-\bar U_r(\widehat c)
 \right\|_F
 +\sum_{r=1}^{2K}D^{-r}
 \left\|
 \bar U_r(\widehat c)-\E_{a^*,\alpha^*}
 [(Q-\widehat c)^{\otimes r}]
 \right\|_F\\
 &\quad\leq
 2\sum_{r=1}^{2K}D^{-r}
 \left\|\bar U_r(\widehat c)-
 \E_{a^*,\alpha^*}[(Q-\widehat c)^{\otimes r}]
 \right\|_F.
\end{align*}
Since $\mathcal G$ is measurable with respect to
$\sigma(\widehat c)$, taking expectations and applying
the law of total expectation yields
\begin{align*}
 &\E_{a^*,\alpha^*}\left[
 \ind_{\mathcal G}
 \sum_{r=1}^{2K}D^{-r}
 \left\|
 \E_{\widehat a,\widehat\alpha}
 [(Q-\widehat c)^{\otimes r}]
 -\E_{a^*,\alpha^*}
 [(Q-\widehat c)^{\otimes r}]
 \right\|_F\right]\\
 &\qquad\leq
 \frac{C(K)}{\sqrt n}
 \sum_{r=1}^{2K}
 \left(1+\frac1{mD^2}\right)^{r/2}
 \leq\frac{C(K)(D^2+m^{-1})^K}{\sqrt n\,D^{2K}}.
\end{align*}
Applying Lemma~\ref{lem:scale-free} with center
$\widehat c$, scale $D$, and $R_0=2K+2$, together with
$\diam(a^*)\geq D$ and $\Delta(a^*)\geq\delta$,
we obtain that 
\begin{align*}
 \E_{a^*,\alpha^*}\left[
 W_1(G_{a^*},G_{\widehat a})\ind_{\mathcal G}
 \right]
 &\leq C(K,\Aset)D\left(\frac D\delta\right)^{2K-4}
 \frac{(D^2+m^{-1})^K}{\sqrt n\,D^{2K}}=\frac{C(K,\Aset)(D^2+m^{-1})^K}
 {\sqrt n\,D^3\delta^{2K-4}},\\
 \E_{a^*,\alpha^*}\left[
 \|\widehat\alpha-\alpha^*\|_{\mathfrak S}
 \ind_{\mathcal G}\right]
 &\leq C(K,\Aset)\left(\frac D\delta\right)^{2K-3}
 \frac{(D^2+m^{-1})^K}{\sqrt n\,D^{2K}}=\frac{C(K,\Aset)(D^2+m^{-1})^K}
 {\sqrt n\,D^3\delta^{2K-3}}.
\end{align*}
It remains to control the estimation errors on $\mathcal G^c$.
By the constraint of estimators in \eqref{eq:centered-estimator} and
$\max_{j\in[K]}\|a_j^*-\mu_{a^*,\alpha^*}\|\leq2KD$,
we have
\begin{align*}
 W_1(G_{a^*},G_{\widehat a})
 &\leq\frac1K\sum_{j=1}^K\|\widehat a_j-a_j^*\|\\
 &\leq\frac1K\sum_{j=1}^K
 \left(
 \|\widehat a_j-\widehat c\|
 +\|\widehat c-\mu_{a^*,\alpha^*}\|
 +\|\mu_{a^*,\alpha^*}-a_j^*\|
 \right)\\
 &\leq(2K+2)D+\|\widehat c-\mu_{a^*,\alpha^*}\|
 +\diam(a^*)\\
 &\leq(4K+2)D+\|\widehat c-\mu_{a^*,\alpha^*}\|.
\end{align*}
Consequently, we obtain that 
\begin{align*}
 \E_{a^*,\alpha^*}\left[
 W_1(G_{a^*},G_{\widehat a})\ind_{\mathcal G^c}\right]
 &\leq
 (4K+2)D\PP_{a^*,\alpha^*}(\mathcal G^c)
 +\frac{\E_{a^*,\alpha^*}
 \|\widehat c-\mu_{a^*,\alpha^*}\|^2}{2D}\\
 &\leq\frac{C(K,\Aset)D}{n}\left(1+\frac1{mD^2}\right)
 \leq\frac{C(K,\Aset)(D^2+m^{-1})^K}
 {\sqrt n\,D^3\delta^{2K-4}}.
\end{align*}
Similarly, by the compactness of $\Aset$, we also obtain that 
\[
 \E_{a^*,\alpha^*}\left[
 \|\widehat\alpha-\alpha^*\|_{\mathfrak S}
 \ind_{\mathcal G^c}\right]
 \leq\frac{C(K,\Aset)}{n}\left(1+\frac1{mD^2}\right)
 \leq\frac{C(K,\Aset)(D^2+m^{-1})^K}
 {\sqrt n\,D^3\delta^{2K-3}}.
\]
For $n=1$, define $\widehat c=m^{-1}\sum_{j=1}^mY_j$
and select any parameter $(\widehat a,\widehat\alpha)$
satisfying the constraint in \eqref{eq:centered-estimator}.
By the preceding bound on $W_1(G_{a^*},G_{\widehat a})$
and the Cauchy--Schwarz inequality, we obtain that 
\begin{align*}
 \E_{a^*,\alpha^*}W_1(G_{a^*},G_{\widehat a})
 &\leq(4K+2)D+
 \left(\E_{a^*,\alpha^*}
 \|\widehat c-\mu_{a^*,\alpha^*}\|^2\right)^{1/2}\\
 &\leq C(K,\Aset)(D^2+m^{-1})^{1/2}\\
 &\leq\frac{C(K,\Aset)(D^2+m^{-1})^K}
 {D^3\delta^{2K-4}},
\end{align*}
where the last inequality follows from $\delta\leq D$.
Moreover, by the compactness of $\Aset$ and
$(D^2+m^{-1})^K\geq D^3\delta^{2K-3}$, we have
\[
 \E_{a^*,\alpha^*}
 \|\widehat\alpha-\alpha^*\|_{\mathfrak S}
 \leq C(K,\Aset)
 \leq\frac{C(K,\Aset)(D^2+m^{-1})^K}
 {D^3\delta^{2K-3}}.
\]
Finally, since $W_1(G_{a^*},G_{\widehat a})\leq\sqrt2$
and the Dirichlet parameter loss $\|\cdot\|_{\mathfrak S}$ is bounded
over $\Aset$, the preceding inequalities establish
\eqref{eq:arb-upper} for every $n\geq1$.

\textbf{Step 2: Construction of moment-preserving perturbations.}
To establish the lower bounds, consider binary topic vectors with
$a_j(t)=(1/2+Dz_j(t),1/2-Dz_j(t))$ for $j\in[K]$.
Fix a sufficiently large constant $\kappa>1$ and an
interior parameter $\alpha(0)\in\Aset$ with pairwise
distinct coordinates. When $D\geq\kappa\delta$, initialize
\[
 z_j(0)=2(j-1)\frac{\delta}{D},\quad j\in[K-1],
 \qquad z_K(0)=1.
\]
For sufficiently large $\kappa$, applying
Lemma~\ref{lem:two-scale-path} with $\varepsilon=\delta/D$
yields a perturbation path $(z(t),\alpha(t))$ defined for
$|t|\leq c_2(\delta/D)^{2K-3}$, along which
\[
 \phi(\alpha(t))=\phi(\alpha(0))+t,\qquad
 \E_{\alpha(t)}[Z_t^r]=\E_{\alpha(0)}[Z_0^r],
 \forall \, r\in[2K-1].
\]
Moreover, the parameter displacement bounds in
Lemma~\ref{lem:two-scale-path} imply that
\begin{align*}
 W_1(G_{a(t)},G_{a(0)})
 &=\frac{\sqrt{2}D}{K}
 \sum_{j=1}^K|z_j(t)-z_j(0)|
 \asymp\frac{D^{2K-3}}{\delta^{2K-4}}|t|,\\
 \min_{\tau\in\mathfrak S_K}
 \|\alpha(t)^\tau-\alpha(0)\|_1
 &\asymp\frac{D^{2K-3}}{\delta^{2K-3}}|t|.
\end{align*} 
When $\delta\leq D<\kappa\delta$, initialize
$z_j(0)=j-1$ for every $j\in[K]$. By
Lemmas~\ref{lem:moment-preserving-path} and
\ref{lem:path-props}, there exists a perturbation path
preserving the moments through order $2K-1$ and satisfying
\[
 \|z(t)-z(0)\|\asymp|t|,\qquad
 \min_{\tau\in\mathfrak S_K}
 \|\alpha(t)^\tau-\alpha(0)\|_1\asymp|t|.
\]
Since $1\leq D/\delta<\kappa$, we obtain that 
\begin{align*}
 W_1(G_{a(t)},G_{a(0)})
 &\asymp D|t|
 \asymp\frac{D^{2K-3}}{\delta^{2K-4}}|t|,\\
 \min_{\tau\in\mathfrak S_K}
 \|\alpha(t)^\tau-\alpha(0)\|_1
 &\asymp\frac{D^{2K-3}}{\delta^{2K-3}}|t|.
\end{align*}
By the displacement bounds established above, for
sufficiently small $c_2>0$, we have
\[
 \max_{j\in[K]}|z_j(t)-z_j(0)|
 \leq\frac{\delta}{8D},
 \text{ where }|t|\leq c_2\left(\frac{\delta}{D}\right)^{2K-3}.
\]
Combining this inequality with the initial separation
$\min_{i\neq j}|z_i(0)-z_j(0)|\geq\delta/D$ yields
\begin{align*}
 \Delta(a(t))
 &=\sqrt{2}D\min_{i\neq j}|z_i(t)-z_j(t)|\\
 &\geq\sqrt{2}D\min_{i\neq j}
 \left\{|z_i(0)-z_j(0)|
 -|z_i(t)-z_i(0)|-|z_j(t)-z_j(0)|\right\}\\
 &\geq\sqrt{2}D\left(\frac{\delta}{D}
 -\frac{\delta}{4D}\right)
 =\frac{3\sqrt{2}}{4}\delta\geq\delta.
\end{align*}
Similarly, since
$1\leq z_K(0)-z_1(0)\leq K-1$, we have
\[
 D\leq\frac{3\sqrt{2}}4D
 \leq\diam(a(t))
 \leq\sqrt{2}D\left(K-1+\frac14\right)
 \leq2KD.
\]
Choosing $\bar D>0$ sufficiently small ensures that
$a_j(t)\in\Si_V$ for every $j\in[K]$. We obtain that 
\[
 (a(t),\alpha(t))\in\Theta_{\mathrm{arb}}(\delta,D),
 \text{ where } |t|\leq c_2\left(\frac{\delta}{D}\right)^{2K-3},\forall \,  0<\delta\leq D\leq\bar D.
\]
Since $Q_1=1/2+D\sum_{j=1}^K\Pi_jz_j(t)$ under
$(a(t),\alpha(t))$, the moment-preserving property yields
\begin{equation}\label{eq:arb-moment-matching}
 \E_{a(t),\alpha(t)}[Q_1^r]
 =\E_{a(0),\alpha(0)}[Q_1^r],
 \forall \,  r\in[2K-1].
\end{equation}
Let $p:=\E_{a(0),\alpha(0)}[Q_1]$. Applying
Remark~\ref{remark:1} to the centered points
$z_j(t)-(p-1/2)/D$ gives
\begin{equation}\label{eq:arb-moment-difference}
 \begin{aligned}
 &\left|
 \E_{a(t),\alpha(t)}
 \left[\left(\frac{Q_1-p}{D}\right)^r\right]
 -
 \E_{a(0),\alpha(0)}
 \left[\left(\frac{Q_1-p}{D}\right)^r\right]
 \right|
 \leq C|t|(r+1)R_1^r,
 \forall \, r\geq2K,
 \end{aligned}
\end{equation}
where $C,R_1>0$ depend only on $K$ and $\Aset$. Since the ordering of the scalar points is preserved,
the identity permutation attains the Wasserstein matching
distance. Furthermore, the pairwise distinctness of
$\alpha_j(0)$ ensures that$\|\alpha(t)-\alpha(0)\|_{\mathfrak S}
=\|\alpha(t)-\alpha(0)\|_1$.
Consequently, the displacement bounds in
Lemmas~\ref{lem:two-scale-path} and \ref{lem:path-props},
together with $D/\delta<\kappa$, yield
\begin{equation}\label{eq:arb-path-separation}
 \begin{aligned}
 W_1(G_{a(t)},G_{a(0)})
 &\geq cD|t|\left(\frac D\delta\right)^{2K-4},\\
 \|\alpha(t)-\alpha(0)\|_{\mathfrak S}
 &\geq c|t|\left(\frac D\delta\right)^{2K-3}.
 \end{aligned}
\end{equation}

\textbf{Step 3: Lower bounds when $mD^2\leq C_1$.}
By \eqref{eq:arb-moment-matching},
\eqref{eq:arb-moment-difference}, and
Lemma~\ref{lem:binary-channel} with moment order $2K$
and scale $D$, we obtain that 
\[
 \chi^2\left(
 P^{(m)}_{a(t),\alpha(t)},
 P^{(m)}_{a(0),\alpha(0)}
 \right)
 \leq Ct^2(mD^2)^{2K}.
\]
Choose
$
 t=c_3\min\left\{
 \left(\frac{\delta}{D}\right)^{2K-3},
 \frac{1}{\sqrt n(mD^2)^K}
 \right\},
$
where $c_3>0$ is sufficiently small such that
$(a(t),\alpha(t))\in\Theta_{\mathrm{arb}}(\delta,D)$.
By the preceding chi-square divergence bound and the
independence of the $n$ documents, we obtain
\begin{align*}
 \chi^2\left(
 (p_{a(t),\alpha(t)}^{(m)})^{\otimes n},
 (p_{a(0),\alpha(0)}^{(m)})^{\otimes n}
 \right)
 &=
 \left[1+\chi^2\left(
 p_{a(t),\alpha(t)}^{(m)},
 p_{a(0),\alpha(0)}^{(m)}
 \right)\right]^{n}-1\\
 &\leq\exp\left\{Cnt^2(mD^2)^{2K}\right\}-1
 \leq\exp(Cc_3^2)-1.
\end{align*}
Choosing $c_3>0$ sufficiently small yields
\[
 \mathrm{TV}\left(
 (p_{a(t),\alpha(t)}^{(m)})^{\otimes n},
 (p_{a(0),\alpha(0)}^{(m)})^{\otimes n}
 \right) \le \dfrac{1}{2}\sqrt{\chi^2\left(
 (p_{a(t),\alpha(t)}^{(m)})^{\otimes n},
 (p_{a(0),\alpha(0)}^{(m)})^{\otimes n}
 \right)}\leq\frac12.
\]
Consequently, Le Cam's two-point method and
\eqref{eq:arb-path-separation} yield
\begin{align*}
 \Risk_{n,m}(\Theta_{\mathrm{arb}}(\delta,D),W_1)
 &\geq\frac18 W_1(G_{a(t)},G_{a(0)})\\
 &\geq c\frac{D^{2K-3}}{\delta^{2K-4}}|t|\\
 &\geq c\frac{D^{2K-3}}{\delta^{2K-4}}
 \min\left\{
 \left(\frac{\delta}{D}\right)^{2K-3},
 \frac{1}{\sqrt n(mD^2)^K}
 \right\}\\
 &=c\min\left\{
 \delta,\frac{m^{-K}}{\sqrt n\,D^3\delta^{2K-4}}
 \right\}.
\end{align*}
Similarly, for the Dirichlet parameter loss, we obtain
\begin{align*}
 \Risk_{n,m}(\Theta_{\mathrm{arb}}(\delta,D),
 \|\cdot\|_{\mathfrak S})
 &\geq\frac18
 \|\alpha(t)-\alpha(0)\|_{\mathfrak S}\\
 &\geq c\frac{D^{2K-3}}{\delta^{2K-3}}|t|\\
 &\geq c\frac{D^{2K-3}}{\delta^{2K-3}}
 \min\left\{
 \left(\frac{\delta}{D}\right)^{2K-3},
 \frac{1}{\sqrt n(mD^2)^K}
 \right\}\\
 &=c\min\left\{
 1,\frac{m^{-K}}{\sqrt n\,D^3\delta^{2K-3}}
 \right\}.
\end{align*}
Since $(D^2+m^{-1})^K\asymp m^{-K}$ when
$mD^2\leq C_1$, these inequalities establish
\eqref{eq:arb-lower} in this regime.

\textbf{Step 4: Lower bounds when $mD^2>C_1$ and $\amax>4K-6$.}
Let $d:=D+(K-2)\delta$ and consider the binary topic
configuration
\[
 a_j(t)=\left(\frac12+\delta z_j(t),
 \frac12-\delta z_j(t)\right),\forall\, j<K,
 \qquad
 a_K=\left(\frac12+d,\frac12-d\right),
\]
where $z_j(0)=j-1$ for $j<K$. Choose an interior
Dirichlet parameter $\alpha(0)\in\Aset$ with pairwise
distinct coordinates and $\alpha_K(0)>4K-6$.
We fix $\alpha_K(t)=\alpha_K(0)$ and
$\alpha_L:=\sum_{j=1}^{K-1}\alpha_j(t)$.
Applying Lemma~\ref{lem:moment-curve} to the points
$z_j(0)$ and weights $\alpha_j(0)/\alpha_L$, for any $j<K$,
yields a smooth perturbation path satisfying
\[
 \sum_{j=1}^{K-1}\alpha_j(t)z_j(t)^r
 =\sum_{j=1}^{K-1}\alpha_j(0)z_j(0)^r,
 \forall\,r\in[2K-4].
\]
Since the perturbation path is continuous and
$\alpha(0)\in\operatorname{int}(\Aset)$, for sufficiently
small $|t|$, we have
\[
 \max_{j<K}|z_j(t)-(j-1)|\leq\frac18,
 \qquad \alpha(t)\in\Aset.
\]
Consequently, for every $1\leq i<j<K$, we obtain
\begin{align*}
 \|a_i(t)-a_j(t)\|
 &=\sqrt2\delta|z_i(t)-z_j(t)|\geq\sqrt2\delta\left(j-i-\frac14\right)
 \geq\frac{3\sqrt2}{4}\delta\geq\delta,\\
 \min_{j<K}\|a_K-a_j(t)\|
 &=\sqrt2\{d-\delta z_{K-1}(t)\}\geq\sqrt2\left(D-\frac{\delta}{8}\right)
 \geq\frac{7\sqrt2}{8}\delta\geq\delta.
\end{align*}
Hence, $\Delta(a(t))\geq\delta$. Moreover, since
$|z_1(t)|\leq1/8$, $K\geq3$, and $\delta\leq D$,
we have
\begin{align*}
 D\leq\sqrt2\left(d-\frac{\delta}{8}\right)
 \leq\diam(a(t))
 =\sqrt2[d-\delta z_1(t)]\leq\sqrt2\left(d+\frac{\delta}{8}\right)
 \leq2KD.
\end{align*}
Finally, choosing $\bar D\leq1/(4K)$ ensures that
$a_j(t)\in\Si_2$ for every $j\in[K]$ and
$0<\delta\leq D\leq\bar D$. Therefore,
$(a(t),\alpha(t))\in\Theta_{\mathrm{arb}}(\delta,D)$. By Dirichlet aggregation, under $(a(t),\alpha(t))$, we have 
\[
 Q_1=\frac12+\delta TZ_t+d(1-T), \text{ where }
 T=\sum_{j=1}^{K-1}\Pi_j
 \sim\mathrm{Beta}(\alpha_L,\alpha_K(0)),
\]
where $Z_t=\sum_{j=1}^{K-1}(\Pi_j/T)z_j(t)$
is independent of $T$. Since $\alpha_L$ remains fixed,
Lemma~\ref{lem:dirichlet-transform} implies
\[
 \E_{\alpha(t)}[Z_t^r]=\E_{\alpha(0)}[Z_0^r],
 \forall\, r\in[2K-4].
\]
Moreover, since $d=D+(K-2)\delta$ and
$\max_{j<K}|z_j(t)-(j-1)|\leq1/8$, we obtain
\[
 \frac{\delta}{d}\max_{j<K}z_j(t)
 \leq\frac{\delta(K-2+1/8)}{d}
 =1-\frac{D-\delta/8}{d}
 \leq1-\frac{7}{8(K-1)}.
\]
Since $\alpha_K>4K-6$ and the moments of $Z_t$ and
$Z_0$ coincide through order $2K-4$, the conditions
of Lemma~\ref{lem:beta-smoothing} are satisfied with
$\varepsilon=\delta/d$ and $s=2K-3$.
Let $\PP_{Q_1(t)}$ denote the distribution of the latent
success probability under $(a(t),\alpha(t))$.
By the invariance of the Hellinger distance under
invertible affine transformations and
Lemma~\ref{lem:beta-smoothing}, we have
\begin{align*}
 h^2\left(\PP_{Q_1(t)},\PP_{Q_1(0)}\right)
 &\leq C\left(\frac{\delta}{d}\right)^{4K-6}
 \left(
 \max_{j<K}|z_j(t)-z_j(0)|^2
 +\|\alpha(t)-\alpha(0)\|_1^2
 \right)\\
 &\leq Ct^2\left(\frac{\delta}{d}\right)^{4K-6},
\end{align*}
where the last inequality follows from the parameter
displacement bounds in Lemma~\ref{lem:moment-curve}
and the fixed aggregate concentration $\alpha_L$. Since the conditional distribution of a document given
$Q_1$ is identical under both models, the data-processing
inequality for the Hellinger distance yields
\begin{align*}
 h^2\left(P^{(m)}_{a(t),\alpha(t)},
 P^{(m)}_{a(0),\alpha(0)}\right)
 \leq h^2\left(\PP_{Q_1(t)},\PP_{Q_1(0)}\right)\leq Ct^2\left(\frac{\delta}{d}\right)^{4K-6}\leq Ct^2\left(\frac{\delta}{D}\right)^{4K-6}, \forall\,  m\geq1,
\end{align*}
where the last inequality follows from $d\geq D$.
Furthermore, by Lemma~\ref{lem:moment-curve} and the
preservation of the initial parameter ordering, we have 
\[
 W_1(G_{a(t)},G_{a(0)})\geq c\delta|t|,
 \qquad
 \|\alpha(t)-\alpha(0)\|_{\mathfrak S}\geq c|t|.
\]
Choosing
$
 t=c\min\left\{1,\frac1{\sqrt n}
 \left(\frac D\delta\right)^{2K-3}\right\}
$
with sufficiently small $c>0$ and applying Le Cam's
two-point method similar as in Step 3, we obtain that 
\begin{equation}\label{eq:arb-long-document-lower}
 \begin{aligned}
 \Risk_{n,m}(\Theta_{\mathrm{arb}}(\delta,D),W_1)
 &\geq c\min\left\{\delta,\frac D{\sqrt n}
 \left(\frac D\delta\right)^{2K-4}\right\},\\
 \Risk_{n,m}(\Theta_{\mathrm{arb}}(\delta,D),
 \|\cdot\|_{\mathfrak S})
 &\geq c\min\left\{1,\frac1{\sqrt n}
 \left(\frac D\delta\right)^{2K-3}\right\}.
 \end{aligned}
\end{equation}
Since $(D^2+m^{-1})^K\asymp D^{2K}$ when
$mD^2>C_1$, these inequalities establish
\eqref{eq:arb-lower} in this regime.
\end{proof}
\subsection{Proof of Theorem~\ref{thm:minimax-multicluster}}
\label{app:proof-minimax-multicluster}

\begin{proof}
\textbf{Step 1: Upper bounds.}
Let $(a^*,\alpha^*)\in\Theta_{\mathrm{mc}}(\delta)$.
Since $m\geq2K$, we define the moment estimator as follows
\[
 (\widehat a,\widehat\alpha)
 \in\argmin_{(a,\alpha)\in\Si_V^K\times\Aset}
 \sum_{r=1}^{2K}
 \left\|\frac1n\sum_{i=1}^n
 Y_1^{(i)}\otimes\cdots\otimes Y_r^{(i)}
 -T_r(a,\alpha)\right\|_F.
\]
For every $r\in[2K]$, since the documents are independent
and $\|Y_1^{(i)}\otimes\cdots\otimes Y_r^{(i)}\|_F=1$,
we have
\begin{align*}
 &\E_{a^*,\alpha^*}\left\|
 \frac1n\sum_{i=1}^n
 Y_1^{(i)}\otimes\cdots\otimes Y_r^{(i)}
 -T_r(a^*,\alpha^*)\right\|_F^2=\frac1n\left(1-\|T_r(a^*,\alpha^*)\|_F^2\right)
 \leq\frac1n.
\end{align*}
By the triangle inequality and the minimizing property of
$(\widehat a,\widehat\alpha)$, we obtain that 
\begin{align}
 &\E_{a^*,\alpha^*}
 e_{2K}((a^*,\alpha^*),(\widehat a,\widehat\alpha))\\
 &=\sum_{r=1}^{2K}\E_{a^*,\alpha^*}
 \left\|T_r(\widehat a,\widehat\alpha)
 -T_r(a^*,\alpha^*)\right\|_F \nonumber\\
 &\leq\sum_{r=1}^{2K}\E_{a^*,\alpha^*}
 \left\|T_r(\widehat a,\widehat\alpha)
 -\frac1n\sum_{i=1}^n
 Y_1^{(i)}\otimes\cdots\otimes Y_r^{(i)}\right\|_F\nonumber\\
 &\quad+\sum_{r=1}^{2K}\E_{a^*,\alpha^*}
 \left\|\frac1n\sum_{i=1}^n
 Y_1^{(i)}\otimes\cdots\otimes Y_r^{(i)}
 -T_r(a^*,\alpha^*)\right\|_F\nonumber\\
 &\leq2\sum_{r=1}^{2K}\E_{a^*,\alpha^*}
 \left\|\frac1n\sum_{i=1}^n
 Y_1^{(i)}\otimes\cdots\otimes Y_r^{(i)}
 -T_r(a^*,\alpha^*)\right\|_F\nonumber\\
 &\leq2\sum_{r=1}^{2K}
 \left(\E_{a^*,\alpha^*}
 \left\|\frac1n\sum_{i=1}^n
 Y_1^{(i)}\otimes\cdots\otimes Y_r^{(i)}
 -T_r(a^*,\alpha^*)\right\|_F^2\right)^{1/2}\leq\frac{4K}{\sqrt n}, \label{eq:moment_bound}
\end{align}
where the last two inequalities follow from Jensen's
inequality and the preceding second-moment bound, respectively.
Since $\Delta(a^*)\geq\delta$ and the maximum cluster
cardinality is at most $q$, the moment inequalities
established in the proofs of
Theorems~\ref{thm:spatial-multicluster}
and~\ref{thm:dirichlet-multicluster} yield
\begin{align*}
 \delta^{2q-2}W_1(G_{a^*},G_{\widehat a})
 &\leq C e_{2K}((a^*,\alpha^*),
 (\widehat a,\widehat\alpha)),\\
 \delta^{2q-1}\|\widehat\alpha-\alpha^*\|_{\mathfrak S}
 &\leq C e_{2K}((a^*,\alpha^*),
 (\widehat a,\widehat\alpha)).
\end{align*}
Taking expectations on both sides and applying inequality \eqref{eq:moment_bound} yields
\begin{align*}
 \E_{a^*,\alpha^*}W_1(G_{a^*},G_{\widehat a})
 &\leq\frac{C}{\sqrt n\,\delta^{2q-2}},\\
 \E_{a^*,\alpha^*}\|\widehat\alpha-\alpha^*\|_{\mathfrak S}
 &\leq\frac{C}{\sqrt n\,\delta^{2q-1}}.
\end{align*}
Since $W_1(G_{a^*},G_{\widehat a})\leq\sqrt2$ and
$\|\widehat\alpha-\alpha^*\|_{\mathfrak S}
\leq K(\amax-\amin)$, taking the supremum over
$(a^*,\alpha^*)\in\Theta_{\mathrm{mc}}(\delta)$
and invoking the definition of the minimax risk in
\eqref{eq:minimax-risk} establishes \eqref{eq:mc-upper}.

\textbf{Step 2: Construction of moment-preserving perturbations.}
As in Step~4 of the proof of Theorem~\ref{thm:minimax-arbitrary}, it suffices to consider topic vectors in \(\Si_V\) supported on the first two vocabulary words. Since $(K-q)\amax>4q-2$, we choose
$\alpha(0)\in\operatorname{int}(\Aset)$ with pairwise
distinct coordinates satisfying
\[
 \alpha_L:=\sum_{j=1}^q\alpha_j(0),\qquad
 \alpha_R:=\sum_{j=q+1}^K\alpha_j(0)>4q-2.
\]
We fix $\alpha_j(t)=\alpha_j(0)$ for every $j>q$
and $\sum_{j=1}^q\alpha_j(t)=\alpha_L$.
Applying Lemma~\ref{lem:moment-curve} with inital points
$z_j(0)=2(j-1)$ and weights $\alpha_j(0)/\alpha_L$, for all 
$j\in[q]$, yields a smooth perturbation path satisfying
\begin{equation}\label{eq:mc-moment-matching}
 \sum_{j=1}^q\alpha_j(t)z_j(t)^r
 =\sum_{j=1}^q\alpha_j(0)z_j(0)^r,
 \forall\, r\in[2q-2].
\end{equation}
Consider the corresponding topic vectors
\begin{align*}
 a_j(t)
 &=\left(\frac14+\delta z_j(t),
 \frac34-\delta z_j(t)\right),
 \forall\, j\in[q],\\
 a_{q+\ell}(t)
 &=\left(\frac14+2q\delta+\ell D_0,
 \frac34-2q\delta-\ell D_0\right),
 \forall\, \ell\in[K-q].
\end{align*}
For sufficiently small $|t|$, we have
$\max_{j\in[q]}|z_j(t)-z_j(0)|\leq1/4$
and $\alpha(t)\in\Aset$. Consequently, by the triangle inequality, we have
\begin{align*}
 \min_{1\leq i<j\leq q}\|a_i(t)-a_j(t)\|
 &=\sqrt2\delta\min_{1\leq i<j\leq q}|z_i(t)-z_j(t)|\\
 &\geq\sqrt2\delta\left(
 \min_{1\leq i<j\leq q}|z_i(0)-z_j(0)|-\frac12\right)=\frac{3\sqrt2}{2}\delta\geq\delta,\\
 \max_{1\leq i<j\leq q}\|a_i(t)-a_j(t)\|
 &=\sqrt2\delta\max_{1\leq i<j\leq q}|z_i(t)-z_j(t)|\\
 &\leq\sqrt2\delta\left(2(q-1)+\frac12\right)
 \leq2\sqrt2q\delta\leq C_0\delta,\\
 \min_{\substack{1\leq i\leq q\\1\leq\ell\leq K-q}}
 \|a_i(t)-a_{q+\ell}(t)\| 
 &=\sqrt2\min_{\substack{1\leq i\leq q\\1\leq\ell\leq K-q}}
 \left|2q\delta+\ell D_0-\delta z_i(t)\right|\\
 &\geq\sqrt2\left(
 2q\delta+D_0-\delta\left(2(q-1)+\frac14\right)
 \right)\geq\sqrt2D_0\geq D_0.
\end{align*}
Moreover, for every $1\leq i<j\leq K-q$, we have
\[
 \|a_{q+i}(t)-a_{q+j}(t)\|
 =\sqrt2(j-i)D_0\geq D_0.
\]
Since $C_0\geq4q$ and $(K-q)D_0\leq1/2$, it follows
that $(a(t),\alpha(t))\in\Theta_{\mathrm{mc}}(\delta)$
for sufficiently small $\delta>0$ and $|t|$. Moreover, since the ordering of the points and that of the
Dirichlet parameters are preserved for sufficiently small
$|t|$, Lemma~\ref{lem:moment-curve} gives
\begin{equation}\label{eq:mc-path-separation}
 \begin{aligned}
 W_1(G_{a(t)},G_{a(0)})
 &=\frac{\sqrt2\delta}{K}
 \sum_{j=1}^q|z_j(t)-z_j(0)|
 \geq c\delta|t|,\\
 \|\alpha(t)-\alpha(0)\|_{\mathfrak S}
 &=\|\alpha(t)-\alpha(0)\|_1
 \geq c|t|.
 \end{aligned}
\end{equation}

\textbf{Step 3: Lower bounds.}
Let $\Pi\sim\Dir(\alpha(t))$. Under $(a(t), \alpha(t))$, the conditional probability of observing
the first vocabulary word is given by
\begin{align*}
 Q_1(t)
 &=\PP_{a(t),\alpha(t)}(X_1=1\mid\Pi)
 =\sum_{j=1}^K\Pi_j a_{j,1}(t)\\
 &=\sum_{j=1}^q\Pi_j\left(\frac14+\delta z_j(t)\right)
 +\sum_{\ell=1}^{K-q}\Pi_{q+\ell}
 \left(\frac14+2q\delta+\ell D_0\right)\\
 &=\frac14+\delta TZ_t+(1-T)U,
\end{align*}
where
\[
 T:=\sum_{j=1}^q\Pi_j,\qquad
 Z_t:=\sum_{j=1}^q\frac{\Pi_j}{T}z_j(t),\qquad
 U:=\sum_{\ell=1}^{K-q}
 \frac{\Pi_{q+\ell}}{1-T}(2q\delta+\ell D_0).
\]
By the properties of the Dirichlet distribution,
$T\sim\mathrm{Beta}(\alpha_L,\alpha_R)$,
and $T$, $Z_t$, and $U$ are mutually independent.
Furthermore, the distributions of $T$ and $U$ are
independent of $t$, and $U\geq D_0$ almost surely.
Since $\alpha_L$ remains fixed, Lemma~\ref{lem:dirichlet-transform}
and \eqref{eq:mc-moment-matching} imply that 
\[
 \E_{\alpha(t)}[Z_t^r]
 =\E_{\alpha(0)}[Z_0^r],
 \forall\,  r\in[2q-2].
\]
Furthermore, conditionally on $U=u$, we have
$
 \frac{Q_1(t)-1/4}{u}
 =1-T+\frac{\delta}{u}TZ_t.
$
Since the Hellinger distance is invariant under
affine transformations and $T$, $Z_t$, and $U$ are mutually
independent, we have
\begin{align*}
 h^2\left(\PP_{Q_1(t)\mid U=u},
 \PP_{Q_1(0)\mid U=u}\right)
 &=h^2\left(
 \PP_{1-T+(\delta/u)TZ_t},
 \PP_{1-T+(\delta/u)TZ_0}\right)\\
 &\leq C\left(\frac{\delta}{u}\right)^{4q-2}
 \left(
 \max_{j\in[q]}|z_j(t)-z_j(0)|^2
 +\sum_{j=1}^q|\alpha_j(t)-\alpha_j(0)|^2
 \right)\\
 &\leq Ct^2\left(\frac{\delta}{u}\right)^{4q-2}\\
 &\leq C D_0^{-(4q-2)}t^2\delta^{4q-2}
 \leq C(K,\Aset,D_0)t^2\delta^{4q-2},
\end{align*}
where the first inequality follows from
Lemma~\ref{lem:beta-smoothing} with $\varepsilon=\delta/u$
and $s=2q-1$, the second follows from the displacement
bounds in Lemma~\ref{lem:moment-curve}, and the third
follows from $u\geq D_0$. By the data-processing inequality and
the joint convexity of the squared Hellinger distance,
we obtain
\begin{align*}
 h^2\left(P^{(m)}_{a(t),\alpha(t)},
 P^{(m)}_{a(0),\alpha(0)}\right)
 &\leq h^2\left(\PP_{Q_1(t)},\PP_{Q_1(0)}\right)\\
 &\leq\int
 h^2\left(\PP_{Q_1(t)\mid U=u},
 \PP_{Q_1(0)\mid U=u}\right)\PP_U(\dd u)\\
 &\leq Ct^2\delta^{4q-2},
 \qquad m\geq1.
\end{align*}
We now choose
$
 t=c\min\left\{1,\frac{1}{\sqrt n\,\delta^{2q-1}}\right\}
$
with sufficiently small $c>0$ such that
\[
 nh^2\left(P^{(m)}_{a(t),\alpha(t)},
 P^{(m)}_{a(0),\alpha(0)}\right)\leq\frac14.
\]
By the product formula for the Hellinger distance and the
preceding inequality, we have
\begin{align*}
\TV\left((P^{(m)}_{a(t),\alpha(t)})^{\otimes n},
 (P^{(m)}_{a(0),\alpha(0)})^{\otimes n}\right)
 &\leq\sqrt2\,h\left(
 (P^{(m)}_{a(t),\alpha(t)})^{\otimes n},
 (P^{(m)}_{a(0),\alpha(0)})^{\otimes n}\right)\\
 &\leq\sqrt{2n}\,h\left(
 P^{(m)}_{a(t),\alpha(t)},P^{(m)}_{a(0),\alpha(0)}\right)
 \leq\frac{1}{\sqrt2}.
\end{align*}
Consequently, applying Le Cam's two-point method together
with \eqref{eq:mc-path-separation} yields
\begin{align*}
 \Risk_{n,m}(\Theta_{\mathrm{mc}}(\delta),W_1)
 &\geq\frac14\left(1-\TV\left((P^{(m)}_{a(t),\alpha(t)})^{\otimes n},
 (P^{(m)}_{a(0),\alpha(0)})^{\otimes n}\right)\right)
 W_1(G_{a(t)},G_{a(0)})\\
 &\geq c\delta|t|
 \geq c\min\left\{\delta,
 \frac{1}{\sqrt n\,\delta^{2q-2}}\right\},\\
 \Risk_{n,m}(\Theta_{\mathrm{mc}}(\delta),
 \|\cdot\|_{\mathfrak S})
 &\geq\frac14\left(1-\TV\left((P^{(m)}_{a(t),\alpha(t)})^{\otimes n},
 (P^{(m)}_{a(0),\alpha(0)})^{\otimes n}\right)\right)
 \|\alpha(t)-\alpha(0)\|_{\mathfrak S}\\
 &\geq c|t|
 \geq c\min\left\{1,
 \frac{1}{\sqrt n\,\delta^{2q-1}}\right\},
\end{align*}
where the last inequality in each bound follows from
the choice of $t$. This establishes \eqref{eq:mc-lower}
and completes the proof.
\end{proof}
\section{Identifiability of the Categorical Admixture Model}\label{app:identifiability}

We first establish the identifiability of the Dirichlet total concentration by characterizing the boundary of the mean transform when $m \ge 2K$. Once the total concentration is identified, polynomial interpolation enables the joint identification of the topic vectors and individual Dirichlet parameters. Finally, we establish the sharpness of the identification threshold by constructing distinct parameter configurations with identical document distributions for every $1\leq m\leq2K-1$.

\subsection{Uniqueness of the Total Concentration}\label{app:moment-hull}

For every integer $k\geq1$ and $\kappa > 0$, define the Hankel moment matrix as
\[
 H_k(\kappa;Z)
 :=\big(s_{i+j}(\kappa;Z)\big)_{0 \le i,j \le k}.
\]
As a result, for any polynomial $P(x)=\sum_{i=0}^D p_ix^i$ with coefficient vector $p=(p_0,\ldots,p_D)^\top$, we have 
$$\ip{P^2}{s(\kappa;Z)}=p^\top H_D(\kappa;Z)p.$$
Using the total concentration derivative established in Lemma~\ref{lem:concentration-derivative}, we obtain the uniqueness result.

\begin{proposition}[Uniqueness of the total concentration]\label{lem:unique-total}
Let $Z$ be a bounded, nonconstant real-valued random variable. There exists at most one $\alpha>0$ such that
\begin{equation}\label{eq:moment_presentation}
     s_r(\alpha ;Z)=\sum_{j=1}^q w_jz_j^r,\forall \, 0 \le r \le 2K,
\end{equation}
for some $2\leq q\leq K$, distinct points $z_1<\cdots<z_q$ in $\R$, and positive weights $w_1,\ldots,w_q$ satisfying $\sum_{j=1}^qw_j=1$.
\end{proposition}

\begin{proof}
\textbf{Step 1.} We first establish a derivative property of the Hankel moment matrices. Suppose that, for some $\alpha_0$ and $k\leq K$, we have 
\[
 s_r(\alpha_0 ;Z)=\sum_{j=1}^q w_jz_j^r,\forall \, 0 \le  r\le 2k,
\]
where $2\leq q\leq k$, $z_1,\ldots,z_q$ are pair-wise distinct, and the weights $w_j$ are strictly positive and sum to one. We define $\psi=(\alpha_0 w_1,\ldots,\alpha_0 w_q)$ and consider $Z'=\sum_{j=1}^q\Pi_j'z_j$ with $\Pi'\sim\Dir(\psi)$. By Lemma~\ref{lem:dirichlet-transform}, we have 
$$s_r(\alpha_0;Z')=s_r(\alpha_0;Z) = \sum_{j=1}^q w_jz_j^r,\forall\, 0\le r \le 2k.$$
The recursion definition of the mean transform \eqref{eq:cand-recursion} implies that $\E_{\psi}[(Z')^r]=\E_{\mathbb P_Z}[Z^r]$ and hence $s_r(\kappa;Z')=s_r(\kappa ;Z)$ for every $\kappa >0$ and $r\in[2k]$. As a result, for any nonzero polynomial $P$ of degree at most $k$ satisfying $P(z_j)=0$ for every $j\in[q]$, Lemma~\ref{lem:concentration-derivative} therefore yields
\begin{equation}\label{eq:boundary-derivative}
 \alpha_0\left.
 \frac{\partial}{\partial\kappa}
 \ip{P^2}{s(\kappa;Z)}
 \right|_{\kappa =\alpha_0}
 =-\E_{\psi}\left[\sum_{\ell=1}^{q-1}P(y_\ell(\Pi'))^2\right]<0.
\end{equation}
The inequality follows from the absence of atoms in the distribution of $y_\ell(\Pi')$ for every $\ell\in[q-1]$. In particular, for any $x\in(z_\ell,z_{\ell+1})$, the event $\{y_\ell(\Pi')=x\}$ coincides with $\{\sum_{j=1}^q\Pi_j'/(x-z_j)=0\}$, which defines a proper affine hyperplane in the simplex and therefore has probability zero under $\Dir(\psi)$ by absolute continuity.

\textbf{Step 2.} Turning back to the main proof, suppose by a contradiction that there exist $\alpha<\beta$ satisfying \eqref{eq:moment_presentation}. Then $H_K(\alpha;Z)$ and $H_K(\beta;Z)$ are positive semidefinite and singular. We first show that $H_K(\beta-h;Z)\succ0$ for every sufficiently small $h>0$. 

Suppose otherwise. Then there exist a positive sequence $h_i\to0$ and polynomials $P_i(x)=\sum_{r=0}^K p_{i,r}x^r$ satisfying $\|P_i\|_\mathrm{\coef}=1$ and $\ip{P_i^2}{s(\beta-h_i;Z)}\leq0$. Since the coefficient vectors $(p_{i,0},\ldots,p_{i,K})$ belong to a compact subset of $\R^{K+1}$, there exists a subsequence such that $p_{i,r}\to p_r$ for every $0\leq r\leq K$. Define $P(x):=\sum_{r=0}^Kp_rx^r$, which satisfies $\|P\|_{\coef}=1$. By continuity of the mean transform and $H_K(\phi(\beta);Z)\succeq0$, we obtain that 
\[
 0\leq\ip{P^2}{s(\beta;Z)}
 =\lim_{i\to\infty}\ip{P_i^2}{s(\beta-h_i;Z)}
 \leq0.
\]
Consequently, we have $\ip{P^2}{s(\phi(\beta);Z)}=0$. Since $\ip{P^2}{s(\phi(\beta);Z)} = \sum_{j=1}^q w_jP(z_j)^2$, we deduce that $P(z_j) = 0, \forall\, j \in [q]$. By the first-order Taylor expansion and \eqref{eq:boundary-derivative}, we have 
$$
 \ip{P_i^2}{s(\beta-h_i;Z)}
 =\ip{P_i^2}{s(\beta;Z)}
 -h_i\left.
 \frac{\partial}{\partial\kappa}
 \ip{P_i^2}{s(\kappa;Z)}
 \right|_{\kappa=\beta} + o(h_i) > 0,
$$
for sufficient small $h_i > 0$, which contradicts with $\ip{P_i^2}{s(\beta-h_i;Z)}\leq0$. Hence $H_K(\beta-h;Z)\succ0$ for every sufficiently small $h>0$.

\textbf{Step 3.} We next identify the total concentration at which the Hankel moment matrix is singular and becomes positive definite under a sufficiently small increase. We define
\[
 \gamma:=\sup\left\{\kappa\in[\alpha,\beta):
 H_K(\kappa;Z)\not\succ0\right\}.
\]
Continuity of the mean transform implies that $H_K(\gamma;Z)$ is positive semidefinite and singular, while $H_K(\kappa;Z)\succ0$ for every $\kappa\in(\gamma,\beta)$. Let $q\leq K$ be the smallest integer for which $H_q(\gamma;Z)$ is singular. Since $\det H_1(\gamma;Z)=s_2(\gamma;Z)-s_1(\gamma;Z)^2=(\gamma+1)\Var_{\mathbb P_Z}(Z)>0$, we have $q\geq2$. By the minimality of $q$, we have $ H_{q-1}(\gamma;Z)\succ0$ and 
\[
 \rank H_q(\gamma;Z)=\rank H_{q-1}(\gamma;Z)=q.
\]
We will prove the existence of distinct points $z_1<\cdots<z_q$ and positive weights $w_1,\ldots,w_q$ satisfying $\sum_{j=1}^qw_j=1$ and $s_r(\gamma;Z)=\sum_{j=1}^qw_jz_j^r$ for every $r\le 2q$. Since $\rank H_q(\gamma;Z)=q$ and $H_{q-1}(\gamma;Z)\succ0$, there exists a unique monic polynomial $P(x)=\sum_{r=0}^{q}p_rx^r$ satisfying $(p_0,\ldots,p_{q-1},1)^\top\in\ker H_q(\gamma;Z)$. Let $\mathcal P_{q-1}:=\{f\in\R[x]:\deg(f)\leq q-1\}$ be the space of real polynomials of degree at most $q-1$, equipped with the inner product $(f,g)\mapsto\ip{fg}{s(\gamma;Z)}$, which is positive definite by $H_{q-1}(\gamma;Z)\succ0$. We also define the linear operator $T:\mathcal P_{q-1}\to\mathcal P_{q-1}$ by polynomial division, such that $xf(x)=T(f(x))+c_fP(x)$ for some $c_f\in\R$ and every $f\in\mathcal P_{q-1}$. Since the coefficient vector of $P(x)$ belongs to $\ker H_q(\gamma;Z)$, we have $\ip{Pg}{s(\gamma;Z)}=0$ for every $g\in\R[x]$ with $\deg(g)\leq q$. Consequently, for every $f,g\in\mathcal P_{q-1}$, we have 
\[
 \ip{(T(f)) g}{s(\gamma;Z)}
 =\ip{xf g}{s(\gamma;Z)}
 =\ip{f(Tg)}{s(\gamma;Z)},
\]
which establishes the self-adjointness of $T$. Moreover, since $T^j(1)=x^j$ for $j=0,\ldots,q-1$, so $1$ is a cyclic vector of $T$. By the spectral theorem, $T$ has $q$ distinct real eigenvalues $z_1<\cdots<z_q$ with corresponding orthonormal eigenvectors $e_1,\ldots,e_q$. We define $w_j:=\ip{e_j}{s(\gamma;Z)}^2$. The cyclicity of $1$ implies $w_j>0$ for every $j\in[q]$, and orthonormality gives $\sum_{j=1}^qw_j=s_0(\gamma;Z)=1$. Since $T^q(1)=x^q-P(x)$, the kernel property of $P$ and the spectral decomposition of $T$ yield
\[
 s_{i+j}(\gamma;Z)
 =\ip{T^i(1) T^j(1)}{s(\gamma;Z)} =\sum_{\ell=1}^q
z_\ell^{i+j}
\langle e_\ell,s(\gamma;Z)\rangle^2
 =\sum_{\ell=1}^qw_\ell z_\ell^{i+j},
 \forall \, 0\leq i,j\leq q.
\]
Consequently, we have $s_r(\gamma;Z)=\sum_{j=1}^qw_jz_j^r$ for every $1 \le r \le 2q$.

\textbf{Step 4.} Finally, we show that the above moment representation associated with $\gamma$ contradicts the positive definiteness of $H_K(\gamma+h;Z)$ for sufficiently small $h>0$. Taking $P(x)=\prod_{j=1}^q(x-z_j)$, we have $\ip{P^2}{s(\gamma;Z)}=0$. By \eqref{eq:boundary-derivative} and the first-order Taylor expansion, we deduce that 
\[
 \ip{P^2}{s(\gamma+h;Z)}
 =h\left.
 \frac{\partial}{\partial\kappa}
 \ip{P^2}{s(\kappa;Z)}
 \right|_{\kappa=\gamma}
 +o(h)<0
\]
for every sufficiently small $h>0$. Since $\deg(P)=q\leq K$, this contradicts $H_K(\gamma+h;Z)\succ0$. Hence there exists at most one positive concentration satisfying \eqref{eq:moment_presentation}.
\end{proof}
\subsection{Proof of Theorem~\ref{thm:identification}}\label{app:proof-identification}

\begin{proof}[Proof of Theorem~\ref{thm:identification}]

\textbf{Part 1. (Joint identifiability).} Suppose $m\geq2K$ and $p^{(m)}_{a^*,\alpha^*}=p^{(m)}_{\widehat a,\widehat\alpha}$. By Section~\ref{sec:moments}, we have $T_r(a^*,\alpha^*)=T_r(\widehat a,\widehat\alpha)$ for every $r\in[2K]$. Choose a unit vector $u\in\R^V$ such that $x\mapsto u^\top x$ is injective on the union of the true and fitted topic supports.  Writing $Q^*=A^*\Pi$ and $\widehat Q=\widehat A\widehat\Pi$, where $\Pi\sim\Dir(\alpha^*)$ and $\widehat\Pi\sim\Dir(\widehat\alpha)$, we obtain that 
\[
 \E_{\alpha^*}[(u^\top Q^*)^r]
 =\ip{T_r(a^*,\alpha^*)}{u^{\otimes r}}
 =\ip{T_r(\widehat a,\widehat\alpha)}{u^{\otimes r}}
 =\E_{\widehat\alpha}[(u^\top\widehat Q)^r],
\]
for every $r\in[2K]$. Consequently, the mean transform \eqref{eq:cand-recursion} implies $s_r(\kappa;u^\top Q^*)=s_r(\kappa;u^\top\widehat Q)$ for every $\kappa>0$ and $r\in[2K]$. By Lemma~\ref{lem:dirichlet-transform}, we have 
\[
 s_r(\phi(\alpha^*);u^\top Q^*)
 =\sum_{j=1}^Kw_j(\alpha^*)(u^\top a_j^*)^r,\qquad
 s_r(\phi(\widehat \alpha);u^\top Q^*) = s_r(\phi(\widehat\alpha); u^\top \widehat Q)
 =\sum_{j=1}^Kw_j(\widehat\alpha)(u^\top\widehat a_j)^r.
\]
Both expressions represent the moments of probability measures $u^\top Q^*$ supported on at most $K$ points in $[-1,1]$. Consequently, Proposition~\ref{lem:unique-total} gives $\phi(\widehat\alpha)=\phi(\alpha^*)$. As a result, for every polynomial $P$ of degree at most $2K-1$, we have 
\[
 \sum_{j=1}^Kw_j(\alpha^*)P(u^\top a_j^*)
 =\sum_{j=1}^Kw_j(\widehat\alpha)P(u^\top\widehat a_j).
\]
Since the union of projected topic supports $\{u^\top x: x \in \{a_j^*\}_{j=1}^K\cup\{\widehat a_j\}_{j=1}^K\}$ contains at most $2K$ distinct points, Lagrange interpolation gives us 
\[
 \sum_{j=1}^Kw_j(\alpha^*)\delta_{u^\top a_j^*}
 =\sum_{j=1}^Kw_j(\widehat\alpha)\delta_{u^\top\widehat a_j}.
\]
The injectivity of the projection on the joint topic support therefore gives $G_{a^*,\alpha^*}=G_{\widehat a,\widehat\alpha}$. Since the true topics are pairwise distinct and all weights are positive, there exists $\tau\in\mathfrak S_K$ such that $\widehat a_{\tau(j)}=a_j^*$ and $w_{\tau(j)}(\widehat\alpha)=w_j(\alpha^*)$ for every $j\in[K]$. Together with $\phi(\widehat\alpha)=\phi(\alpha^*)$, we obtain that  $\widehat\alpha_{\tau(j)}=\phi(\widehat\alpha)w_{\tau(j)}(\widehat\alpha)=\phi(\alpha^*)w_j(\alpha^*)=\alpha_j^*,\forall \, j \in [K]$, establishing the identifiability of Categorical Admixture models.

\textbf{Part 2. (Sharpness of the identification threshold).} Consider binary topic vectors $a_j=(z_j,1-z_j)^\top$, where $0<z_1<\cdots<z_K<1$, and strictly positive Dirichlet parameters. By the moment-preserving perturbation lemma in Appendix~\ref{app:moment-path}, there exist two configurations $(a,\alpha)$ and $(b,\beta)$ with pairwise distinct topics and $\phi(\alpha)\neq\phi(\beta)$ such that
\[
 \E_\alpha[Q^r]=\E_\beta[(Q')^r], \forall \, r \in [2K-1],
\]
where $Q=A\Pi$, $Q'=B\Pi'$, $\Pi\sim\Dir(\alpha)$, and $\Pi'\sim\Dir(\beta)$. Consequently, for any binary document $(v_1,\ldots,v_m)\in[2]^m$ containing $k$ occurrences of the first word, we have
\[
 p^{(m)}_{a,\alpha}(v_1,\ldots,v_m)
 =\E_\alpha[Q^k(1-Q)^{m-k}]
 =\E_\beta[(Q')^k(1-Q')^{m-k}]
 =p^{(m)}_{b,\beta}(v_1,\ldots,v_m),
\]
whenever $m\leq2K-1$. Hence $p^{(m)}_{a,\alpha}=p^{(m)}_{b,\beta}$ for every $1\leq m\leq2K-1$, establishing the sharpness of the identification threshold.
\end{proof}

\section{Finite-Sample Document Distribution Estimation}\label{app:density}
In this section, we establish the document distribution estimation rate of the maximum likelihood estimator defined in \eqref{eq:mle}. For the Dirichlet parameter $\alpha \in \mathcal{A} = [\underline \alpha, \overline{\alpha}]^K$, we write
\[
 B(\alpha):=\frac{\prod_{j=1}^K\Gamma(\alpha_j)}{\Gamma(\phi(\alpha))},
 \qquad
 L_\Aset:=\psi(K\amax)-\psi(\amin),
\]
where $\psi$ denotes the digamma function. We first establish a finite upper likelihood cover for the document probability mass functions as follows.

\begin{lemma}[Upper likelihood cover]\label{lem:upper-cover}
For every $h_a,h_\alpha\in(0,1]$, there exist a finite set $\mathcal T$ and nonnegative functions $\{u_t:t\in\mathcal T\}$ on $[V]^m$ satisfying the following properties.
\begin{enumerate}[(i)]
\item For every $(a,\alpha)\in \Si_V^K\times \mathcal{A}$, there exists $t\in\mathcal T$ such that $p_{a,\alpha}(x)\leq u_t(x)$ for every $x\in[V]^m$.
\item For every $t\in\mathcal T$, $\sum_{x\in[V]^m}u_t(x)\leq\exp(mVh_a+KL_\Aset h_\alpha)$.
\item The cardinality of $\mathcal T$ satisfies
\[
 |\mathcal T|\leq
 \left(\frac{2V}{h_a}\right)^{K(V-1)}
 \left(\frac{\amax-\amin}{h_\alpha}+1\right)^K.
\]
\end{enumerate}
\end{lemma}

\begin{proof}
For every $(a,\alpha)\in\Si_V^K \times \Aset$, we define 
$$a_{j,v}^0=h_a\left\lfloor \frac{a_{j,v}}{h_a}\right\rfloor,\forall \, j \in [K], v \in [V-1],\quad a_{j,V}^0 =1-\sum_{v=1}^{V-1}a_{j,v}^0, \quad \alpha_j^0=\amin+h_\alpha\left\lfloor\frac{(\alpha_j-\amin)}{h_\alpha}\right\rfloor,\forall \, j \in [K].$$ 
By construction, we have $a_j^0\in\Si_V$, $a_{j,v}\leq a_{j,v}^0+h_a$, and $0\leq\alpha_j-\alpha_j^0<h_\alpha$ for every $j\in[K]$ and $v\in[V]$. Let $\mathcal T$ denote the set of all such parameters $(a^0,\alpha^0)$. Then, the cardinality of $\mathcal{T}$ is upper bounded by 
\[
 |\mathcal T|
 \leq\left(\frac{1}{h_a}+1\right)^{K(V-1)}
 \left(\frac{\amax-\amin}{h_\alpha}+1\right)^K
 \leq\left(\frac{2V}{h_a}\right)^{K(V-1)}
 \left(\frac{\amax-\amin}{h_\alpha}+1\right)^K,
\]
which establishes (iii). Moreover, for every $\pi\in\operatorname{relint}(\Si_K)$, we have 
\[
 \frac{\Dir_\alpha(\pi)}{\Dir_{\alpha^0}(\pi)}
 =\frac{B(\alpha^0)}{B(\alpha)}
 \prod_{j=1}^K\pi_j^{\alpha_j-\alpha_j^0}
 \leq\frac{B(\alpha^0)}{B(\alpha)}
 \leq\exp(KL_\Aset h_\alpha),
\]
where the last inequality follows from $\partial_j\log B(\alpha)=\psi(\alpha_j)-\psi(\phi(\alpha))\in[-L_\Aset,0]$ and $\|\alpha-\alpha^0\|_1\leq Kh_\alpha$. For every $t=(a^0,\alpha^0)\in\mathcal T$, we define the upper bound functions as
\[
 u_t(x):=\exp(KL_\Aset h_\alpha)
 \E_{\alpha^0}\left[
 \prod_{r=1}^m
 \left(\sum_{j=1}^K\Pi_ja_{j,x_r}^0+h_a\right)
 \right],\forall \,  x\in[V]^m.
\]
By the preceding inequalities, for every \(x\in[V]^m\), we have
\[
\begin{aligned}
p_{a,\alpha}(x)
&=\E_\alpha\left[
\prod_{r=1}^m\left(\sum_{j=1}^K\Pi_ja_{j,x_r}\right)
\right]\\
&\leq\exp(KL_\Aset h_\alpha)
\E_{\alpha^0}\left[
\prod_{r=1}^m\left(\sum_{j=1}^K\Pi_ja_{j,x_r}\right)
\right]\\
&\leq\exp(KL_\Aset h_\alpha)
\E_{\alpha^0}\left[
\prod_{r=1}^m\left(\sum_{j=1}^K\Pi_ja_{j,x_r}^0+h_a\right)
\right]
=u_t(x),
\end{aligned}
\]
which establishes (i).
Finally, since $\sum_{v=1}^Va_{j,v}^0=1$, for every $j\in[K]$, we obtain that 
\begin{align*}
 \sum_{x\in[V]^m}u_t(x)
 &=\exp(KL_\Aset h_\alpha)
 \E_{\alpha^0}\left[
 \left(\sum_{v=1}^V
 \left(\sum_{j=1}^K\Pi_ja_{j,v}^0+h_a\right)\right)^m
 \right]\\
 &=\exp(KL_\Aset h_\alpha)(1+Vh_a)^m\\
 &\leq\exp(mVh_a+KL_\Aset h_\alpha),
\end{align*}
which establishes (ii) and completes the proof.
\end{proof}

Using the upper likelihood cover established in Lemma~\ref{lem:upper-cover}, we derive the following probability bound for the Hellinger estimation error of the MLE.

\begin{lemma}[Hellinger tail bound]\label{lem:hellinger-tail}
Let $\{u_t:t\in\mathcal T\}$ satisfy condition (i) of Lemma~\ref{lem:upper-cover} and $\sum_xu_t(x)\leq1+\gamma$ for every $t\in\mathcal T$, where $\gamma\in[0,1]$. For every $\varepsilon>0$ satisfying $\gamma\leq\varepsilon^2/32$, the MLE in \eqref{eq:mle} satisfies
\[
 \PP_{a^*,\alpha^*}\left\{
 h(p_{(\widehat a, \widehat \alpha)},p_{(a^*,\alpha^*)  })>\varepsilon
 \right\}
 \leq|\mathcal T|\exp(-n\varepsilon^2/2).
\]
\end{lemma}

\begin{proof}
For each $t\in\mathcal T$, we define $\gamma_t:=\sum_{x\in[V]^m}u_t(x)-1\in[0,\gamma]$ and the probability mass function $\bar u_t:[V]^m\to[0,1]$ by $\bar u_t(x):=u_t(x)/(1+\gamma_t)$. For every $(a,\alpha)\in\Si_V^K \times \Aset$, choose $t\in\mathcal T$ such that $p_{a,\alpha}(x)\leq u_t(x)$ for every $x\in[V]^m$. Then, we have
\begin{align*}
    \|\sqrt{u_t}-\sqrt{p_{a,\alpha}}\|_2^2
 &=\sum_{x\in[V]^m}
 \left(\sqrt{u_t(x)}-\sqrt{p_{a,\alpha}(x)}\right)^2
 \leq\sum_{x\in[V]^m}(u_t(x)-p_{a,\alpha}(x))
 =\gamma_t; \\
 \|\sqrt{u_t}-\sqrt{\bar u_t}\|_2
 &=\left(1-\frac{1}{\sqrt{1+\gamma_t}}\right)
 \left(\sum_{x\in[V]^m}u_t(x)\right)^{1/2}
 =\sqrt{1+\gamma_t}-1
 \leq\frac{\gamma_t}{2}.
\end{align*}
Consequently, by the triangle inequality for the $\ell^2$ norm on $[V]^m$, we have 
\[
 h(p_{a,\alpha},\bar u_t)
 \leq\frac{1}{\sqrt2}
 \left(\|\sqrt{p_{a,\alpha}}-\sqrt{u_t}\|_2
 +\|\sqrt{u_t}-\sqrt{\bar u_t}\|_2\right)
 \leq\frac{\sqrt{\gamma_t}+\gamma_t/2}{\sqrt2}
 \leq\sqrt{2\gamma}\leq\frac{\varepsilon}{4}.
\]
For MLE $(\widehat a, \widehat \alpha)$, there exists $t$ such that $h(p_{\widehat a, \widehat \alpha}, \overline{u}_t) \le \varepsilon/4$. As a result, by triangle inequality, we have $h(p_{\widehat a, \widehat \alpha},p_{a^*, \alpha^*})>\varepsilon$ implies $h(\bar u_t,p_{a^*, \alpha^*})>3\varepsilon/4$. By the maximizing property of the MLE, we obtain that 
\[
 \prod_{i=1}^n\frac{u_t(X^{(i)})}{p_{a^*, \alpha^*}(X^{(i)})}
 \geq
 \prod_{i=1}^n\frac{p_{\widehat a, \widehat \alpha}(X^{(i)})}{p_{a^*, \alpha^*}(X^{(i)})}
 \geq1.
\]
As a result, we deduce that 
\[
 \{h(p_{\widehat a, \widehat \alpha},p_{a^*, \alpha^*})>\varepsilon\}
 \subseteq
 \bigcup_{\substack{t\in\mathcal T:\\h(\bar u_t,p_{a^*, \alpha^*})>3\varepsilon/4}}
 \left\{
 \prod_{i=1}^n\sqrt{\frac{u_t(X^{(i)})}{p_{a^*, \alpha^*}(X^{(i)})}}\geq1
 \right\}.
\]
By Markov's inequality and independence across documents, we have
\begin{align*}
 \PP_{a^*, \alpha^*}\left\{
 \prod_{i=1}^n\sqrt{\frac{u_t(X^{(i)})}{p_{a^*, \alpha^*}(X^{(i)})}}\geq1
 \right\}
 &\leq\left(\sum_{x \in [V]^m}\sqrt{u_t(x)p_{a^*, \alpha^*}(x)}\right)^n\\
 &= (1+\gamma_t)^{n/2}\left(\sum_{x \in [V]^m}\sqrt{\overline{u}_t(x)p_{a^*, \alpha^*}(x)}\right)^n\\
 &=(1+\gamma_t)^{n/2}
 (1-h^2(\bar u_t,p_{a^*, \alpha^*}))^n\\
 &\leq\exp\left(\frac{n\gamma}{2}
 -\frac{9n\varepsilon^2}{16}\right)
 \leq\exp(-n\varepsilon^2/2),
\end{align*}
where the last inequality follows from $\gamma\leq\varepsilon^2/32$. Taking the union bound over $\mathcal T$ completes the proof.
\end{proof}

\begin{proof}[Proof of Proposition~\ref{prop:density}]
Apply Lemma~\ref{lem:upper-cover} with $h_a=(256Vmn)^{-1}$ and $h_\alpha=\{256n(1+KL_\Aset)\}^{-1}$. Since $mVh_a+KL_\Aset h_\alpha\leq(128n)^{-1}$, condition (ii) of Lemma~\ref{lem:upper-cover} implies that $\sum_{x\in[V]^m}u_t(x)\leq1+\gamma$ for every $t\in\mathcal T$, where $\gamma:=\exp(1/(128n))-1\leq(64n)^{-1}$. For every $\eta\in(0,1)$, set $\varepsilon^2=2n^{-1}\log(2|\mathcal T|/\eta)$. The condition $\gamma\leq\varepsilon^2/32$ is satisfied since $\varepsilon^2/32\geq\log(2)/(16n)\geq1/(64n)$. Consequently, Lemma~\ref{lem:hellinger-tail}, together with $d_m((\widehat a, \widehat \alpha),({a^*, \alpha^*}))\leq2\sqrt2\,h(p_{\widehat a, \widehat \alpha},p_{a^*, \alpha^*})$, yields
\[
 \PP_{a^*,\alpha^*}\left\{
 d_m((\widehat a, \widehat \alpha),(a^*, \alpha^*))>
 4\sqrt{\frac{\log(2|\mathcal T|/\eta)}{n}}
 \right\}\leq\frac{\eta}{2}.
\]
Furthermore, condition (iii) of Lemma~\ref{lem:upper-cover} gives
\begin{align*}
 \log|\mathcal T|
 &\leq K(V-1)\log(512V^2mn)
 +K\log\{256n(1+KL_\Aset)(\amax-\amin)+1\}
\end{align*}
Combining the preceding inequalities establishes \eqref{eq:density-rate}, which completes the proof. 
\end{proof}
\section{Additional Details on the Empirical Analysis}\label{app:empirical}

This appendix provides further details on the numerical experiments presented in Section~\ref{sec:empirical}. Appendix~\ref{app:emp-data} describes the selection of the number of documents and the limiting experiment as \(m\to\infty\), while Appendix~\ref{app:emp-mle} presents the maximum likelihood estimation procedure and the evaluation metrics.

\subsection{Choice of the Number of Documents and the Long-Document Limit}
\label{app:emp-data}

\paragraph{Choice of the Number of Documents.}
Table~\ref{tab:emp-settings} summarizes the experimental settings. To ensure that the topic recovery error is small relative to $\Delta$, we select the number of documents $n$ according to the minimax rates established in Section~\ref{sec:minimax}. Specifically, in the \emph{Arbitrary Regime}, the minimax rates \eqref{eq:arb-lower} suggest the requirement $\frac{(D^2+m^{-1})^K}{\sqrt n\,D^3\Delta^{2K-4}}
 \lesssim\Delta$, which is equivalent to
\[
 n\gtrsim\frac{(D^2+m^{-1})^{2K}}
 {D^6\Delta^{4K-6}}.
\]
As a result, for $K=3$, $D\asymp\Delta^s$, and fixed document length, this condition reduces to
$n\gtrsim\Delta^{-2(3s+3)}$.
Similarly, in the Multi-Cluster Regime,
\eqref{eq:mc-rate} suggests that $n\gtrsim\Delta^{-(4q-2)}.$
These conditions motivate the choices of $n$ and the ranges of $\Delta$ in Table~\ref{tab:emp-settings}.

\paragraph{Long-document limit.}
By the conditional law of large numbers, as $m\to\infty$, the empirical frequency of the first word in each document satisfies
\[
 \frac1m\sum_{r=1}^m\ind\{X_r^{(i)}=1\}
 \xrightarrow{\mathrm{a.s.}}
 Q_i=\sum_{j=1}^K\Pi_{ij}p_j,
 \forall\, i\in[n].
\]
Consequently, we consider the limiting experiment in which $Q_1,\ldots,Q_n$ are directly observed. The dotted lines in Figure~\ref{fig:emp-m} represent the recovery errors of the maximum likelihood estimator based on these observations.

\subsection{Maximum Likelihood Estimation and Evaluation}\label{app:emp-mle}

\paragraph{Likelihood.} For $V=2$, write $a_j=(p_j,1-p_j)$, where $p_j=a_{j,1}$ for every $j\in[K]$. Recall that $Q=A\Pi$, so that $Q_1=\sum_{j=1}^K\Pi_jp_j$ and $Q_2=1-Q_1$.
For every $s\in\{0,\ldots,m\}$, let
\[
 N_s:=\sum_{i=1}^n\ind\left\{
 \sum_{r=1}^m\ind\{X_r^{(i)}=1\}=s
 \right\}
\]
denote the number of documents containing exactly $s$ occurrences of the first word. By the conditional independence of the words given $\Pi$, we have
\begin{align*}
 P_s(a,\alpha)
 &:=\PP_{a,\alpha}\left(
 \sum_{r=1}^m\ind\{X_r=1\}=s\right)\\
 &=\binom ms\E_\alpha[Q_1^s(1-Q_1)^{m-s}]\\
 &=\binom ms\int_{\Si_K}
 \left(\sum_{j=1}^K\pi_jp_j\right)^s
 \left(1-\sum_{j=1}^K\pi_jp_j\right)^{m-s}
 \Dir_\alpha(\dd\pi).
\end{align*}
Consequently, the log-likelihood in \eqref{eq:mle} satisfies
\begin{align*}
 \sum_{i=1}^n\log p_{a,\alpha}^{(m)}(X^{(i)})
 =\sum_{s=0}^mN_s\log\E_\alpha[Q_1^s(1-Q_1)^{m-s}]=\sum_{s=0}^mN_s\log P_s(a,\alpha)
 -\sum_{s=0}^mN_s\log\binom ms.
\end{align*}
Since the last term is independent of $(a,\alpha)$, maximizing the log-likelihood in \eqref{eq:mle} is equivalent to maximizing $\sum_{s=0}^mN_s\log P_s(a,\alpha)$.
To evaluate $P_s(a,\alpha)$, we apply Lemma~\ref{lem:dirichlet-transform} and the recursion \eqref{eq:cand-recursion}. For every $z\in\R$, we define
\[
 Z_z:=1-Q_1+Q_1z=\sum_{j=1}^K\Pi_jc_j(z),
\]
where $c_j(z):=1-p_j+p_jz$ for every $j \in [K]$.
By the binomial theorem, we have
\begin{align*}
 \sum_{s=0}^mP_s(a,\alpha)z^s
 =\sum_{s=0}^m\binom ms
 \E_\alpha[Q_1^s(1-Q_1)^{m-s}]z^s=\E_\alpha[(1-Q_1+Q_1z)^m]
 =\E_\alpha[Z_z^m].
\end{align*}
Since $Z_z$ is a Dirichlet mean, Lemma~\ref{lem:dirichlet-transform} yields
\[
 \phi(\alpha)s_r(\phi(\alpha);Z_z)
 =\sum_{j=1}^K\alpha_jc_j(z)^r, \forall\,  r\in[m].
\]
Consequently, substituting this identity into \eqref{eq:cand-recursion} gives
\[
 \E_\alpha[Z_z^r]
 =\frac{(r-1)!}{(\phi(\alpha))_{r,\uparrow}}
 \sum_{\ell=1}^r
 \frac{(\phi(\alpha))_{r-\ell,\uparrow}}{(r-\ell)!}
 \E_\alpha[Z_z^{r-\ell}]
 \sum_{j=1}^K\alpha_jc_j(z)^\ell,
 \qquad r\in[m].
\]

Starting from $\E_\alpha[Z_z^0]=1$, this recursion determines $\E_\alpha[Z_z^m]$ as a polynomial of degree at most $m$ in $z$. Hence, $P_s(a,\alpha)$ is the coefficient of $z^s$ in this polynomial. Consequently, up to an additive constant independent of $(a,\alpha)$, the log-likelihood in \eqref{eq:mle} is given by
\[
 \sum_{i=1}^n\log p_{a,\alpha}^{(m)}(X^{(i)})=\sum_{s=0}^mN_s\log P_s(a,\alpha).
\]

\paragraph{Likelihood from latent word probabilities.}
For the limiting experiment in which $Q_1,\ldots,Q_n$ are directly observed, we partition $\mathcal{I}  = [\min_{j\in[K]}p_j^*,\max_{j\in[K]}p_j^*]$ into $2048$ intervals of equal length. For each interval $I\in\mathcal I$, let $N_I:=\sum_{i=1}^n\ind\{Q_i\in I\}$. The corresponding probability is
\[
 P_I(a,\alpha)=\PP_{a,\alpha}(Q\in I)
 =\int_{\Si_K}\ind\left\{\sum_{j=1}^K\pi_jp_j\in I\right\}
 \Dir_\alpha(\dd\pi).
\]
Since $Q=\sum_{j=1}^K\Pi_jp_j$ is a scalar Dirichlet mean, Lemma~\ref{lem:dirichlet-transform} yields
\[
 F_{\phi(\alpha)}(t;Q)
 =\E_\alpha[(1-tQ)^{-\phi(\alpha)}]
 =\prod_{j=1}^K(1-tp_j)^{-\alpha_j}.
\]
For $\phi(\alpha)>1$ and $\operatorname{Im}(z)>0$,
the Dirichlet mean transform yields
\begin{align*}
 \E_\alpha\left[\frac{1}{z-Q}\right]
 &=(\phi(\alpha)-1)\int_0^\infty
 t^{\phi(\alpha)-2}
 \E_\alpha[(z+t-Q)^{-\phi(\alpha)}]\dd t\\
 &=(\phi(\alpha)-1)\int_0^\infty
 t^{\phi(\alpha)-2}
 \prod_{j=1}^K(z+t-p_j)^{-\alpha_j}\dd t.
\end{align*}
By the Stieltjes inversion formula, the density of $Q$
is given by
\[
 f_{a,\alpha}(x)
 =-\frac{\phi(\alpha)-1}{\pi}
 \lim_{\varepsilon\to 0}\operatorname{Im}
 \int_0^\infty t^{\phi(\alpha)-2}
 \prod_{j=1}^K(x+t-p_j+\mathrm{i}\varepsilon)^{-\alpha_j}
 \dd t.
\]
Consequently, for every $I\in\mathcal I$, we evaluate
$P_I(a,\alpha)=\int_I f_{a,\alpha}(x)\dd x$. We then jointly estimate the topic vectors and Dirichlet parameters by maximizing
\[\sum_{i=1}^n\log p_{a,\alpha}^{(m)}(X^{(i)})=\sum_{I\in\mathcal I}N_I\log P_I(a,\alpha).
\]

\paragraph{Maximum likelihood estimation and evaluation.}
We jointly estimate the topic vectors and Dirichlet parameters by numerically maximizing the log-likelihood subject to $p_j\in(0,1)$ and $\alpha_j\in[0.05,200]$ for every $j\in[K]$. To mitigate the risk of convergence to a suboptimal local maximum of the log-likelihood, we initialize the parameters near their true values as follows
\[
 p_j^{(0)}=p_j^*+0.01\Delta\varepsilon_j,\qquad
 \log\alpha_j^{(0)}=\log\alpha_j^*+0.01\varepsilon'_j,
 \qquad \forall\, j\in[K],
\]
where $\varepsilon_j$ and $\varepsilon'_j$ are independent standard normal variables. We evaluate topic recovery by
\[
 W_1(G_{\widehat a},G_{a^*})
 =\frac{1}{K}\min_{\tau\in\mathfrak S_K}
 \sum_{j=1}^K\|\widehat a_{\tau(j)}-a_j^*\|
\]
and Dirichlet parameter recovery by $\|\widehat\alpha^{\tau^*}-\alpha^*\|_1$, where $\tau^*$ attains the minimum for $W_1(G_{\widehat a},G_{a^*})$.

\paragraph{Numerical optimization.}
We maximize both log-likelihoods by Fisher scoring. Writing $\theta=(p_1,\ldots,p_K,\alpha_1,\ldots,\alpha_K)$, the score vector and Fisher information matrix for documents of length $m$ are given by
\[
 \nabla\ell(\theta)
 =\sum_{s=0}^m\frac{N_s}{P_s(\theta)}
 \nabla P_s(\theta),\qquad
 \mathcal F(\theta)
 =n\sum_{s=0}^m
 \frac{\nabla P_s(\theta)\nabla P_s(\theta)^\top}
 {P_s(\theta)}.
\]
At iteration $t$, the Fisher scoring update is
\[
 \theta^{(t+1)}=\theta^{(t)}+h^{(t)},\qquad
 h^{(t)}=\mathcal F(\theta^{(t)})^{-1}
 \nabla\ell(\theta^{(t)}).
\]
For $\|h^{(t)}\|_{\mathcal F(\theta^{(t)})}\geq10$, where
$\|h\|_{\mathcal F}:=(h^\top\mathcal Fh)^{1/2}$, we replace the update by
\[
 \left\{\mathcal F(\theta^{(t)})
 +\mu\diag(\mathcal F(\theta^{(t)}))\right\}^{-1}
 \nabla\ell(\theta^{(t)}),
\]
increasing $\mu$ by a factor of $10$ until the parameter constraints are satisfied and the Pearson statistic
\[
 \sum_{s=0}^m\frac{(N_s-nP_s(\theta))^2}{nP_s(\theta)}
\]
does not increase. For smaller updates, the step size is reduced only when the resulting parameters violate the parameter constraints. The iterations terminate when
$\|h^{(t)}\|_{\mathcal F(\theta^{(t)})}<10^{-3}$
or the maximum number of iterations is reached.

For maximum likelihood estimation based on $Q_1,\ldots,Q_n$,
the same procedure applies upon replacing
$\sum_{s=0}^m$, $N_s$, and $P_s(\theta)$ by
$\sum_{I\in\mathcal I}$, $N_I$, and $P_I(\theta)$,
respectively.

\phantomsection\addcontentsline{toc}{section}{References}
\bibliographystyle{abbrvnat}
\bibliography{references}

\end{document}

%% file: math_commands.tex
\usepackage{eqnarray,amsmath}
\usepackage{booktabs}       
\usepackage{nicefrac}       
\usepackage{epsf}
\usepackage{epsfig}
\usepackage{fancyhdr}
\usepackage{graphics}
\usepackage{graphicx}
\usepackage{epstopdf}
\usepackage{psfrag}
\usepackage{fullpage}
\usepackage{pdfpages}

\newtheorem{proposition}{Proposition}
\newtheorem{lemma}{Lemma}
\newtheorem{theorem}{Theorem}
\newtheorem{definition}{Definition}
\newtheorem{remark}{Remark}
\newtheorem{example}{Example}

\usepackage{enumerate}   
\usepackage{multirow}
\usepackage{bm}

\usepackage{mathtools}

\usepackage{url}

\usepackage{color}

\usepackage{amsthm}
\usepackage{amsmath}
\usepackage{amssymb,bbm}
\usepackage{caption}
\usepackage{algorithmic}
\usepackage{algorithm}
\usepackage{textcomp}
\usepackage{siunitx}
\usepackage{wrapfig}
\usepackage{algorithmic}
\usepackage{algorithm}
\usepackage{multirow}
\usepackage{multicol}
\usepackage{mathtools}

\def\1{\bm{1}}

\DeclareMathAlphabet{\mathsfit}{\encodingdefault}{\sfdefault}{m}{sl}
\SetMathAlphabet{\mathsfit}{bold}{\encodingdefault}{\sfdefault}{bx}{n}

\newcommand{\E}{\mathbb{E}}

\newcommand{\R}{\mathbb{R}}

\newcommand{\Var}{\mathrm{Var}}

\newcommand{\Cov}{\mathrm{Cov}}

\DeclareMathOperator*{\argmin}{arg\,min}

\newcommand{\N}{\mathbb N}
\newcommand{\PP}{\mathbb P}
\newcommand{\ind}{\mathbf 1}
\newcommand{\TV}{\operatorname{TV}}
\newcommand{\Dir}{\operatorname{Dir}}

\newcommand{\diam}{\operatorname{diam}}

\newcommand{\Bern}{\operatorname{Bern}}
\newcommand{\Cat}{\operatorname{Cat}}
\newcommand{\diag}{\operatorname{diag}}
\newcommand{\Risk}{\mathfrak{R}}
\newcommand{\coef}{\mathrm{coef}}
\newcommand{\rank}{\mathrm{rank}}

\newcommand{\wmin}{w_{\min}}
\newcommand{\Aset}{\mathcal A}

\newcommand{\tr}{\operatorname{tr}}

\newcommand{\conv}{\operatorname{conv}}
\newcommand{\ip}[2]{\langle #1,#2\rangle}
\newcommand{\amin}{\underline \alpha}
\newcommand{\amax}{\overline{\alpha}}
\newcommand{\lmin}{\underline \lambda}
\newcommand{\lmax}{\overline{\lambda}}

\usepackage{eqnarray,amsmath}

\usepackage{amsthm}
\usepackage{amsmath}
\usepackage{amssymb,bbm}

\allowdisplaybreaks

\newcommand{\dd}{\mathrm{d}}

\newcommand{\Si}{\mathbb S}